\documentclass[11pt,twoside,letterpaper]{article}
\usepackage[width=6.21in,height=8.98in,headheight=14pt,headsep=17pt,centering]{geometry}
\usepackage[T1]{fontenc}
\usepackage{amsmath,amssymb,amsthm,mathtools,mathptmx,microtype,fancyhdr,titlesec}
\usepackage[bookmarksnumbered,hidelinks]{hyperref}
\hypersetup{pdftitle={An Inverse Scattering Transform for KdV with General Square-Integrable Initial Data},
 pdfauthor={Alexei Rybkin},pdfsubject={KdV inverse scattering with square-integrable initial data}}
\titleformat{\section}{\normalfont\large\bfseries}{\thesection.}{.5em}{}
\titleformat{\subsection}[runin]{\normalfont\itshape}{\thesubsection.}{.45em}{}[.]
\titleformat{\paragraph}[runin]{\normalfont\itshape}{}{0pt}{}
\titlespacing*{\section}{0pt}{2.6ex plus .5ex minus .4ex}{1.3ex}
\titlespacing*{\subsection}{0pt}{2.1ex plus .4ex minus .2ex}{.55em}
\titlespacing*{\paragraph}{0pt}{1.55ex plus .2ex minus .2ex}{.5em}
\newtheoremstyle{paper}{7pt}{7pt}{\itshape}{}{\bfseries}{.}{.45em}{}
\theoremstyle{paper}

\numberwithin{equation}{section}
\newtheorem{theorem}{Theorem}[section]
\newtheorem{proposition}[theorem]{Proposition}
\newtheorem{lemma}[theorem]{Lemma}
\newtheorem{corollary}[theorem]{Corollary}

\theoremstyle{definition}
\newtheorem{definition}[theorem]{Definition}
\theoremstyle{remark}
\newtheorem{remark}[theorem]{Remark}

\newcommand{\R}{\mathbb R}\newcommand{\C}{\mathbb C}
\newcommand{\dd}{\,\mathrm d}
\newcommand{\W}{\mathcal W}\newcommand{\M}{\mathbf m}
\newcommand{\Pcal}{\mathcal P}
\newcommand{\Ecal}{\mathcal E}

\newcommand{\detreg}{\det\nolimits_2}

\newcommand{\doi}[1]{\href{https://doi.org/#1}{doi:\,#1}}
\newcommand{\ii}{\mathrm i}
\newcommand{\Sone}{\mathfrak S_1}\newcommand{\Stwo}{\mathfrak S_2}
\allowdisplaybreaks[1]
\begin{document}
\thispagestyle{empty}
\noindent{\LARGE\bfseries An Inverse Scattering Transform for KdV\\[3pt]
with General Square-Integrable Initial Data\par}
\vspace{1.4em}
\noindent{\large\bfseries Alexei Rybkin\par}
\smallskip
\noindent{\small Department of Mathematics and Statistics, University of Alaska Fairbanks,\\
Fairbanks, AK 99775, USA\quad \href{mailto:arybkin@alaska.edu}{arybkin@alaska.edu}\par}
\medskip
\noindent{\small December 25, 2026\par}
\vspace{1.6em}
\noindent\textbf{Abstract.}
We construct an inverse scattering transform for the Korteweg--de~Vries
equation with arbitrary real initial data $q\in L^2(\R)$. Splitting $q$
at the origin, we take the reflection coefficient of each fragment
for incidence from its free half-line. Their values on the positive
half-axis determine the two Titchmarsh--Weyl functions, including the
singular parts of the spectral measures. We solve the left Marchenko
equation in the Hardy space $H^2_+$. In the equivalent integral
realization a single Marchenko row gives both the left Jost wave
and the transmitted wave. We recover the solution from a regularized Fredholm
determinant with an explicit diagonal correction and a second,
ordinary Fredholm determinant. Both factors are strictly positive.
Under $L^2$ approximation the corresponding operators converge in
Hilbert--Schmidt norm and trace norm, respectively. A localized
conservation law upgrades weak convergence of the fields to strong
convergence in $L^2$, uniformly on compact time intervals, and gives
the strong initial trace. An explicit Coulomb tail supported on the right half-line
produces logarithmic displacement of the leading soliton; we derive
its profile and phase directly from the reconstruction formula.

\section{Introduction}\label{sec:intro}
We are concerned with the Cauchy problem for the Korteweg--de Vries
(KdV) equation
\begin{equation}\label{kdv}
 \begin{cases}
 \partial_t u-6u\partial_x u+\partial_x^3u=0,& x\in\R,\quad t\in\R,\\
 u(x,0)=q(x),& q\in L^2(\R),\quad q=\overline q .
 \end{cases}
\end{equation}
The Cauchy problem \eqref{kdv} is globally well posed
\cite{Bourgain,KPV,KV}. We ask how to recover the
solution $u(\cdot,t)$ at any prescribed time $t$ directly from
the spectral data of the initial Schr\"odinger operator
$\mathbb L_q=-\partial_x^2+q(x)$.

For short-range initial data the inverse scattering transform (IST)
of Gardner, Greene, Kruskal and Miura \cite{GGKM} allows us to use
either the right or the left scattering data. In either case we
specify a reflection coefficient, the negative eigenvalues and
the corresponding norming constants. The time evolution of these
data is explicit. To recover the solution we solve the Marchenko
integral equation \cite{DT,Marchenko} or, under suitable conditions,
compute a Fredholm determinant \cite{Dyson}.

Work on the periodic problem in the 1970s led to an inverse
\emph{spectral} transform for KdV \cite{Novikov}. In the finite-gap case
the Its--Matveev formula \cite{ItsMatveev} recovers the solution from the band edges
and the initial Dirichlet divisor. The band edges remain fixed, while
the divisor specifies the position on the isospectral torus. For the
periodic inverse problem see also \cite{McLN}. The two approaches
are discussed in \cite{RybkinBeyond}. In a private communication
in 2008, A.~R.~Its recalled that attempts to construct a more general
inverse spectral transform had also been made in the 1970s, without
success.

For an arbitrary $q\in L^2(\R)$ we may encounter difficulties at
both ends of the line. Even the normalization of a Jost solution
by a plane wave at infinity requires justification. Consider, for example,
\[
 q(x)=\frac{c}{1+|x|},\qquad c\in\R\setminus\{0\}.
\]
Although $q$ is square integrable, its primitive
$\int_0^x q(s)\dd s=c\,\operatorname{sgn}(x)\log(1+|x|)$
has no finite limit at either end. For a one-sided negative Coulomb tail we shall see this
same logarithm in the displacement of the leading soliton.

Killip and Vi\c{s}an \cite[p.~257]{KV} point out that already for
$q\in L^2(\R)$ the Schr\"odinger operator may have essentially
arbitrary embedded singular spectrum. In \cite{KVmulti} they call
particular attention to the difficulty of defining the whole-line reflection
coefficient and of accounting for embedded eigenvalues and singular
continuous spectrum. See also \cite[Sect.~3]{KVflows}. These difficulties
suggest the following question.

\emph{For every real $q\in L^2(\R)$, can we choose scattering data
that allow us to recover $u(\cdot,t)$ directly at any prescribed
time $t$?}

By \emph{directly} we mean that we use only the scattering data at
time zero, without first reconstructing $q$ or computing the
solution at intermediate times.

Our answer is affirmative (Theorem~\ref{thm:direct} and Sect.~\ref{sec:scatter}).
We impose no additional smoothness, decay or spectral assumptions.
Split $q$ at zero and put $q_\pm=q\mathbf1_{\R_\pm}$.
Our scattering data are the left reflection coefficient $L_+$ of
$q_+$ and the right reflection coefficient $R_-$ of $q_-$, both
taken at time zero. In each case the incident wave comes from the
free half-line. On the other half-line we use a Weyl solution and
need no plane wave asymptotics.

For $\Im z>0$ let $\Psi_\pm(\cdot,z)$ be the solutions of
$\mathbb L_q\Psi=z\Psi$ square integrable at $\pm\infty$,
respectively, and normalized by $\Psi_\pm(0,z)=1$. With the
outward convention $m_\pm(z)=\pm\Psi_\pm'(0,z)$ for the
Titchmarsh--Weyl functions, we have for a.e.~$k>0$
\[
 L_+(k)=\frac{\ii k-m_+(k^2+\ii0)}{\ii k+m_+(k^2+\ii0)},\qquad
 R_-(k)=\frac{\ii k-m_-(k^2+\ii0)}{\ii k+m_-(k^2+\ii0)} .
\]
Thus we can equally well take the two Weyl functions as our data.
Indeed, the complex values of $L_+$ and $R_-$ for a.e.~$k>0$
give the boundary values of $m_+$ and $m_-$ on the positive
energy axis. A Carleman formula in Sect.~\ref{sec:scatter}
recovers both analytic functions and hence their full spectral
measures, including the singular parts. For each fragment, the poles
of its reflection coefficient on the positive imaginary axis and
the corresponding residues give the negative eigenvalues and
norming constants.
No discrete data need be supplied separately. We discuss
continuity of the inverse in Sect.~\ref{sec:main}.

In our 2008 paper \cite{RybkinFlow} we derived, for sufficiently regular
solutions, the evolution equation
$\partial_t M=PM+MP^{\mathsf T}$ for the Weyl matrix $M$ at a fixed
point, say zero. Binder, Damanik, Goldstein and Luki\'c
\cite[Sect.~3]{BDGL} used this equation to obtain the evolution of
the Dirichlet data in their uniqueness argument for a class of
reflectionless solutions. To integrate this equation at the origin we would
need $u(0,s)$, $u_x(0,s)$ and $u_{xx}(0,s)$ at intermediate times
$s$, since these quantities enter $P$. Our reconstruction uses
the initial Weyl functions directly and requires no such traces.

Write $u_\pm(\cdot,t)=S_tq_\pm$, where $S_t$ denotes the KdV flow.
To explain our approach, suppose for the moment that $q_\pm\in C_c^\infty(\R_\pm)$
and $t>0$. The separation of infinities formula of Grudsky and Rybkin
\cite[Thm.~5.2]{GR} reads
\[
 u=u_+-2\partial_x^2\log\det
 \bigl(I+(I+\mathbb H_+)^{-1}\mathbb H(\Phi)\bigr).
\]
Here $\mathbb H_+$ is the right Marchenko operator of $q_+$ and
$\mathbb H(\Phi)$ is its change on adjoining $q_-$.

A difficulty arises when we approximate an arbitrary $q$ in $L^2$
by such potentials. Proposition~\ref{prop:rightdivergence} gives
smooth nonnegative right fragments tending to zero in $L^2$ for which
\[
 \|(I+\mathbb H_{+,n})^{-1}\|\longrightarrow\infty,\qquad
 \|(I+\mathbb H^{\rm L}_{x,n})^{-1}-I\|\longrightarrow0 .
\]
Here $\mathbb H^{\rm L}_{x,n}$ is the Marchenko operator for
incidence from the left on the same right fragment. Both limits
hold uniformly for $x\le d$, $0\le t\le T$, for every $d\in\R$
and $0<T<\infty$. We must therefore understand how the inverse in the
separation formula acts on $\mathbb H(\Phi)$. Even near $q_+=0$ we have
no uniform bound for the inverse alone.

The \emph{algebra of fragmentation} lets us change the direction
of incidence in the separation formula. Return
for the moment to smooth compactly supported fragments. Let $R$
and $R_+$ be the right reflection coefficients of $q$ and $q_+$,
respectively, and $T_+$ the transmission coefficient of $q_+$.
All three are taken at time zero. By \eqref{fragG},
\[
 R-R_+=T_+^2\,a,\qquad a=\frac{R_-}{1-L_+R_-}.
\]
The square on $T_+$ is crucial. The integrand in the kernel of
$\mathbb H(\Phi)$ contains $(R-R_+)e^{\ii ky}e^{\ii kz}$.
Triangular factorization gives
$(I+\mathbb H_+)^{-1}=\mathcal T_x^*\mathcal T_x$,
where $\mathcal T_x$ is the transformation operator for $u_+$.
By cyclicity the determinant in the separation formula equals
\[
       \det\bigl(I+\mathcal T_x\mathbb H(\Phi)\mathcal T_x^*\bigr).
\]
For $k$ on the raised contour of Sect.~\ref{sec:compact},
$\mathcal T_x$ takes $e^{\ii k\cdot}$ to the
right Jost solution $\psi_+^t(\cdot,k)$ for $u_+$. Since the transformation
kernel is real, the two exponentials give $\psi_+^t(y,k)$ and
$\psi_+^t(z,k)$ at the same $k$. Fragmentation supplies one factor
$T_+$ for \emph{each} of them (Proposition~\ref{prop:transmitted}).

The coefficient $R_+$ has disappeared. Each product
$T_+\psi_+^t$ is the transmitted wave for incidence from the
\emph{left} on the \emph{right} fragment. On the real axis
\eqref{leftscattering} expresses the normalized wave
$Z_y^{\rm cl}(k)=e^{-\ii ky}T_+(k)\psi_+^t(y,k)$ in terms of the
left Jost solution and $L_+$.

The two factors must be kept together. For the sequence in
Proposition~\ref{prop:rightdivergence},
at $y=t=0$ and fixed sufficiently large $h$ we have
\[
 T_{+,n}(\ii h)\longrightarrow0,\qquad
 T_{+,n}(\ii h)\psi_{+,n}(0,\ii h)
       =1+L_{+,n}(\ii h)\longrightarrow1 .
\]
Thus the right Jost solution becomes unbounded at the origin,
while the transmitted wave tends to its free value.

A bounded upward indentation absorbs the discrete sum into the
integral defining the left Marchenko kernel. Since $q_+$ vanishes
on the left, this kernel is zero there at time zero. Its linear
Airy evolution gives the weighted estimate needed for
Hilbert--Schmidt convergence (Proposition~\ref{prop:freecancel}).
We can therefore pass to the limit in the transmitted wave without
taking separate limits of $T_+$ and $\psi_+^t$.

We now return to an arbitrary real $q\in L^2(\R)$ and take $t\ge0$.
We use two unitarily equivalent realizations of the left Marchenko
operator. The Hardy space $H^2_+$ gives the positivity estimate. In the integral realization the spatial variable
$x$ is the endpoint of the interval $(-\infty,x)$ and the kernel
is $F_+((s+z)/2,t)$, with $F_+$ given by \eqref{fragdiag}.

For each $y$ we solve
\[
 r_y(z)+\int_{-\infty}^y F_+\bigl((s+z)/2,t\bigr)r_y(s)\dd s
       =F_+\bigl((y+z)/2,t\bigr),\qquad z<y ,
\]
and use this equation to define $r_y(z)$ also for $z\ge y$.
By Proposition~\ref{prop:twowaves}, on a sufficiently high
horizontal line $\Gamma=\R+\ii h$ the normalized left Jost wave
$M_y$ and the normalized transmitted wave $Z_y$ satisfy
\[
 \begin{aligned}
 M_y(k)&=1-\int_{-\infty}^y e^{\ii k(y-z)}r_y(z)\dd z,\\
 Z_y(k)&=1+\int_y^\infty e^{\ii k(z-y)}r_y(z)\dd z .
 \end{aligned}
\]
Thus the two waves come from opposite sides of the same row.

Under $L^2$ approximation the left Marchenko operators
$\mathbb H^{\rm L}_x$ converge in Hilbert--Schmidt norm. We
therefore use the regularized determinant $\detreg$.
In the trace class case regularization subtracts
$\operatorname{tr}\mathbb H^{\rm L}_x$ from the logarithm of the
determinant. As the endpoint $x$ varies, the derivative of this
trace is the diagonal value $F_+(x,t)$ of the kernel.
For general $L^2$ data the diagonal $F_+(x,t)$ is still given
directly by the initial spectral data. Restoring its integral
from $0$ to $x$ gives
\[
 \tau_+(x,t)=\detreg(I+\mathbb H^{\rm L}_x)
              \exp\!\left\{\int_0^x F_+(s,t)\dd s\right\}.
\]
Taking zero as the lower limit fixes an $x$-independent factor.
In Sect.~\ref{sec:background} we justify this correction and show
that $\partial_x\log\tau_+(x,t)=r_x(x)$.

To include the left fragment we use the relative determinant
$\det(I+K_x)$, where $K_x$ is the
trace class operator on $L^2(x,\infty)$ with kernel
\[
 K_x(y,z)=\int_\Gamma e^{\ii(k(y+z)+8k^3t)}
       a(k)Z_y(k)Z_z(k)\,\frac{\dd k}{2\pi},\qquad y,z>x .
\]
On the line $\Gamma$ in the $k$-plane we use the formulas for
$L_+$ and $R_-$ above with $m_\pm(k^2)$ in place of their boundary
values. The wave $Z_y$ is constructed from $m_+$ alone. Once
$\Gamma$ is fixed, $m_-$ enters only through $a$ on this line.

Our main result, Theorem~\ref{thm:direct}, gives, for $t\ge0$,
\[
 u_+=-2\partial_x^2\log\tau_+,\qquad
 u=-2\partial_x^2\log\bigl\{\tau_+\det(I+K_x)\bigr\}.
\]
Both factors under the second logarithm are strictly positive.
The derivatives are understood in the sense of distributions.
For $t<0$ we recover $u$ by interchanging the two Weyl functions
and reflecting space and time.

Theorem~\ref{thm:direct} also gives strong convergence.
If $q_n\to q$ in real $L^2(\R)$, then for every finite $T>0$
the reconstructed solutions satisfy
\[
 u_n\to u,\qquad u_{+,n}\to u_+
 \qquad\text{in }C([-T,T];L^2(\R)).
\]
For $t\ge0$ the corresponding operators $\mathbb H^{\rm L}_{x,n}$
and $K_{x,n}$ converge in Hilbert--Schmidt norm and trace norm,
respectively (Corollary~\ref{cor:detstability}).

For smooth split approximants, passage to the limit in the
determinants initially gives only weak $L^2$ convergence of the
full solutions. A localized conservation law for the Gardner equation
rules out loss of norm: it shows that
the weak limits at time zero and at time $t$ have the same
$L^2$ norm (Lemma~\ref{lem:weaknorm}). Since the initial data
converge strongly and each approximant preserves its norm, the
convergence is strong at every time. In Sect.~\ref{sec:twopos}
we show that it is uniform on $[0,T]$. In Sect.~\ref{sec:wp8}
we pass to arbitrary approximating sequences, include negative
times and establish the group property before identifying the
resulting flow with the known KdV flow.

The solution $u_+$ plays the role of the right finite-gap background
in the work of Egorova, Grunert and Teschl \cite{EGT}
(see Remark~\ref{rem:finitegap}). Here we obtain the background
by evolving the right fragment of the initial profile on the whole
line. Both fragments may be arbitrary real $L^2$ functions on their
respective half-lines.

The initial split is fixed during the evolution. The factors
$e^{-8\ii k^3t}$ in the left Marchenko equation and $e^{8\ii k^3t}$
in the relative kernel come from the classical laws
\eqref{righttime}--\eqref{lefttime}; no evolved Weyl functions are
needed. Splitting the solution at time $t$ is a different operation.
The resulting free-side coefficients generally change in modulus,
although the reflection probability of the Weyl pair is invariant
(Corollary~\ref{cor:weylflow}). For a soliton moving to the right,
both split coefficients tend to zero in weighted $L^2$ while its
norm remains fixed. Section~\ref{sec:main} gives the explicit example
and explains the resulting discontinuity of the inverse in this norm.

For admissible Weyl pairs, strong $L^2$ convergence of the
potentials is equivalent to local uniform convergence of both
Weyl functions in $\C_+$ together with convergence of the sum
$N(m_+)+N(m_-)$ to its value for the limiting pair
(see \eqref{top}). This sum is $\|q\|_2^2$ and can be computed
directly from the spectral data by \eqref{specenergy}.

This differs from the explicit evolution of the spectral measure
in the conservative Camassa--Holm flow of Eckhardt and Kostenko
\cite[Eq.~(5.2)]{EK}. The question of action-angle variables discussed
in \cite[Sect.~3]{KVflows} lies beyond the present reconstruction.

In 2006 Kotani outlined his approach to KdV on Marchenko's
class \cite{KotaniKyoto}.
His paper on the KdV flow on generalized reflectionless potentials
\cite{KotaniEarly} appeared in 2008. In
\cite{Kotani,KotaniUnified,KotaniBook} he combines the two Weyl
functions in the symbol of a Toeplitz operator. In
Sect.~\ref{sec:kotani} we identify $a(k)$ in the matrix form of
this symbol before Cauchy projection and compare the high-energy
hypotheses on the Weyl functions. The identification of the
corresponding relative $\tau$-functions
remains open: equality of the reconstructed solutions still allows
a factor $e^{A(t)x+B(t)}$ in their quotient.

In their robust IST for the focusing nonlinear Schr\"odinger
equation with nonzero boundary conditions, Bilman and Miller
\cite{BM} use a contour to treat poles and spectral singularities
together. In our setting, part of the data can likewise be supplied
off the real axis. For $t>0$, once $m_+$ and an
admissible line $\Gamma$ are fixed, the only further data needed
are the values of $a(k)$ on $\Gamma$ or, equivalently, the
difference
\[
 G_q(0,0;k^2)-G_{q_+}(0,0;k^2),\qquad k\in\Gamma ,
\]
of the diagonal Green's functions at the origin
(Sect.~\ref{sec:BM}). We need no boundary values of $m_-$ on
the real axis. The left Marchenko equation still uses the
values of $L_+$ on an indented real line, with no separate pole sum.
For a related Hardy space approach to KdV with initial data in
$L^1\cap L^2$ supported on the right half-line see \cite{AR}.

As an application, Theorem~\ref{thm:coulomb} treats the initial profile
$q(x)=-(1+x)^{-1}$ on $[0,\infty)$, extended by zero to the left.
Its leading soliton has asymptotic speed one and displacement
$2\log(1+t)-\log6+o(1)$ relative to $x=t$.
The proof uses Theorem~\ref{thm:direct} at a moving point of separation,
reduces the relative determinant to one pole, and controls the two
endpoint derivatives required for reconstruction. Thus a Coulomb
tail can prevent a constant asymptotic phase even when the initial
profile vanishes on the entire left half-line.

We write $L^p=L^p(\R)$
and $L^p(\pm\infty)$ for integrability in a neighborhood of the
indicated end. The bar denotes complex conjugation. A prime on
a Schr\"odinger solution denotes differentiation in $x$, and
$W(f,g)=fg'-f'g$. A prime on a Weyl function denotes
differentiation in the energy variable. We use $z=k^2$ for the energy and $k$ for the
momentum. For $z\in\C\setminus[0,\infty)$ we take the square
root with $\Im k>0$. We use the phase factor
\begin{equation}\label{phase}
 \xi_{x,t}(k)=\exp\{\ii(8k^3t+2kx)\},\qquad
 \xi^{-1}_{x,t}(k)=\xi_{-x,-t}(k).
\end{equation}
In particular $\xi_{y/2,t/2}(k)=\exp\{\ii(ky+4k^3t)\}$ and
$\xi_{y/2,t/2}\xi_{s/2,t/2}=\xi_{(y+s)/2,t}$.
We reserve $H^2_\pm$ for the Hardy spaces. The spaces $H^s(\R)$
and $H^s_{\rm loc}(\R)$ are Sobolev spaces.

Section~\ref{sec:ingredients} fixes our conventions and collects
the results we need. In Sect.~\ref{sec:compact} we derive the
separation formula in terms of transmitted waves.
Sections~\ref{sec:direct} and~\ref{sec:stability8} contain the main
theorem and its proof. Section~\ref{sec:kotrefl} gives the whole-line sum rule for the
reflection coefficient of the Weyl pair. In Sect.~\ref{sec:kotani}
we compare our approach with Kotani's. Section~\ref{sec:main}
characterizes admissible Weyl pairs and describes recovery at time
zero. Section~\ref{sec:solitons} treats soliton displacement and
slow decay at $+\infty$.

\section{Our Framework and Main Ingredients}\label{sec:ingredients}
Our potential $q$ is real and in $L^2$. We will also need the classical
scattering theory of a rapidly decreasing potential, usually denoted
by $p$. It is important to distinguish the two situations. In particular
we make no assumption about the existence of the Jost solutions for $q$.

\subsection{Weyl solutions and \texorpdfstring{$m$}{m}-functions}\label{sec:weyl}
Consider the Schr\"odinger equation
\begin{equation}\label{schrod}
 \mathbb L_q\Psi=-\Psi''+q\Psi=z\Psi .
\end{equation}
Since $q\in L^2$, its $L^1$ norm on unit intervals tends to zero
at either infinity. The operator $\mathbb L_q$ is self-adjoint
and bounded below, with form domain $H^1(\R)$ and essential
spectrum $[0,\infty)$
\cite[Thm.~6.24 and Lemmas~9.33, 9.35]{Teschl}.
The same assertions hold on either half-line with Dirichlet
boundary condition and form domain $H^1_0$ (apply
\cite[Thm.~9.11]{Teschl} to the even extension about the endpoint).
In each case the negative spectrum is discrete and can accumulate
only at zero.

\begin{definition}
The right and left Weyl solutions $\Psi_+(\cdot,z)$ and
$\Psi_-(\cdot,z)$ are nontrivial solutions of \eqref{schrod}
square integrable at $+\infty$ and $-\infty$, respectively.
\end{definition}

Equation \eqref{schrod} is in the limit point case at both ends. For $z\in\C_+$ the Weyl solutions
exist and are unique up to constant factors
\cite[Sects.~2--3]{Remling}. Neither can vanish at a finite
point $a$, since $z$ would then be a Dirichlet eigenvalue.
We use outward derivatives in the Titchmarsh--Weyl functions
\begin{equation}\label{weyl}
 m_\pm(z,a)=\pm\frac{\Psi_\pm'(a,z)}{\Psi_\pm(a,z)},\qquad
 m_\pm(z)=m_\pm(z,0),\qquad \W(q)=(m_+,m_-).
\end{equation}
They are Herglotz functions. With $\Psi_\pm(0,z)=1$ we have
\cite[Lemma~9.14]{Teschl}
\begin{equation}\label{greenweyl}
 \Im m_\pm(z)=\Im z\int_{\R_\pm}|\Psi_\pm(x,z)|^2\dd x .
\end{equation}
We use Schwarz reflection in the lower half-plane.
For $q=0$ both functions equal $m_0(z)=\ii\sqrt z$.

For a Herglotz function $h$ let $\rho$ be the positive measure
in the representation \cite[Thm.~2.2]{GeszTsek}
\[
 h(z)=\Re h(\ii)+\beta z+\int_{\R}
 \left(\frac1{s-z}-\frac{s}{1+s^2}\right)\dd\rho(s),\qquad
 \beta\ge0,\quad\int_{\R}\frac{\dd\rho(s)}{1+s^2}<\infty .
\]
For $h=m_\pm$, $\beta=0$ and $\rho$ is the corresponding
Dirichlet spectral measure \cite[Thm.~9.17]{Teschl}.
Stieltjes inversion recovers the full measure. The boundary
density $\pi^{-1}\Im m_\pm(s+\ii0)$ alone gives only its
absolutely continuous part. By the Borg--Marchenko theorem
\cite[Thm.~1.1]{Simon}, $\W(q)$ determines $q$ a.e.
For the characterization of the spectral measures of half-line
$L^2$ potentials see Killip and Simon \cite[Thm.~1.2]{KS}.

\begin{lemma}\label{l:weak}
Let $m[p]$ denote the half-line Weyl function of $p$.
If $p_n\rightharpoonup p$ in real $L^2(0,\infty)$, then
$m[p_n]\to m[p]$ locally uniformly in $\C_+$.
\end{lemma}
\begin{proof}
Extend the potentials by zero to the left. Since
$C_c(\R)\subset L^2(\R)$, the measures $p_n\dd x$ converge
to $p\dd x$ against $C_c(\R)$. They lie in a common class
$\mathcal V^C$ of Remling \cite[Sect.~2]{Remling}, since for
every bounded interval $I$,
\[
 \int_I|p_n(x)|\dd x\le C|I|^{1/2}\le C\max\{1,|I|\},
 \qquad C=1+\sup_n\|p_n\|_2<\infty ,
\]
and the same bound holds for $p$. None of the measures has an
atom at zero. The assertion follows from \cite[Lemma~4.2]{Remling}
at the cut $x=0$.
\end{proof}

Finally, let $G_q$ be the kernel of $(\mathbb L_q-z)^{-1}$.
By \cite[Lemma~9.7]{Teschl}, with our Wronskian convention,
\begin{equation}\label{diaggreen}
 G_q(a,a;z)=\frac{\Psi_+(a,z)\Psi_-(a,z)}
 {W(\Psi_+,\Psi_-)}=-\frac1{m_+(z,a)+m_-(z,a)} .
\end{equation}
The sign corresponds to the derivative jump $-1$ at $a$.
At negative energies we read \eqref{diaggreen} by meromorphic
continuation.

\subsection{Scattering coefficients and norming constants}\label{sec:scatter}
For the classical theory see Deift and Trubowitz \cite{DT} and
Marchenko \cite[Ch.~3, Sect.~5]{Marchenko}. We fix the normalizations
for both directions of incidence. For real $p$ of Schwartz class the Jost
solutions of \eqref{schrod} with $q=p$ satisfy
$\psi_\pm(x,k)\sim e^{\pm\ii kx}$ as $x\to\pm\infty$. In particular,
\begin{equation}\label{jostvol}
 \psi_+(x,k)=e^{\ii kx}
 +\int_x^\infty\frac{\sin k(s-x)}{k}\,p(s)\psi_+(s,k)\dd s .
\end{equation}
After removal of the exponential the kernel multiplying $p(s)$ is
$\int_0^{s-x}e^{2\ii kr}\dd r$, bounded in modulus by
$\min(s-x,|k|^{-1})$ for $\Im k\ge0$, $k\ne0$.
The Jost solutions are analytic in $\C_+$, continuous up to $\R$
including zero, and $e^{\mp\ii kx}\psi_\pm(x,k)=1+O_x(1/k)$ as
$|k|\to\infty$, $\Im k\ge0$ \cite[Thm.~6.1]{GRH}. For $\Im k>0$
we may take $\Psi_\pm(x,k^2)=\psi_\pm(x,k)$.

For real $k\ne0$ the scattering relations are
\begin{equation}\label{basic}
 T\psi_-=\overline{\psi_+}+R\psi_+,\qquad
 T\psi_+=\overline{\psi_-}+L\psi_- .
\end{equation}
Here $T=2\ii k/W(\psi_-,\psi_+)$ and $R,L$ are the right and left
reflection coefficients. We have $|R|^2=|L|^2=1-|T|^2<1$ and
$A(-k)=\overline{A(k)}$ for $A=T,R,L$ \cite[Thm.~6.5]{GRH}.
Also $R,L\in L^1(\R)$ by \cite[Lemma~2.8]{EGLT} with both
backgrounds zero.

At a negative eigenvalue $-\kappa_j^2$ we use the Marchenko weights
\begin{equation}\label{normconst}
 c_{{\rm R},j}^2=\|\psi_+(\cdot,\ii\kappa_j)\|_2^{-2},\qquad
 c_{{\rm L},j}^2=\|\psi_-(\cdot,\ii\kappa_j)\|_2^{-2}.
\end{equation}
At $k=\ii\kappa_j$ write $\psi_+=\mu_j\psi_-$. Then
$\operatorname{Res}_{\ii\kappa_j}T=\ii\mu_j c_{{\rm R},j}^2$
by \cite[Lemma~2.1]{GT}. Thus
\begin{equation}\label{polecond}
 \operatorname*{Res}_{k=\ii\kappa_j}(T\psi_-)
  =\ii c_{{\rm R},j}^2\psi_+(x,\ii\kappa_j),\qquad
 \operatorname*{Res}_{k=\ii\kappa_j}(T\psi_+)
  =\ii c_{{\rm L},j}^2\psi_-(x,\ii\kappa_j).
\end{equation}
For $p$ of compact support, \eqref{jostvol} and its reflection give entire
Jost solutions. In \eqref{basic} replace $\overline{\psi_\pm(x,k)}$
by $\psi_\pm(x,-k)$. The coefficients then extend meromorphically,
with any singularity at zero removable by boundedness on $\R$.
Evaluating beyond the support gives
$\operatorname{Res}_{\ii\kappa_j}R=\ii c_{{\rm R},j}^2$ and
$\operatorname{Res}_{\ii\kappa_j}L=\ii c_{{\rm L},j}^2$.

\paragraph{Reflection from the free half-line.}
Return to $q=q_++q_-\in L^2$. Subscripts on coefficients indicate
the potential. For compactly supported $q_+$ the wave incident
from the left is $e^{\ii kx}+L_+e^{-\ii kx}$ on $x<0$.
Matching its logarithmic derivative at zero, and reflecting the
coordinate for $q_-$, gives
\begin{equation}\label{dr}
 L_+(k)=\frac{\ii k-m_+(k^2)}{\ii k+m_+(k^2)},\qquad
 R_-(k)=\frac{\ii k-m_-(k^2)}{\ii k+m_-(k^2)} .
\end{equation}
We take \eqref{dr} as the definition for general $q$ (see also
\cite{RybkinHalf}). For either pair $(r,m)=(L_+,m_+)$ or $(R_-,m_-)$
we use $m(k^2+\ii0)$ for $k>0$ and its conjugate for $k<0$.
These limits exist a.e.\ \cite[Thm.~2.2(i)]{GeszTsek}, and
\begin{equation}\label{freeratio}
 1-|r(k)|^2=\frac{4k\Im m(k^2+\ii0)}{|\ii k+m(k^2+\ii0)|^2},
 \qquad k>0 .
\end{equation}

Let $p$ now denote the corresponding zero extension. Its negative
eigenvalues are given by $m(-\kappa^2)=\kappa$, since the decaying
free exponential has logarithmic derivative $\kappa$ toward the
occupied side. It cannot vanish at zero. At a Dirichlet pole of $m$
the quotient \eqref{dr} extends with value $-1$.

For $p=q_+$ a normalized bound state satisfies
$\phi_j(x)=\phi_j(0)e^{\kappa_j x}$ on $x<0$. Even without a Jost
solution at $+\infty$ we thus have a natural left weight
\begin{equation}\label{poleweight}
 c_{{\rm L},j}^2:=|\phi_j(0)|^2
 =-\ii\operatorname*{Res}_{k=\ii\kappa_j}L_+(k)
 =\frac{2\kappa_j}{1+2\kappa_j m_+'(-\kappa_j^2)} .
\end{equation}
Indeed, by \eqref{diaggreen}, $G_{q_+}(0,0;k^2)=\ii(1+L_+(k))/(2k)$.
Compare residues with $|\phi_j(0)|^2/(-\kappa_j^2-k^2)$.
The denominator in \eqref{dr} has derivative
$\ii(1+2\kappa_j m_+'(-\kappa_j^2))$ at $\ii\kappa_j$, where the
energy derivative $m_+'$ is positive by the Herglotz representation.
This weight agrees with \eqref{normconst} in the classical case.
The case $q_-$ follows by reflection.

The Killip--Simon sum rule for the zero extension
\cite[(1.32)--(1.34), Sect.~7]{KS} gives
\begin{equation}
 N(m):=\|p\|_2^2=\frac{16}{3}\sum_{\substack{\kappa>0\\ m(-\kappa^2)=\kappa}}\kappa^3
 +\frac{8}{\pi}\int_0^\infty k^2
 \log\frac{|m(k^2+\ii0)+\ii k|^2}{4k\,\Im m(k^2+\ii0)}\dd k .
 \label{specenergy}
\end{equation}
Equivalently, by \eqref{freeratio},
\begin{equation}
 \|p\|_2^2=\frac{16}{3}\sum_j\kappa_j^3+\frac8\pi J(r),\qquad
 J(r)=\int_0^\infty s^2[-\log(1-|r(s)|^2)]\dd s .
 \label{ks}
\end{equation}
Thus $|r|<1$ a.e.\ and $r\in L^2(\R,(1+s^2)\dd s)$ by symmetry,
boundedness near zero and $-\log(1-a)\ge a$ for $0\le a<1$.
Cauchy--Schwarz with $(1+s^2)^{-1/2}$ also gives $r\in L^1(\R)$.

\paragraph{Recovery from the two reflection coefficients.}
By \eqref{dr}, for a.e.\ $s>0$ we know
\[
 m(s+\ii0)=\ii\sqrt s\,\frac{1-r(\sqrt s)}{1+r(\sqrt s)} .
\]
Put $F=(m-\ii)/(m+\ii)$, so $|F|\le1$ in $\C_+$.
The following Carleman formula uses only the positive half-axis
(see Goluzin and Krylov \cite{GK} for the general method).
For $0<\arg z<\pi$,
\[
 F(z)=\lim_{n\to\infty}
 \frac{(z+\ii)z^{-\ii n}}{2\pi\ii}
 \int_0^\infty\frac{s^{\ii n}F(s+\ii0)}{(s+\ii)(s-z)}\dd s .
\]
Indeed, apply the Cauchy formula \cite[Sect.~11.4]{Duren} to
$z^{\ii n}F(z)/(z+\ii)\in H^2_+$. On $s<0$ the power has modulus
$e^{-\pi n}$. After multiplication by $(z+\ii)z^{-\ii n}$ the
omitted integral is $O_z(e^{-n(\pi-\arg z)})$, locally uniformly
in $\C_+$. Thus we recover $m=\ii(1+F)/(1-F)$ and, by Stieltjes
inversion, its full spectral measure. Continuing $m$ through the
negative resolvent intervals, we solve $m(-\kappa^2)=\kappa$ and
compute the weights by \eqref{poleweight}. Theorems~\ref{thm:direct} and~\ref{main}
now give the solution at nonzero times and the initial profile,
respectively. For continuity see Sect.~\ref{sec:main}.

\paragraph{Joining the two fragments.}
Suppose again that $q_\pm$ have compact support and take real $k\ne0$. For unit incidence
from the right denote the amplitudes at the cut traveling to the
left and right by $b$ and $c$, respectively. Then
\[
 b=T_++L_+c,\qquad c=R_-b,\qquad R=R_++T_+c .
\]
Eliminating $b,c$ gives the fragmentation formula
\cite[(3.5)--(3.6)]{GR}
\begin{equation}\label{fragG}
 G:=R-R_+=T_+^2\,\frac{R_-}{1-L_+R_-}.
\end{equation}
The identity extends meromorphically. For the transition matrices
see Aktosun, Klaus and van der Mee \cite[(2.17)]{AKM}.
The square on $T_+$ records the two passages through $q_+$.

\subsection{Hankel operators and Fredholm determinants}\label{sec:hankel}
We identify the Hardy spaces $H^2_\pm$ in $\C_\pm$ with their
boundary values in $L^2(\R,\dd s)$. Our inner product is linear in
the first argument. We use $\widehat g(k)=\int_\R e^{\ii ku}g(u)\dd u$
with inverse measure $\dd k/(2\pi)$. By the half-plane Paley--Wiener
theorem \cite[Sect.~11.5]{Duren}, $H^2_+$ consists precisely of the
transforms of $g\in L^2(0,\infty)$ extended by zero. In our normalization
\begin{equation}\label{hardyeval}
 f(k)=\int_0^\infty e^{\ii ku}g(u)\dd u,\qquad
 \|f\|_{H^2_+}^2=2\pi\|g\|_2^2,\qquad
 |f(\ii a)|\le(4\pi a)^{-1/2}\|f\|_{H^2_+}\quad(a>0).
\end{equation}
In particular, $h_a(s)=\ii/(s+\ii a)$ is the transform of
$e^{-au}\mathbf1_{u>0}$, so $\langle f,h_a\rangle=2\pi f(\ii a)$.

Write $\mathbb P_\pm$ for the orthogonal projections onto $H^2_\pm$
and $(\mathbb Jf)(s)=f(-s)$. For $b\in L^2(\R)$ the Cauchy integral
\[
 (\mathbb P_+b)(k)=\frac{1}{2\pi\ii}\int_\R\frac{b(s)}{s-k}\dd s,
 \qquad \Im k>0,
\]
has nontangential boundary values $\mathbb P_+b$ a.e.\
\cite[Sects.~11.2, 11.4]{Duren}.

\paragraph{Two realizations of the same Hankel operator.}
For $\varphi\in L^\infty(\R)$ we follow \cite[Def.~4.1]{GRH} and set
\begin{equation}\label{hankeldef}
 \mathbb H(\varphi)f=\mathbb J\mathbb P_-(\varphi f),\qquad f\in H^2_+ .
\end{equation}
For $g\in L^2(0,\infty)$ put
\[
 (\mathcal U g)(k)=\frac{\widehat g(k)}{\sqrt{2\pi}},\qquad
 F_\varphi(v)=\frac1{2\pi}\int_\R e^{\ii kv}\varphi(k)\dd k .
\]
Then $\mathcal U$ is unitary onto $H^2_+$ and
\begin{equation}\label{hankelunitary}
 (\mathcal U^*\mathbb H(\varphi)\mathcal U g)(s)
 =\int_0^\infty F_\varphi(s+r)g(r)\dd r,\qquad s>0 .
\end{equation}
Indeed, multiplication by $\varphi$ gives convolution, $\mathbb P_-$
restricts the inverse transform to the negative half-line and
$\mathbb J$ reflects it. For a general bounded symbol we read
\eqref{hankelunitary} in the sense of distributions
\cite[(4.12)]{GRH}. See also Peller \cite[Ch.~1]{Peller}.

For the symbol $e^{2\ii kx}\varphi(k)$ the kernel becomes
$F_\varphi(y+z)$ on $(x,\infty)$ under $y=x+s$, $z=x+r$.
For $e^{-2\ii kx}\varphi(k)$ it becomes $F_\varphi(-y-z)$ on
$(-\infty,x)$ under $y=x-s$, $z=x-r$. We use the same notation
in either realization. These unitary changes preserve Schatten
norms and Fredholm determinants, including regularized ones.

For $\kappa>0$ we have
\begin{equation}\label{rankpole}
 \mathbb P_-\left(\frac{f(s)}{s-\ii\kappa}\right)
 =\frac{f(\ii\kappa)}{s-\ii\kappa},\qquad
 \mathbb H\left(\frac{1}{\kappa+\ii s}\right)f
 =h_\kappa f(\ii\kappa).
\end{equation}
Indeed, partial fractions in the Cauchy integral give
$(f(k)-f(\ii\kappa))/(k-\ii\kappa)$ for the $\mathbb P_+$ part.
The second identity follows by reflection. This positive rank-one
operator has kernel $e^{-\kappa(s+r)}$ in \eqref{hankelunitary}
and sole nonzero eigenvalue $1/(2\kappa)$.

If $\varphi(-s)=\overline{\varphi(s)}$ then $\mathbb H(\varphi)$
is self-adjoint. For $|\varphi|\le1$ we shall use
\[
 \langle(1+\mathbb H(\varphi))f,f\rangle
 \ge\int_\R(1-|\varphi(s)|)|f(s)|^2\dd s .
\]
Indeed the Hankel term is $\int_\R\varphi(s)f(s)\overline{f(-s)}\dd s$.
Apply $2|ab|\le |a|^2+|b|^2$ and use the evenness of $|\varphi|$.
Adding positive multiples of the operators in \eqref{rankpole}
preserves the lower bound.

\paragraph{Trace ideals.}
We write $\Sone$ and $\Stwo$ for the trace class and the
Hilbert--Schmidt class, with their usual norms \cite[Ch.~2]{Trace}.
We use the ideal property and
$\|AB\|_{\Sone}\le\|A\|_{\Stwo}\|B\|_{\Stwo}$.
On $L^2(I)$ the Hilbert--Schmidt norm is the $L^2(I^2)$ norm of
the kernel \cite[Lemma~6.9]{Teschl}. For $A,B\in\Stwo$,
polarization applied to $A$ and $B^*$ gives
\[
 \operatorname{tr}(AB)=\int_{I^2} A(y,z)B(z,y)\dd y\dd z .
\]

With $(f\otimes g)h=\langle h,g\rangle f$ \cite[p.~36]{Peterson},
we use the bilinear notation
\[
 f\otimes_b g:=f\otimes\overline g,\qquad
 [(f\otimes_b g)h](y)=f(y)\int_I g(z)h(z)\dd z .
\]
Its trace norm is $\|f\|_2\|g\|_2$. In particular, for
$e_k(y)=e^{\ii ky}$ the kernel $e^{\ii k(y+z)}$ in
Proposition~\ref{prop:transmitted} corresponds to $e_k\otimes_b e_k$.
For measurable $L^2(I)$-valued functions $f_s,g_s$ on an interval $J$,
the triangle inequality gives
\begin{equation}\label{trbound}
 \left\|\int_J f_s\otimes_b g_s\dd s\right\|_{\Sone}
 \le\int_J\|f_s\|_2\|g_s\|_2\dd s
\end{equation}
whenever the right side is finite.

\paragraph{Fredholm determinants.}
For $A\in\Sone$ we use the Fredholm determinant $\det(1+A)$.
It is Lipschitz on trace norm balls \cite[(4.1)]{Bornemann},
for example with constant $e^{1+2R}$ on the ball of radius $R$ about zero.
We recall two identities \cite[(1.2), (1.4)]{BCGNSZ}
\begin{align}
 \det((1+A)(1+B))&=\det(1+A)\det(1+B),\qquad A,B\in\Sone,
 \label{detmulti}\\
 \det(1+AB)&=\det(1+BA),\qquad A\text{ bounded},\quad B\in\Sone .
 \label{detcyc}
\end{align}
We also use Sylvester's identity $\det(I+AB)=\det(I+BA)$
when $A$ and $B$ are Hilbert--Schmidt maps between two Hilbert
spaces; both products are then trace class \cite[Ch.~3]{Trace}.
For $A\in\Stwo$ the Hilbert--Carleman determinant is given by
\cite[Ch.~9]{Trace}, \cite[(1.3)]{BCGNSZ}
\[
 \detreg(1+A)=\det\!\big((1+A)e^{-A}\big)
 =\prod_j(1+\lambda_j(A))e^{-\lambda_j(A)},
\]
where the nonzero eigenvalues are counted with algebraic multiplicity.
It is continuous in Hilbert--Schmidt norm and positive for $A=A^*$
with $1+A>0$. For $A\in\Sone$ it equals
$\det(1+A)e^{-\operatorname{tr}A}$. For $A,B\in\Stwo$ the product
formula reads \cite[(1.5)]{BCGNSZ}
\begin{equation}\label{det2product}
 \detreg\!\big((1+A)(1+B)\big)
 =\detreg(1+A)\detreg(1+B)\exp(-\operatorname{tr}AB).
\end{equation}

Finally, let $V\in\Stwo$ have kernel supported on $z\le y$ or on
$z\ge y$ in $I^2$. We claim that $\detreg(1+V)=1$. For $n\ge2$,
$V^{n-1}$ has the same triangularity as $V$, so
$V(y,z)V^{n-1}(z,y)=0$ a.e. The trace formula above gives
$\operatorname{tr}(V^n)=0$. By the Plemelj expansion
\cite[Sect.~3]{Bornemann},
\[
 \detreg(1+wV)=
 \exp\!\left(\sum_{n=2}^\infty
       \frac{(-1)^{n-1}w^n}{n}\operatorname{tr}(V^n)\right)=1
\]
for small $|w|$. Since the determinant is entire in $w$, the
identity holds for all $w$.

\subsection{The Marchenko method}\label{sec:march}
For the classical theory see Marchenko \cite[Ch.~3, Sect.~5]{Marchenko}
and Deift and Trubowitz \cite{DT}. Let $u(\cdot,t)$ be real and of
Schwartz class, with $t$ a parameter. We use the formulas of Egorova,
Gladka, Lange and Teschl \cite[Lemma~2.1, (2.9), (2.11)]{EGLT}
with both backgrounds zero. The right Jost solution has a real
transformation kernel $A_+$,
\begin{equation}\label{glmjost}
 \psi_+^t(y,k)=e^{\ii ky}+
 \int_y^\infty A_+(y,z;t)e^{\ii kz}\dd z,\quad
 A_+(y,y;t)=\frac12\int_y^\infty u(s,t)\dd s .
\end{equation}
Suppressing $t$, put $B(a,b)=A_+(a-b,a+b)$ for $b\ge0$. Then
\begin{equation}\label{goursat}
 B(a,b)=\frac12\int_a^\infty u(s)\dd s+
 \int_a^\infty\int_0^b u(r-s)B(r,s)\dd s\dd r .
\end{equation}
For each $x\in\R$ we have
\begin{equation}\label{Abound}
 |A_+(y,z;t)|\le C_{x,t}\int_{(y+z)/2}^\infty|u(s,t)|\dd s,
 \qquad z\ge y\ge x .
\end{equation}
By \cite[(2.5)--(2.6)]{EGLT}, $A_+$ and its first spatial
derivatives decrease rapidly as $y+z\to\infty$ in this region.

With $\kappa_j=\kappa_j(t)$ and the right scattering data of $u(\cdot,t)$, put
\begin{equation}\label{Fmarch}
 F_t(s)=\int_\R e^{\ii ks}R(k,t)\,\frac{\dd k}{2\pi}
          +\sum_j c_{{\rm R},j}^2(t)e^{-\kappa_j s}.
\end{equation}
Since $R(\cdot,t)\in L^1$ and $R(-k,t)=\overline{R(k,t)}$, $F_t$
is real, continuous and bounded on $[2x,\infty)$. With
$\gamma_j^+=c_{{\rm R},j}^2(t)$, the Marchenko equation
\cite[Lemma~2.9]{EGLT} reads
\begin{equation}\label{glmrow}
 A_+(y,z;t)+F_t(y+z)
 +\int_y^\infty A_+(y,s;t)F_t(s+z)\dd s=0,\qquad z\ge y ,
\end{equation}
where \eqref{Abound} gives the case $z=y$ by dominated convergence.
For the classical factorization associated with \eqref{glmrow}
see Albeverio, Hryniv and Mykytyuk \cite[p.~101, after (5.2)]{AHM}.

\begin{lemma}[Triangular factorization of $1+H_x$]\label{lem:triangular}
For $x\in\R$ and fixed $t$ define on $L^2(x,\infty)$
\begin{align*}
 (H_x f)(y)&=\int_x^\infty F_t(y+z)f(z)\dd z,\\
 (\mathcal T_x f)(y)&=f(y)+\int_y^\infty A_+(y,z;t)f(z)\dd z,\\
 (\mathcal T_x^* f)(y)&=f(y)+\int_x^y A_+(z,y;t)f(z)\dd z .
\end{align*}
Then $\mathcal T_x$ is boundedly invertible, $1+H_x$ is strictly
positive and
\begin{equation}\label{marchfactor}
 1+H_x=\mathcal T_x^{-1}(\mathcal T_x^{-1})^*,\qquad
 (1+H_x)^{-1}=\mathcal T_x^*\mathcal T_x .
\end{equation}
The operators $H_x$, $\mathcal T_x-1$ and $\mathcal T_x^{-1}-1$
are Hilbert--Schmidt. The last two are upper triangular.
\end{lemma}
\begin{proof}
By \eqref{Abound}, $V=\mathcal T_x-1$ is upper triangular and
Hilbert--Schmidt. Thus $\detreg(1+V)=1$ by Sect.~\ref{sec:hankel},
so $\mathcal T_x$ is invertible. By \eqref{glmrow} at $z=y$,
boundedness of $F_t$ on $[2x,\infty)$ and \eqref{Abound},
$F_t(2y)$ decreases rapidly as $y\to\infty$. Thus $H_x=H_x^*$ and
$\|H_x\|_{\Stwo}^2=\int_{2x}^\infty(s-2x)|F_t(s)|^2\dd s<\infty$.

By \eqref{glmrow}, $D=\mathcal T_x(1+H_x)-1$ is lower triangular.
Hence $\mathcal T_x(1+H_x)\mathcal T_x^*-1=D+V^*+DV^*$ is lower
triangular, self-adjoint and Hilbert--Schmidt. Its kernel therefore
vanishes off the diagonal, hence a.e. This proves \eqref{marchfactor}
and strict positivity. Also $\mathcal T_x^{-1}-1=D^*$.
\end{proof}
At $y=x$, \eqref{glmrow} uniquely determines $A_+(x,\cdot\,;t)$
in $L^2(x,\infty)$. Its continuous representative gives
$u(x,t)=-2\,\frac{\mathrm d}{\mathrm d x}A_+(x,x;t)$ by \eqref{glmjost}.
The left Marchenko equation follows by reflection.

\subsection{The classical inverse scattering transform for KdV}\label{sec:classical}
Let $p\in C_c^\infty(\R)$ be real. The classical solution
$u(\cdot,t)=S_t p$ is Schwartz and $\|u(\cdot,t)\|_2=\|p\|_2$
for all $t\in\R$ (see Kato \cite{KatoKdV} and the discussion
following Theorem~1.1 and (1.2) in \cite{KV}).

We use the classical evolution of the scattering data
\cite[Lemmas~2.1--2.2]{GT}, \cite[Lemma~5.3]{EGT}.
For zero backgrounds the free part of the Lax time operator \cite{Lax} satisfies
$-4\partial_x^3 e^{\pm\ii kx}=\pm4\ii k^3 e^{\pm\ii kx}$.
Thus the phases in \cite[(5.8)--(5.10)]{EGT} are
$\alpha_\pm=\pm4\ii k^3t$. Write $\xi_{x,t}(k)=e^{\ii(8k^3t+2kx)}$
as in \eqref{phase} and suppress the time argument at $t=0$. Then
\begin{align}
 T(k,t)&=T(k),\qquad \kappa_j(t)=\kappa_j,\nonumber\\
 R(k,t)&=\xi_{0,t}(k)R(k),&
 c_{{\rm R},j}^2(t)&=\xi_{0,t}(\ii\kappa_j)c_{{\rm R},j}^2,\label{righttime}\\
 L(k,t)&=\xi_{0,t}^{-1}(k)L(k),&
 c_{{\rm L},j}^2(t)&=\xi_{0,t}^{-1}(\ii\kappa_j)c_{{\rm L},j}^2.\label{lefttime}
\end{align}
The formulas for $R$ and $L$ hold for real $k\ne0$. The identity
for $T$ holds meromorphically in $\C_+$.
Since $\xi_{0,t}(\ii\kappa)=e^{8\kappa^3t}$, the right and left
Marchenko weights acquire the factors $e^{8\kappa_j^3t}$ and
$e^{-8\kappa_j^3t}$, respectively.

Let $t>0$. By \eqref{hankelunitary} and \eqref{rankpole}, the right
Marchenko operator $H_x$ with kernel $F_t(y+z)$ on $L^2(x,\infty)$
is unitarily equivalent to $\mathbb H_R[p](x,t)=\mathbb H(\varphi)$
with symbol \cite[(6.11), (6.23)]{GRH}
\begin{equation}\label{rightsymbol}
 \varphi(k)=\xi_{x,t}(k)R(k)+
 \sum_j\frac{c_{{\rm R},j}^2\,\xi_{x,t}(\ii\kappa_j)}{\kappa_j+\ii k}.
\end{equation}
We use the same notation for the two realizations. To include the
discrete sum in the integral, take $h>0$ above all the $\kappa_j$
and orient $\Gamma=\R+\ii h$ from left to right. Then
\begin{equation}\label{raisedF}
 F_t(y+z)=\int_\Gamma \xi_{(y+z)/2,t}(k)R(k)\,\frac{\dd k}{2\pi}.
\end{equation}
We continue the \emph{initial} reflection coefficient $R$.
Matching the left Jost solution beyond the support of $p$ and
using the left analogue of \eqref{jostvol} gives $R(\ell+\ii b)=O_h(1/|\ell|)$ as
$|\ell|\to\infty$, uniformly for $0\le b\le h$.
Since $|\xi_{0,t}(\ell+\ii b)|=e^{8tb^3-24tb\ell^2}$,
the integrals over the vertical sides tend to zero.
For $s=y+z$ the real-axis integral in \eqref{Fmarch} minus the
integral in \eqref{raisedF} is the sum over $j$ of
\[
 \ii\operatorname*{Res}_{k=\ii\kappa_j}
 \bigl(\xi_{s/2,t}(k)R(k)\bigr)
 =-c_{{\rm R},j}^2 e^{-\kappa_j s+8\kappa_j^3t}
\]
by Sect.~\ref{sec:scatter}. This cancels the discrete sum in
\eqref{Fmarch} by \eqref{righttime}.

For $k\in\Gamma$ the kernel $e^{\ii k(y+z)}$ has trace norm
$e^{-2hx}/(2h)$ on $L^2(x,\infty)$. Thus \eqref{trbound} gives
\[
 \|H_x\|_{\Sone}\le\frac{e^{-2hx}}{2h}
 \int_\Gamma |\xi_{0,t}(k)R(k)|\,\frac{|\dd k|}{2\pi}
 \longrightarrow0\qquad (x\to+\infty).
\]

\begin{proposition}[Dyson's formula {\cite{Dyson}}]\label{prop:dyson}
Let $p\in C_c^\infty(\R)$ be real, $t>0$ and $u(\cdot,t)=S_t p$.
The determinant \mbox{$D_R[p](x,t)=\det(1+\mathbb H_R[p](x,t))$}
is strictly positive,
tends to $1$ as $x\to+\infty$ and satisfies
\begin{equation}\label{dyson10}
 \partial_x\log D_R[p]=A_+(x,x;t)=\frac12\int_x^\infty u(s,t)\dd s,
 \qquad u=-2\partial_x^2\log D_R[p].
\end{equation}
\end{proposition}
\begin{proof}
Positivity follows from Lemma~\ref{lem:triangular} and the limit
from the trace norm estimate above. The second derivative formula
is \cite[(6.23)--(6.24)]{GRH}. Since $u(\cdot,t)\in L^1$,
$\partial_x\log D_R[p]$ has a limit at $+\infty$, necessarily zero
as $D_R[p]\to1$. Integration and \eqref{glmjost} give the first
identity.
\end{proof}

We call a real $p\in C_c^\infty(\R)$ \emph{split} if it vanishes
near zero. Both fragments are then smooth. Approximating separately
on the two open half-lines gives density of split potentials in
real $L^2(\R)$.

\section{The Separation of Infinities Principle}\label{sec:compact}
\subsection{The classical formula}
In \cite[(5.6), (7.4)--(7.6), (8.10)]{Hirota} fragmentation leads to a
splitting of the Marchenko operator. A relative determinant appears
there in (8.16).
At $t=0$ Bastille and Rybkin \cite[Thm.~8.1, (8.2)--(8.3)]{BR}
recover $q_-$ from $q_+$ and $R$ by the analogue of
\eqref{classicaltwo} for $x<0$.

We recall the separation of infinities principle of Grudsky and
Rybkin \cite[Thms.~5.1--5.2]{GR} for split initial data.
Let $q=q_++q_-$ with real $q_\pm\in C_c^\infty(\R_\pm)$.
Write $u=S_tq$, $u_+=S_tq_+$ and $\mathbb H_+=\mathbb H_R[q_+]$.
Choose $h>0$ so that $\Gamma=\R+\ii h$ lies above all bound state
poles of $q,q_+,q_-$.
With $G=R-R_+$ at time zero as in \eqref{fragG}, put
\begin{equation}\label{Phidef}
 \Phi(k)=-\frac1{2\pi\ii}\int_\Gamma
     \frac{\xi_{x,t}(s)G(s)}{s-k}\dd s,\qquad k\in\R .
\end{equation}

\begin{proposition}[Classical two-piece separation]\label{p:classicaltwo}
For every $x\in\R$ and $t>0$ we have
\[
 \mathbb H(\Phi)=\mathbb H_R[q](x,t)-\mathbb H_+(x,t).
\]
In particular, $\mathbb H(\Phi)$ is trace class and independent of
the choice of $h$ above these poles. The solution satisfies
\begin{equation}\label{classicaltwo}
 u=u_+-2\partial_x^2\log\det\!\left\{1+
       [1+\mathbb H_+(x,t)]^{-1}\mathbb H(\Phi)\right\}.
\end{equation}
\end{proposition}

We return to $L^2(x,\infty)$ to separate the two exponentials.
Subtracting \eqref{raisedF} for $q_+$ from the same formula for $q$
gives
\begin{equation}\label{diffker}
 [\mathbb H(\Phi)](y,z)=\int_\Gamma \xi_{0,t}(k)G(k)\,
 e^{\ii ky}e^{\ii kz}\,\frac{\dd k}{2\pi},\qquad y,z\ge x .
\end{equation}

\subsection{Removing the inverse from the determinant}\label{sec:compactidentity}
To pass to the $L^2$ limit we remove the inverse from \eqref{classicaltwo}.
On $L^2(x,\infty)$ the transformation operator $\mathcal T_x$ acts
directly on the two exponentials in \eqref{diffker}. Fragmentation
then supplies one transmission factor for each Jost solution.

\begin{proposition}[The relative determinant in terms of transmitted waves]\label{prop:transmitted}
Let $q_\pm\in C_c^\infty(\R_\pm)$ be real, $q=q_++q_-$, $x\in\R$
and $t>0$. Choose $\Gamma=\R+\ii h$ above the bound state poles of
$q,q_+,q_-$ and define $\Phi$ by \eqref{Phidef}. For $u_+=S_tq_+$
let $H_x=\mathbb H_+(x,t)$ and $\mathcal T_x$ be the operators of
Lemma~\ref{lem:triangular} and $\psi_+^t$ the right Jost solution.

\smallskip\noindent
\textup{(i)} On $L^2(x,\infty)$ put
$K_x^{\rm cl}=\mathcal T_x\mathbb H(\Phi)\mathcal T_x^*$.
Then $K_x^{\rm cl}$ is trace class, $1+K_x^{\rm cl}$ is strictly
positive and
\begin{equation}\label{cyclic}
 \frac{D_R[q]}{D_R[q_+]}
 =\det\!\left(1+(1+H_x)^{-1}\mathbb H(\Phi)\right)
 =\det(1+K_x^{\rm cl})>0 .
\end{equation}

\noindent
\textup{(ii)} With the scattering data and Weyl functions at time zero, put
\begin{equation}\label{coeff}
 a(k)=\frac{R_-(k)}{1-L_+(k)R_-(k)}
 =\frac{(\ii k-m_-(k^2))(\ii k+m_+(k^2))}
        {2\ii k\,[m_+(k^2)+m_-(k^2)]}.
\end{equation}
Let $T_+$ be the transmission coefficient of $q_+$. Away from its poles define
\begin{equation}\label{transmitted}
 Z_y^{\rm cl}(k)=e^{-\ii ky}T_+(k)\psi_+^t(y,k),\qquad y\in\R,\quad \Im k\ge0 .
\end{equation}
In terms of this normalized transmitted wave, $K_x^{\rm cl}$ has the kernel
\begin{equation}\label{compact}
 K_x^{\rm cl}(y,z)=\int_\Gamma \xi_{(y+z)/2,t}(k)\,a(k)
            Z_y^{\rm cl}(k)Z_z^{\rm cl}(k)\,\frac{\dd k}{2\pi},\qquad y,z\ge x .
\end{equation}
In particular,
\[
 (S_tq)(x)=u_+(x,t)-2\partial_x^2\log\det(1+K_x^{\rm cl}).
\]
\end{proposition}

\begin{proof}
\textup{(i)} By Proposition~\ref{p:classicaltwo},
$\mathbb H(\Phi)=\mathbb H_R[q]-H_x$ is trace class, hence so is
$K_x^{\rm cl}$. By Lemma~\ref{lem:triangular},
\[
 1+K_x^{\rm cl}=\mathcal T_x(1+\mathbb H_R[q])\mathcal T_x^*>0 .
\]
For the first equality in \eqref{cyclic} factor $1+H_x$ on the left
in $1+\mathbb H_R[q]$ and use \eqref{detmulti}. For the second use $(1+H_x)^{-1}=\mathcal T_x^*\mathcal T_x$ and
\eqref{detcyc} with $A=\mathcal T_x^*$ and
$B=\mathcal T_x\mathbb H(\Phi)\in\Sone$.
Now apply \eqref{classicaltwo}.

\smallskip\noindent
\textup{(ii)} With $e_k(y)=e^{\ii ky}$, \eqref{diffker} reads
\[
 \mathbb H(\Phi)=\int_\Gamma \xi_{0,t}(k)G(k)
       (e_k\otimes_b e_k)\,\frac{\dd k}{2\pi}.
\]
The estimate following \eqref{raisedF} applies to both terms of
$G=R-R_+$, so the integral converges in trace norm. We may therefore
apply $C\mapsto\mathcal T_x C\mathcal T_x^*$ under the integral.
Since $A_+$ is real by \eqref{goursat}, $\mathcal T_x$ commutes
with conjugation. Thus \eqref{glmjost} gives
\[
 \mathcal T_x(e_k\otimes_b e_k)\mathcal T_x^*
 =\mathcal T_xe_k\otimes\overline{\mathcal T_xe_k}
 =\psi_+^t(\cdot,k)\otimes_b\psi_+^t(\cdot,k).
\]
Thus both Jost solutions enter at the same $k$, giving
\[
 K_x^{\rm cl}(y,z)=\int_\Gamma \xi_{0,t}(k)G(k)
 \psi_+^t(y,k)\psi_+^t(z,k)\,\frac{\dd k}{2\pi}.
\]
Trace norm convergence implies convergence of the kernels in
$L^2((x,\infty)^2)$ by Sect.~\ref{sec:hankel}. By \eqref{glmjost} and \eqref{Abound},
$|\psi_+^t(y,k)|\le C_{x,t,h}e^{-hy}$ for $k\in\Gamma$, $y\ge x$.
Gaussian decay on $\Gamma$ therefore gives a continuous kernel
up to and including the diagonal.

Substitution of \eqref{dr} gives the second expression in
\eqref{coeff}. By \eqref{fragG}, $G=T_+^2a$. Since $T_+$ is
independent of time by \eqref{righttime}, \eqref{compact} follows from \eqref{transmitted} and
\[
 G(k)\psi_+^t(y,k)\psi_+^t(z,k)
 =a(k)\bigl[T_+(k)\psi_+^t(y,k)\bigr]\bigl[T_+(k)\psi_+^t(z,k)\bigr]
 =a(k)e^{\ii k(y+z)}Z_y^{\rm cl}(k)Z_z^{\rm cl}(k).
\qedhere
\]
\end{proof}

\begin{remark}[The right fragment as a background]\label{rem:finitegap}
In the reconstruction of Egorova, Grunert and Teschl
\cite[Thm.~1.1, (5.12)--(5.14)]{EGT} the Marchenko kernel also
contains products of two background solutions. Their right
background $p_+$ is finite-gap. Ours is the solution $u_+=S_tq_+$
on the whole line. We can put their reconstruction in determinant form.

Fix $t\in\R$. Denote their real right Marchenko and transformation
kernels by $F(y,z)=F_+^{\rm EGT}(y,z,t)$ and $K(y,z)=K_+(y,z,t)$. On $L^2(x,\infty)$ let
$\mathcal F_{+,x}$ have kernel $F(y,z)$ and let $V$ have kernel
$K(y,z)$ for $z>y$ and zero otherwise. By \cite[(1.3)]{EGT}
and the estimates of Boutet de Monvel, Egorova and Teschl
\cite[Lemmas~A.2--A.3, (A.20)--(A.21), (A.30)--(A.31)]{BET},
for $z\ge y\ge x$ and every $N>0$,
\[
 |K(y,z)|+|F(y,z)|+|\partial_y F(y,z)|+|\partial_z F(y,z)|
 \le C_{N,x,t}(1+y+z-2x)^{-N}.
\]
Indeed $v=q(\cdot,t)-p_+(\cdot,t)$ and $v'$ are integrable at
$+\infty$ with all polynomial weights, and
$|v(w)|\le\int_w^\infty|v'(s)|\dd s$. By symmetry the bounds for
$F$ hold on the whole square. Thus $V\in\Stwo$ and
\[
 \mathcal F_{+,x}=-\int_x^\infty
 \mathbf1_{(x,s)}\otimes_b\partial_sF(s,\cdot)\dd s,
 \qquad
 \operatorname{tr}\mathcal F_{+,x}=\int_x^\infty F(y,y)\dd y .
\]
Indeed, the trace norm of the integrand is bounded by
$C\sqrt{s-x}(1+s-x)^{1/2-N}$, integrable for $N>2$.
Thus \eqref{trbound} applies, and taking traces under the integral
sign gives the diagonal formula.

By the Marchenko equation \cite[(5.13)]{EGT},
$(1+V)(1+\mathcal F_{+,x})-1$ is lower triangular, whereas $V$ is
upper triangular. Thus Sect.~\ref{sec:hankel} and \eqref{det2product} give
\[
 1=\detreg\big((1+V)(1+\mathcal F_{+,x})\big)
 =\det(1+\mathcal F_{+,x})
  \exp\{-\operatorname{tr}\mathcal F_{+,x}-\operatorname{tr}(V\mathcal F_{+,x})\}.
\]
The trace formula of Sect.~\ref{sec:hankel} and the Marchenko equation
on the diagonal, obtained by continuity, yield
\[
 \begin{aligned}
 \operatorname{tr}\mathcal F_{+,x}+\operatorname{tr}(V\mathcal F_{+,x})
 &=\int_x^\infty\!\left(F(y,y)+\int_y^\infty K(y,s)F(s,y)\dd s\right)\dd y\\
 &=-\int_x^\infty K(y,y)\dd y .
 \end{aligned}
\]
Hence $\det(1+\mathcal F_{+,x})=\exp\{-\int_x^\infty K(y,y)\dd y\}>0$.
Differentiating at the lower endpoint gives
$\partial_x\log\det(1+\mathcal F_{+,x})=K(x,x)$
(cf.\ \cite[(1.3)]{TW}). Formula (5.14) of \cite{EGT} now reads
\[
 q(x,t)=p_+(x,t)-2\partial_x^2\log\det(1+\mathcal F_{+,x}).
\]
In \eqref{compact} the corresponding operator is $K_x^{\rm cl}$,
with the two factors $T_+$ supplied by fragmentation.
For a finite-rank analogue obtained by inserting eigenvalues see
Gesztesy and Teschl \cite[Thm.~4.1, (4.1), (4.5)]{GeszTeschl}.
\end{remark}

\subsection{Recovering the transmitted wave from the left}\label{sec:transmitted}
The product $T_+\psi_+^t$ in \eqref{transmitted} allows us to change
the direction of incidence on the same right fragment $q_+$ of
Proposition~\ref{prop:transmitted}. For $u_+=S_tq_+$ put
$M_y^{\rm cl}(k)=e^{\ii ky}\psi_-^t(y,k)$ and use \eqref{transmitted}
also at $t=0$. By the second relation in \eqref{basic} and
\eqref{righttime}--\eqref{lefttime},
\begin{equation}\label{leftscattering}
 Z_y^{\rm cl}(s)=M_y^{\rm cl}(-s)+\xi_{y,t}^{-1}(s)L_+(s)M_y^{\rm cl}(s),
 \qquad s\in\R\setminus\{0\}.
\end{equation}
At $y=t=0$ we have $M_0^{\rm cl}=1$ since the left half-line
is free. By \eqref{dr} and meromorphic continuation,
\[
 Z_0^{\rm cl}(k)=T_+(k)\psi_+(0,k)=1+L_+(k)
 =\frac{2\ii k}{\ii k+m_+(k^2)} .
\]
Thus $m_+$ gives the product directly.

\paragraph{The two projections.}
With incidence from the left fixed, we pass to the Hardy space
realization. Put $b_y=\xi_{y,t}^{-1}L_+M_y^{\rm cl}$.
By \eqref{polecond} and \eqref{lefttime} the sum of the principal
parts of $Z_y^{\rm cl}$ is
\[
 \Pi_y(k)=\sum_j
 \frac{\ii c_{{\rm L},j}^2\,\xi_{y,t}^{-1}(\ii\kappa_j)
             M_y^{\rm cl}(\ii\kappa_j)}{k-\ii\kappa_j}.
\]
Since $\Pi_y\in H^2_-$ on the boundary and
$M_y^{\rm cl}-1,Z_y^{\rm cl}-1-\Pi_y\in H^2_+$, subtracting one
from \eqref{leftscattering} and projecting gives
\[
 \Pi_y=\mathbb J(M_y^{\rm cl}-1)+\mathbb P_-b_y,\qquad
 Z_y^{\rm cl}-1-\Pi_y=\mathbb P_+b_y .
\]
Applying $\mathbb J$ to the first identity gives the left Marchenko
equation \eqref{hardy} in $H^2_+$ for the Fourier transform of the
left transformation kernel. Indeed, by reflection in \eqref{glmjost},
\[
 M_y^{\rm cl}(k)-1=\int_0^\infty e^{\ii ks}A_-(y,y-s;t)\dd s .
\]
See \cite[(6.15)--(6.21)]{GRH} for right incidence and
\cite[Prop.~4.1]{AR} for the left symbol. The second projection
recovers $Z_y^{\rm cl}$ by Cauchy evaluation and addition of $\Pi_y$
as in \eqref{Z}. We justify both steps in Sect.~\ref{sec:agreement}.

\paragraph{Cancellation at the origin.}
At $y=t=0$ the first projection gives $\mathbb P_-L_+=\Pi_0$.
For smooth split data $L_+-\Pi_0\in H^\infty_+$ by
Sect.~\ref{sec:agreement}. Thus \eqref{rankpole} gives
\[
 \mathbb J\mathbb P_-(L_+ f)+\int h_\kappa f(\ii\kappa)\dd\mu(\kappa)=0,
 \qquad f\in H^2_+,\qquad h_\kappa(s)=\frac{\ii}{s+\ii\kappa},
\]
where $\mu$ is the left norming measure of $q_+$ given by \eqref{poleweight}.
Proposition~\ref{prop:freecancel} extends the cancellation to real
$L^2$ data by a contour and weighted kernel estimate. For right incidence the
remainder $\mathbb H_+(0,0)$ has norm bounded away from zero along
smooth approximations to any nonzero $q_+$ by
Proposition~\ref{prop:rightnonvanishing}.

\paragraph{Passage to the limit.}
For real $q\in L^2$ take real $p_{\pm,n}\in C_c^\infty(\R_\pm)$
converging to $q_\pm$ in $L^2$ and put $p_n=p_{+,n}+p_{-,n}$.
Use the subscript $n$ and omit $\mathrm{cl}$ on $M_{y,n},Z_{y,n},K_{x,n}$.
By Proposition~\ref{prop:weakcontour} and Theorem~\ref{prop:weakdata},
$L_{+,n}\to L_+$ uniformly on a common admissible $\Gamma$
and in the weighted norm of \eqref{rconv} on $\R$.

The continuation of $R_{+,n}$ can grow even when $p_{+,n}\to0$.
Take the nonnegative sequence supported in $(n,2n)$ in the proof of
Proposition~\ref{prop:rightdivergence}. At $k=\ii h\in\Gamma$ write
$T=T_{+,n}(\ii h)\to0$. For the initial Jost solutions of $p_{+,n}$
put $\dd\nu_\pm(s)=T p_{+,n}(s)e^{\pm hs}\psi_{\pm,n}(s,\ii h)\dd s/(2h)$.
By \eqref{jostvol} and its reflection these measures are positive.
Matching the free exponentials gives $\int\dd\nu_\pm=1-T$ and
\[
 -L_{+,n}(\ii h)=\int e^{-2hs}\dd\nu_+(s)\le e^{-2hn}(1-T),\qquad
 -R_{+,n}(\ii h)=\int e^{2hs}\dd\nu_-(s)\ge e^{2hn}(1-T).
\]
For this sequence $\|(1+H_{x,n})^{-1}\|=\|\mathcal T_{x,n}\|^2$
also diverges by \eqref{marchfactor} and Proposition~\ref{prop:rightdivergence}. For general approximants we use \eqref{cyclic} and
prove trace norm convergence of $K_{x,n}$, controlling $a_n$ by
\eqref{coeff} and $Z_{y,n}$ by \eqref{hardy}--\eqref{Z}. The bound
\eqref{loglower} keeps the limiting determinant positive and permits
passage to the distributional second derivatives.

\section{Main Results}\label{sec:direct}
Theorem~\ref{thm:direct} gives the reconstruction directly in terms of
the two initial Weyl functions. Its integral formulation does not
require the Hardy space notation introduced first. The proof uses a bounded contour
indentation and the vanishing of the kernel on the initial free half-line.

\subsection{The left Marchenko equation in Hardy space}
Throughout this construction, $\mathbb H^{\rm L}_y$ is the left Marchenko
operator associated with the right initial fragment $q_+$. The superscript
denotes the direction of incidence. Its Hardy-space and integral
realizations represent the same operator.

Let $(m_+,m_-)=\W(q)$ for a real $q\in L^2(\R)$ and fix $t\ge0$.
The admissibility of a prescribed pair is discussed in
Sect.~\ref{sec:main}. Define $L_+,R_-$ by \eqref{dr}, $a$ by
\eqref{coeff} and $N$ by \eqref{specenergy}. Put
\[
 M=1+\sqrt{N(m_+)+N(m_-)},\qquad b=(M/2)^{2/3},\qquad
 \Gamma=\R+\ii h,\qquad h^{3/2}\ge8M .
\]
All bound state parameters of $q$ and its two fragments are at most
$b<h$ by Sect.~\ref{sec:contour}. Only the right fragment enters
the following Marchenko equation. Its left norming measure is
\[
 \mu=\sum_j c_{{\rm L},j}^2\delta_{\kappa_j},\qquad
 m_+(-\kappa_j^2)=\kappa_j>0,\qquad
 c_{{\rm L},j}^2=\frac{2\kappa_j}{1+2\kappa_j m_+'(-\kappa_j^2)}
\]
by \eqref{poleweight}. The sum extends over all positive roots and
may be empty or infinite.

For $y\in\R$ put $w(k)=\xi_{y,t}^{-1}(k)=e^{-\ii(2ky+8k^3t)}$.
On $H^2_+$ consider the operator
\begin{equation}\label{leftop}
 \mathbb H^{\rm L}_y f=\mathbb J\mathbb P_-(w L_+ f)
 +\int w(\ii\kappa)h_\kappa f(\ii\kappa)\dd\mu(\kappa),
 \qquad h_\kappa(s)=\frac{\ii}{s+\ii\kappa}.
\end{equation}
The discrete term $B_y$ is defined by the bounded form
\[
 \langle B_y f,g\rangle=2\pi\int e^{2\kappa y-8\kappa^3t}
 f(\ii\kappa)\overline{g(\ii\kappa)}\dd\mu(\kappa).
\]
Indeed, \eqref{poles} gives
$\int|f(\ii\kappa)|^2\dd\mu(\kappa)\le(2\pi)^{-1}\|f\|_{H^2_+}^2$.
Truncation to $\kappa>\delta$ gives strong operator convergence as
$\delta\downarrow0$ by \eqref{poles}.

The left Marchenko equation is
\begin{equation}\label{hardy}
 (I+\mathbb H^{\rm L}_y)(M_y-1)=-\mathbb H^{\rm L}_y1,\qquad
 M_y-1\in H^2_+ .
\end{equation}
The notation on the right means substitution in \eqref{leftop},
since $1\notin H^2_+$. The first term is defined by $L_+\in L^2$.
The second converges absolutely in $H^2_+$ since
$\|h_\kappa\|_2=\sqrt{\pi/\kappa}$ and
$\int\kappa^{-1/2}\dd\mu\le4\sqrt b$ by \eqref{poles}. At $y=t=0$ the two operators
in \eqref{leftop} cancel. Proposition~\ref{prop:freecancel} proves
the Hilbert--Schmidt estimate and unique solvability of \eqref{hardy}.

Following the second projection in Sect.~\ref{sec:transmitted},
we define the normalized transmitted wave on $\Gamma$ by
\begin{equation}\label{Z}
 Z_y(k)=1+\frac1{2\pi\ii}\int_\R\frac{w(s)L_+(s)M_y(s)}{s-k}\dd s
 +\int\frac{\ii w(\ii\kappa)M_y(\ii\kappa)}{k-\ii\kappa}\dd\mu(\kappa).
\end{equation}
Both integrals converge absolutely. For the first use
$(s-k)^{-1}\in L^2(\R_s)$ and $L_+M_y\in L^2$ since
$L_+\in L^2\cap L^\infty$ and $M_y-1\in H^2_+$. For the second use $|k-\ii\kappa|\ge h-b$,
finiteness of $\mu$ and \eqref{poles}, which gives $M_y(\ii\cdot)\in L^2(\mu)$.

For $q_+\in C_c^\infty(0,\infty)$, Sect.~\ref{sec:agreement} gives
$M_y=M_y^{\rm cl}$ and $Z_y(k)=e^{-\ii ky}T_+(k)\psi_+^t(y,k)$.
For general data \eqref{Z} uses $m_+$ alone. By \eqref{point} the
classical transmitted waves converge to $Z_y$ on $\Gamma$ under
$L^2$ approximation. For real-axis values see Corollary~\ref{cor:realwaves}.

For the reconstruction it is convenient to work on $L^2(-\infty,y)$.
By \eqref{hankelunitary} and \eqref{rankpole} the unitary map
\[
 g\longmapsto\frac1{\sqrt{2\pi}}\int_{-\infty}^y
                  e^{\ii k(y-s)}g(s)\dd s
\]
takes the operator with kernel $F_+((s+z)/2,t)$ in \eqref{fragdiag}
to \eqref{leftop}. We use $\mathbb H^{\rm L}_y$ for both realizations.
Proposition~\ref{prop:twowaves} relates the two waves to a single
row of the integral equation.

\subsection{The inverse scattering transform}
\begingroup
\setlength{\abovedisplayskip}{6pt plus 1pt minus 1pt}
\setlength{\belowdisplayskip}{6pt plus 1pt minus 1pt}
\setlength{\abovedisplayshortskip}{3pt}
\setlength{\belowdisplayshortskip}{4pt}
\begin{theorem}[Reconstruction and stability from two Weyl functions]\label{thm:direct}
Let $q\in L^2(\R)$ be real and $q_\pm=q\mathbf1_{\R_\pm}$, where
$\R_\pm=\{x:\pm x>0\}$. The two Weyl functions of $q$ at time zero
determine the KdV solutions with initial data $q$ and $q_+$ as follows.

\smallskip\noindent
\textup{Spectral data.}
For $\Im z>0$ let $\Psi_\pm$ be nonzero solutions of
$-\Psi_\pm''+q\Psi_\pm=z\Psi_\pm$ square integrable at $\pm\infty$,
respectively. Put
\[
 m_\pm(z)=\pm\frac{\Psi_\pm'(0,z)}{\Psi_\pm(0,z)},\qquad
 L_+(k)=\frac{\ii k-m_+(k^2)}{\ii k+m_+(k^2)},\qquad
 R_-(k)=\frac{\ii k-m_-(k^2)}{\ii k+m_-(k^2)} .
\]
The prime on $\Psi_\pm$ denotes differentiation in $x$.
Use $m_\pm(\bar z)=\overline{m_\pm(z)}$ and meromorphic continuation
across the negative energy axis. For real $k$ use the boundary values
from $\Im k>0$, defined a.e. For either Weyl function $m$ write
$\Lambda(m)=\{\kappa>0:m(-\kappa^2)=\kappa\}$.
Sums over these sets may be infinite and an empty sum is zero.

Choose the line $\Gamma=\R+\ii h$, oriented from left to right,
with $h^{3/2}\ge8(1+\|q\|_2)$. An upper bound for $\|q\|_2$ suffices.
Also choose $a>2h$ and let $\Sigma_a$ be the real line with
$[-a,a]$ replaced by the upper semicircle, oriented from $-a$ to $a$.
The norm is given by $\|q\|_2^2=N(m_+)+N(m_-)$, where
\[
 N(m)=\frac{16}{3}\sum_{\kappa\in\Lambda(m)}\kappa^3+
 \frac8\pi\int_0^\infty k^2\log
 \frac{|\ii k+m(k^2+\ii0)|^2}{4k\,\Im m(k^2+\ii0)}\dd k .
\]

\smallskip\noindent
\textup{The right fragment.}
Fix $t\ge0$. For $x\in\R$ define $F_+$, the integral operator
$\mathbb H^{\rm L}_x$ on $L^2(-\infty,x)$ and $\tau_+$ by
\begin{equation}\label{fragdiag}
 \begin{aligned}
 F_+(x,t)&=\int_{\Sigma_a}e^{-\ii(2kx+8k^3t)}L_+(k)\frac{\dd k}{2\pi},\\
 \mathbb H^{\rm L}_x(s,z)&=F_+\bigl((s+z)/2,t\bigr),\qquad s,z<x,\\
 \tau_+(x,t)&=\detreg(I+\mathbb H^{\rm L}_x)
          \exp\!\left\{\int_0^x F_+(s,t)\dd s\right\}.
 \end{aligned}
\end{equation}
The integral is independent of the chosen admissible indentation.
Its equivalent real-axis formula, including the discrete spectrum,
is \eqref{fragreal}. With $\det$ denoting the Fredholm determinant we use
$\detreg(I+A)=\det((I+A)e^{-A})$.

\smallskip\noindent
\textup{The transmitted wave.}
Write $F=F_+(\cdot,t)$. For each $y\in\R$ put
$f_y(z)=F((y+z)/2)$ for $z<y$. The \emph{left Marchenko row} is
$r_y=(I+\mathbb H^{\rm L}_y)^{-1}f_y$ in $L^2(-\infty,y)$;
equivalently, it solves
\begin{equation}\label{marchenko-row}
 r_y(z)=F\bigl((y+z)/2\bigr)
       -\int_{-\infty}^y F\bigl((s+z)/2\bigr)r_y(s)\dd s,\qquad z<y .
\end{equation}
The same right-hand side defines its continuous representative and
extension to all $z\in\R$, with the integration interval fixed at
$(-\infty,y)$. In particular, $r_y(y)$ is the value of this continuous
extension. The subscript $y$ indexes the row and its integration endpoint;
time dependence is suppressed.
On $\Gamma$ put
\[
 Z_y(k)=1+\int_y^\infty e^{\ii k(z-y)}r_y(z)\dd z .
\]

\smallskip\noindent
\textup{Adding the left fragment.}
Once $\Gamma$ is fixed, we need $m_-$ only through
\[
 a(k)=\frac{R_-(k)}{1-L_+(k)R_-(k)},\qquad k\in\Gamma .
\]
On $L^2(x,\infty)$ form the operator $K_x$ with kernel
\begin{equation}\label{K}
 K_x(y,z)=\int_\Gamma e^{\ii(k(y+z)+8k^3t)}
             a(k)Z_y(k)Z_z(k)\,\frac{\dd k}{2\pi},\qquad y,z>x ,
\end{equation}
and put $\mathcal J(x,t)=\det(I+K_x)$.

\begin{samepage}
\smallskip\noindent
\textup{(i) Solvability.} All sums and integrals in this construction converge
absolutely. The operator $\mathbb H^{\rm L}_x$ is Hilbert--Schmidt
and $K_x$ is trace class. Both are self-adjoint.
Both $I+\mathbb H^{\rm L}_x$ and $I+K_x$ are strictly positive.
The row equation is uniquely solvable in $L^2(-\infty,y)$.
Its right-hand side extends the solution continuously to $\R$. Both $\tau_+$ and $\mathcal J$ are strictly positive.
The operator $K_x$ is independent of the chosen admissible height.
\par\end{samepage}

\smallskip\noindent
\textup{(ii) Reconstruction.}
For $t\ge0$ the solutions of the Korteweg--de Vries equation
$u_t-3\partial_x(u^2)+u_{xxx}=0$ with initial data $q_+$ and $q$
are given, respectively, by
\begin{align}
 u_+&=-2\partial_x^2\log\tau_+,\label{fragrec}\\
 u&=-2\partial_x^2\log\{\tau_+\mathcal J\}
     =u_+-2\partial_x^2\log\mathcal J .\label{tworec}
\end{align}
The equation and the spatial derivatives are understood in the sense
of distributions.
At time zero,
\[
 \log\{\tau_+(x,0)\mathcal J(x,0)\}
        =-\tfrac12\int_0^x(x-s)q(s)\dd s .
\]
For $t<0$ use the formula for the full solution at $(-x,-t)$
with the pair $(m_-,m_+)$ for $u$ and $(m_0,m_+)$ for $u_+$,
where $m_0(z)=\ii\sqrt z$, $\Im\sqrt z>0$.

\smallskip\noindent
\textup{(iii) Strong convergence.}
Both fields belong to $C(\R;L^2(\R))$ and preserve their respective
$L^2$ norms. For real $q_n\in L^2(\R)$ with Weyl functions
$m_{\pm,n}$, the condition $q_n\to q$ in $L^2(\R)$ is equivalent to
\[
 \begin{gathered}
 m_{\pm,n}\longrightarrow m_\pm\quad\text{locally uniformly on }\{\Im z>0\},\\
 N(m_{+,n})+N(m_{-,n})\longrightarrow N(m_+)+N(m_-).
 \end{gathered}
\]
Under these equivalent conditions, for every $0<T<\infty$,
\[
 u_n\longrightarrow u,\qquad u_{+,n}\longrightarrow u_+
                 \quad\text{in }C([-T,T];L^2(\R)).
\]
The reconstruction is the unique continuous extension of the classical
KdV flow from real Schwartz data to real $L^2(\R)$. In particular,
every smooth compactly supported approximation in $L^2$ gives the
same limiting solution.
\end{theorem}
\endgroup

\begin{corollary}[Stability of the two determinants]\label{cor:detstability}
Let $q_n\to q$ as in Theorem~\ref{thm:direct}\textup{(iii)}.
Use one admissible line for the sequence and its limit. For each $d\in\R$ and $0<T<\infty$,
\[
 \sup_{\substack{x\le d\\0\le t\le T}}
 \|\mathbb H^{\rm L}_{x,n}(t)-\mathbb H^{\rm L}_x(t)\|_{\Stwo}
 +\sup_{\substack{x\ge d\\0\le t\le T}}
 \|K_{x,n}(t)-K_x(t)\|_{\Sone}\longrightarrow0 .
\]
With the normalizations of Theorem~\ref{thm:direct},
\[
 \begin{aligned}
 \log\tau_{+,n}&\longrightarrow\log\tau_+
        &&\text{in }C([0,T];H^2_{\rm loc}(\R)),\\
 \log\mathcal J_n&\longrightarrow\log\mathcal J
        &&\text{in }C([0,T];H^2(d,\infty)).
 \end{aligned}
\]
The second spatial derivatives of both logarithms converge in $C([0,T];L^2(\R))$.
\end{corollary}

The formula for $N$ is the sum rule \eqref{specenergy}.
For the equivalence in Theorem~\ref{thm:direct}\textup{(iii)},
suppose the two spectral conditions hold. The second gives convergence of the norms.
By Lemma~\ref{l:weak} and half-line uniqueness, the first identifies
every weak cluster point with $q$. This proves strong convergence.
The converse follows from the same lemma and the sum rule.
The norm condition is essential. Translating a nonzero compactly
supported profile to $+\infty$ gives the free Weyl pair in the limit
by Lemma~\ref{l:weak}, while the norm stays constant.

The initial data can equivalently be given by the a.e.\ values of
$L_+$ and $R_-$ on the positive half-axis (Sect.~\ref{sec:scatter}).
For admissibility of the pair see Sect.~\ref{sec:main}.

\begin{proposition}[The two waves from one Marchenko row]\label{prop:twowaves}
Let $q_+\in L^2(0,\infty)$ be real and extended by zero to the left.
Let $t\ge0$, $y\in\R$ and let $b\ge0$ bound the support of $\mu$.
In terms of the extended row $r_y$ of Theorem~\ref{thm:direct}
the waves of \eqref{hardy} and \eqref{Z} are given by
\begin{align}
 M_y(k)&=1-\int_{-\infty}^y e^{\ii k(y-z)}r_y(z)\dd z,
                         &&\Im k>0,\label{row-left-wave}\\
 Z_y(k)&=1+\int_y^\infty e^{\ii k(z-y)}r_y(z)\dd z,
                         &&\Im k>b .\label{row-transmitted-wave}
\end{align}
Both integrals converge absolutely in the indicated regions.
The second formula extends meromorphically to $\C_+$ by \eqref{Z}.
\end{proposition}

For smooth compactly supported right-fragment data,
$r_y(z)=-A_-(y,z;t)$ on $z<y$, as shown in Sect.~\ref{sec:background}.
Formulas \eqref{row-left-wave} and \eqref{row-transmitted-wave} use
opposite sides of the continuous extension defined by \eqref{marchenko-row}.

\begin{remark}
Formula \eqref{fragrec} uses $m_+$ alone and requires no solution of
an integral equation. We derive the diagonal correction in
Sect.~\ref{sec:background}. The lower limit zero in \eqref{fragdiag} fixes
an $x$-independent factor. Equivalently
\[
 u_+=-2\partial_x^2\log\detreg(I+\mathbb H^{\rm L}_x)-2\partial_x F_+ .
\]
If the row is computed, its value at the endpoint gives
$\partial_x\log\tau_+(x,t)=r_x(x)$ by Sect.~\ref{sec:background}.
For $K_x$ one solves a single row equation at each $y$.
The product in \eqref{K} is bilinear.

For each $\eta\in C_c^\infty(\R)$ we have
\begin{equation}\label{pairing10}
 \begin{aligned}
 \langle u_+(\cdot,t),\eta\rangle
 &=-2\int_\R \log\detreg(1+\mathbb H^{\rm L}_x)\,\eta''(x)\dd x
      +2\int_\R F_+(x,t)\eta'(x)\dd x,\\
 \langle u(\cdot,t)-u_+(\cdot,t),\eta\rangle
 &=-2\int_{\R}\log\mathcal J(x,t)\,\eta''(x)\dd x .
 \end{aligned}
\end{equation}
Thus neither formula requires differentiation of a rough Hankel symbol.
Proposition~\ref{prop:series} below gives an absolutely convergent series
for $\mathcal J$. The approximating potentials do not
enter the prescription. The initial value can also be obtained from
the samples in Theorem~\ref{main}.
\end{remark}

\subsection{Comparison with the robust IST of Bilman and Miller}\label{sec:BM}

In the focusing NLS problem with nonzero boundary conditions, Bilman
and Miller \cite[Sect.~2, Prop.~2.3 and Thm.~2.4]{BM} choose a disk
containing the poles and spectral singularities of the Beals--Coifman
matrix. Inside the disk they use a fundamental matrix normalized at a
finite point. Its connection with the exterior solution supplies the
jump on the circle. The resulting Riemann--Hilbert problem requires
neither individual residue conditions nor a prescribed singular behavior
at the branch points. A prescribed jump remains on the branch cut.
The reflection coefficient enters on the two exterior real rays. In their direct construction the perturbation
of the unit background and its first derivative are integrable.

For KdV, fix $m_+$ and an admissible line $\Gamma$.
The remaining information required by \eqref{K} is a single
resolvent difference. Write $\mathfrak g_p(k)=G_p(0,0;k^2)$
and abbreviate $m_\pm=m_\pm(k^2)$. By \eqref{diaggreen}, on $\Gamma$,
\[
 \mathfrak g_q=-\frac1{m_++m_-},\qquad
 \mathfrak g_{q_+}=-\frac1{m_++\ii k}.
\]
Taking the difference and using \eqref{coeff} gives
\begin{equation}\label{eq:greencomp}
 a(k)=-\frac{(\ii k+m_+)^2}{2\ii k}
          \big(\mathfrak g_q(k)-\mathfrak g_{q_+}(k)\big).
\end{equation}

As $1+L_+=2\ii k/(\ii k+m_+)$, the same kernel can be written
\begin{equation}\label{eq:greenkernel}
 K_x(y,z)=-\int_\Gamma
 \xi_{(y+z)/2,t}(k)\,2\ii k
 \big(\mathfrak g_q(k)-\mathfrak g_{q_+}(k)\big)
 \frac{Z_y(k)Z_z(k)}{(1+L_+(k))^2}\,\frac{\dd k}{2\pi}.
\end{equation}

\begin{samepage}
Thus the difference of two diagonal Green functions on $\Gamma$
supplies all the remaining data. Indeed $m_+$ determines both wave
factors and $1+L_+$ does not vanish on $\Gamma$ by
Sect.~\ref{sec:contour}. Conversely, on this line
\[
 R_-=\frac{a}{1+L_+a},\qquad m_-(k^2)=\ii k\,\frac{1-R_-}{1+R_-}.
\]
The part with $\Re k>0$ determines $m_-$ throughout the upper energy
half-plane by analytic uniqueness. The reconstruction itself requires
no continuation of $m_-$ to the real axis. An a priori bound for $\|q\|_2$
suffices to choose the line.
\par\end{samepage}

No separate list of bound states of the full operator is required,
even if they accumulate at zero. For compactly supported approximants the contour shift in
Sect.~\ref{sec:classical} shows explicitly how their residues
enter. The right fragment still uses real-axis values of $L_+$ and
its own pole measure in \eqref{leftop} and \eqref{fragdiag}. The measure is determined
by $L_+$ as explained in Sect.~\ref{sec:scatter}. The convergence of
$K_x$ in Corollary~\ref{cor:detstability} is in trace norm under strong
$L^2$ approximation of the initial profile.

The three contours serve different purposes. In \cite{BM} a circle
carries the jump relating two matrix solutions. Kotani's contour
carries a symbol built from both Weyl functions \cite{Kotani,KotaniUnified}.
In \eqref{eq:greenkernel} the horizontal line carries only the change
in the diagonal Green function once $m_+$ is given. Kotani announced
his contour formula in June 2017 \cite{KotaniAnnouncement}.
The first version of \cite{BM} appeared in October of that year.

\begin{remark}[Long-time asymptotics]\label{rem:longtime}
Bilman and Miller \cite[Remark~3.12]{BM} discuss the large-order
limit for rogue waves. See \cite{BMFar} for the far-field regime
and \cite[Theorem~5]{BLM}, \cite[Theorem~1.22]{BMInfinite} for
large-time asymptotics of rogue waves of infinite order.
For KdV we use the freedom to choose the point of separation
in \eqref{tworec} to study the soliton region $x\ge vt$, $v>0$. For each observation time $t$ split the initial
profile at $d=\alpha t$, $0<\alpha<v$, and keep $d$ fixed during
the evolution from $0$ to $t$. By conservation of the $L^2$ norm,
\[
 \|S_t(q\mathbf1_{(d,\infty)})\|_2
       =\|q\|_{L^2(\alpha t,\infty)}=o(1),\qquad t\to+\infty .
\]
On a line $k=\ell+\ii\eta$ with $0<\eta<\sqrt{v-\alpha}/2$, the
exponential in the translated kernel \eqref{K} satisfies
\[
 \big|\xi_{(y+z)/2-d,t}(k)\big|
 \le e^{-2\eta(v-\alpha-4\eta^2)t-24\eta t\ell^2},
 \qquad y,z\ge vt .
\]
When lowering the contour one must follow the poles of the
integrand as a whole in \eqref{eq:greenkernel}. If a bound state
vanishes at the cut, the diagonal Green function there has no
pole. The common Dirichlet poles of $m_+$ and $m_-$ must then
be taken into account in the prefactor in \eqref{eq:greencomp}.
In Sect.~\ref{sec:solitons} the right fragment has small norm.
For large $t$ its poles are below the lower line. We control the
transmitted waves there and take the endpoint derivatives required
by \eqref{tworec}.

Dyson's formula and its generalizations can also describe long-time
behavior when the usual Riemann--Hilbert formulation in terms of a
jump density on a spectral interval is unavailable. For instance, a
purely singular continuous norming measure has no such density.
We shall discuss elsewhere how an equal-weight self-similar
Cantor measure leads to a nonconstant correction, periodic in $\log t$,
to the asymptotic separation of the two leading solitons.
This example lies outside the full-line $L^2$ class considered here.
\end{remark}

\section{Proof of the Main Theorem}\label{sec:stability8}
Let $p_{\pm,n}$ be as in Sect.~\ref{sec:transmitted}.
We first prove convergence of the data on $\Gamma$ and on the real
line. The latter is needed only for the right fragment. We then
justify \eqref{leftop}--\eqref{K} and pass to the limit in
Proposition~\ref{prop:transmitted}. We use \eqref{compact} to prove
trace norm convergence of $K_{x,n}$ and hence convergence of the
determinants in \eqref{cyclic}. The same Marchenko row yields both waves and
the diagonal. We derive \eqref{fragrec} from triangular factorization
and the product formula for $\detreg$.
Strict positivity of the relative determinant in \eqref{tworec}
requires a separate argument. A localized conservation law then
upgrades weak convergence to strong convergence.
We compare with the established flow only at the end; the convergence
and norm-preservation arguments below use classical solutions alone.
We omit finitely many terms, if necessary, so that
$\|p_n\|_2,\|p_{\pm,n}\|_2\le M$.

\subsection{Convergence on the contour}\label{sec:contour}
Let $p\in L^2(\R)$ be real, $\|p\|_2\le M$ and $b=(M/2)^{2/3}$.
For $\eta=\Im k>0$ the free resolvent $R_0(k^2)$ has convolution
kernel $g_k$ \cite[(7.47)]{Teschl}. Thus
\[
 g_k(s)=\frac{\ii}{2k}e^{\ii k|s|},\qquad
 \|R_0(k^2)p\|_{\infty\to\infty}
 \le\|g_k\|_2\|p\|_2=\frac{\|p\|_2}{2|k|\sqrt\eta}=:\beta_p(k).
\]
Here $p$ acts by multiplication. For $\eta>b$ we have $\beta_p<1$.
An eigenfunction would lie in $H^1\subset L^\infty$ and satisfy
$f=-R_0(k^2)(pf)$, which is impossible. By Sect.~\ref{sec:weyl},
$k^2$ is in the resolvent set.

For $\eta>b$ the normalized Green function $U_p=-2\ii kG_p(\cdot,0;k^2)$
satisfies
\[
 U_p=e^{\ii k|\cdot|}-R_0(k^2)(pU_p),\qquad
 \|U_p\|_\infty\le(1-\beta_p)^{-1}.
\]
Indeed, the bounded solution given by contraction lies in $H^1$ since
$pU_p\in L^2$ and $R_0(k^2)$ maps $L^2$ into $H^2$.
Applying $\mathbb L_p-k^2$ gives $-2\ii k\delta_0$.

For $p$ supported on $\R_+$ or $\R_-$, \eqref{diaggreen} and \eqref{dr}
give $1+r_p(k)=U_p(0,k)$ for reflection from the free side.
For $p,\tilde p$ on the same half-line with norms at most $M$, we get
\[
 |r_p|\le\frac{\beta_p}{1-\beta_p},\qquad
 |r_p-r_{\tilde p}|\le
 \frac{\|p-\tilde p\|_2}{2|k|\sqrt\eta(1-\beta_p)(1-\beta_{\tilde p})}.
\]
Indeed $(I+R_0(k^2)p)(U_p-U_{\tilde p})=-R_0(k^2)((p-\tilde p)U_{\tilde p})$.
For $\eta\ge h>0$, $h^{3/2}\ge8M$, we have $\beta_p\le1/16$,
hence $|L_+|,|R_-|\le1/15$ and $|1-L_+R_-|\ge224/225$.

\paragraph{Integrability on $\Gamma=\R+\ii h$.}
At $t=0$ there is no Gaussian decay in \eqref{K}. Iterating at the origin gives
\[
 r_p(k)=-\frac{\ii}{2k}\int_\R e^{2\ii k|s|}p(s)\dd s+E_p(k),
 \qquad |E_p(k)|\le\frac{\beta_p(k)^2}{1-\beta_p(k)} .
\]
At $k=\ell+\ii h$ the integral is the Fourier transform at $2\ell$
of $e^{-2hs}p(\pm s)$ on $s>0$ for support in $\R_\pm$.
Plancherel and $\||k|^{-1}\|_{L^2(\Gamma)}=\sqrt{\pi/h}$ give
\[
 \|kr_p\|_{L^2(\Gamma)}
 \le\tfrac{\sqrt\pi}2\|p\|_2+C h^{-3/2}\|p\|_2^2\le C\|p\|_2 .
\]
Thus Cauchy--Schwarz gives, for $A\ge0$,
\[
 \int_{|\ell|>A}|r_p(\ell+\ii h)|\dd\ell
 \le\|kr_p\|_{L^2(\Gamma)}
 \left(2\int_A^\infty\frac{\dd\ell}{\ell^2+h^2}\right)^{1/2}
 \le\frac{C\|p\|_2}{\sqrt{h+A}} .
\]
Both estimates hold for $a$ in \eqref{coeff} with $\|q_-\|_2$
in place of $\|p\|_2$.

\begin{proposition}[Weak convergence and data on one line]\label{prop:weakcontour}
Let $p_n,p$ be real, all supported on the same half-line with endpoint
zero, and $\|p_n\|_2,\|p\|_2\le M$. Fix $\Gamma=\R+\ii h$ with
$h>0$, $h^{3/2}\ge8M$. For reflection from the free side,
\[
 p_n\rightharpoonup p\ \text{in }L^2
 \quad\Longleftrightarrow\quad
 r_{p_n}\to r_p\ \text{in }L^\infty(\Gamma)
 \quad\Longleftrightarrow\quad
 r_{p_n}\to r_p\ \text{in }L^1(\Gamma).
\]
\end{proposition}
\begin{proof}
By Lemma~\ref{l:weak} and \eqref{dr} weak convergence gives local
uniform convergence in the first quadrant. The coefficients are
analytic and locally uniformly bounded on $\Im k>b$, so Vitali's
theorem gives local uniform convergence there, including at $\ii h$. The common
$O(|k|^{-1})$ bound gives uniform convergence on $\Im k\ge h$,
and the tail estimate gives $L^1(\Gamma)$ convergence.

Conversely, either norm limit identifies the coefficient of every
weak cluster point with $r_p$ on $\Gamma$ by the forward implication
and continuity. For $\Re k>0$, \eqref{dr} recovers $m(k^2)$ there.
The identity theorem and Borg--Marchenko uniqueness \cite[Thm.~1.1]{Simon}
identify the cluster point with $p$. Now use weak compactness.
\end{proof}

If both fragments converge weakly, \eqref{coeff} thus gives
$a_n\to a$ in $L^1(\Gamma)\cap L^\infty(\Gamma)$.

\subsection{The real axis and the discrete spectrum}\label{sec:realdata}
Put $X=L^2((0,\infty),s^2\dd s)$. For $J(r),J(\widetilde r)<\infty$ write
\[
 F(r)=(r^\ell/\sqrt\ell)_{\ell\ge1},\qquad
 D(r,\widetilde r)=\|F(r)-F(\widetilde r)\|_{\ell^2(X)} .
\]
Expanding the logarithm gives $\|F(r)\|_{\ell^2(X)}^2=J(r)$ and
\[
 D(r,\widetilde r)^2=\int_0^\infty k^2\log
 \frac{|1-\overline{\widetilde r(k)}r(k)|^2}
 {(1-|r(k)|^2)(1-|\widetilde r(k)|^2)}\dd k .
\]
This is a weighted version of the Sylvester--Winebrenner distance
\cite[(1.25), Lemma~1.5]{SW}. For the corresponding expansion on
the circle see \cite[(1.11), (6.23)]{BGSchur}.

\begin{theorem}[Weak convergence and the scattering data]\label{prop:weakdata}
Let $p_n\rightharpoonup p$ in real $L^2$ on the same half-line.
For their zero extensions let $r_n,r$ and $\mu_n,\mu$ be the
reflection coefficients and norming measures for incidence from
the free side, as in \eqref{dr} and \eqref{poleweight}. Order the positive bound-state parameters
$\kappa_{j,n},\kappa_j$ decreasingly, appending zeros if necessary.
Then $F(r_n)\rightharpoonup F(r)$ in $\ell^2(X)$ and
\[
 \|p_n-p\|_2^2=\frac8\pi D(r_n,r)^2
       +\frac{16}3\sum_j|\kappa_{j,n}^3-\kappa_j^3|+o(1).
\]
For a common norm bound $M$ put $b=(M/2)^{2/3}$. On $[0,b]$,
\[
 \mu_n\Rightarrow\mu,\qquad
 \kappa^{-1/2}\mu_n\Rightarrow\kappa^{-1/2}\mu ,
\]
where the weighted measures assign zero mass to the origin.
If $p_n\to p$ strongly, then $D(r_n,r)\to0$, $J(r_n)\to J(r)$,
$(\kappa_{j,n})_j\to(\kappa_j)_j$ in $\ell^3$ and
\begin{equation}
 r_n\to r\quad\text{in }L^2(\R,(1+s^2)\dd s).\label{rconv}
\end{equation}
\end{theorem}

\begin{proof}
\emph{The continuous term.}
Reflect if necessary so that the occupied half-line is the right one.
By \eqref{ks}, $F(r_n)$ is bounded in $\ell^2(X)$.
In the first quadrant Lemma~\ref{l:weak} and \eqref{dr} give
local uniform convergence $r_n\to r$. Since $\Im m[p_n](k^2)>0$,
\[
 |r_n(k)|=\left|\frac{2\ii k}{\ii k+m[p_n](k^2)}-1\right|
              \le 1+\frac{2|k|}{\Re k}.
\]
For $\varphi\in C_c^\infty(0,\infty)$ and each fixed $\ell\ge1$,
\[
 \int_0^\infty [r_n(s+\ii\epsilon)^\ell-r_n(s)^\ell]\varphi(s)\dd s
 =-\ii\int_0^\epsilon\int_0^\infty
 r_n(s+\ii u)^\ell\varphi'(s)\dd s\dd u .
\]
Integrate the Cauchy--Riemann equations first from a positive
height and use the preceding bound to pass to the boundary.
The error is $O_{\ell,\varphi}(\epsilon)$ uniformly in $n$ for
$0<\epsilon\le1$. Let $n\to\infty$ at fixed height and then
$\epsilon\downarrow0$. Thus every power converges in distributions.
Absorbing $s^2$ into the tests and using density of finite sequences
of such tests gives $F(r_n)\rightharpoonup F(r)$. In particular,
\[
 J(r_n)-J(r)=D(r_n,r)^2+o(1).
\]

\emph{The discrete term.}
For $\kappa_j>0$ use the span of the first $j$ bound states of
$\mathbb L_p$ as a trial space. The forms converge uniformly on
its unit sphere since the finitely many products of these $H^1$
functions belong to $L^2$. By min--max \cite[Thm.~4.10]{Teschl},
$\limsup_n(-\kappa_{j,n}^2)\le-\kappa_j^2$.
Thus $\liminf_n\kappa_{j,n}\ge\kappa_j$, also trivially for $\kappa_j=0$.
Dominating the deficits by the summable sequence $(\kappa_j^3)$ gives
\[
 \sum_j|\kappa_{j,n}^3-\kappa_j^3|
 -\sum_j(\kappa_{j,n}^3-\kappa_j^3)
 =2\sum_j(\kappa_j^3-\kappa_{j,n}^3)_+\longrightarrow0 .
\]
Subtract \eqref{ks} for $p$ from that for $p_n$ and use
$\|p_n\|_2^2-\|p\|_2^2=\|p_n-p\|_2^2+o(1)$ to obtain the asserted identity.

\emph{Strong convergence.}
Both nonnegative terms now tend to zero. Use
$|a-b|^3\le|a^3-b^3|$ for $a,b\ge0$ and
$\|r_n-r\|_X\le D(r_n,r)$. Splitting at $\epsilon>0$ gives
$\|r_n-r\|_{L^2(0,\infty)}^2\le4\epsilon+\epsilon^{-2}\|r_n-r\|_X^2$,
hence \eqref{rconv} by symmetry. For $E(w)=-\log(1-|w|^2)$,
Cauchy--Schwarz gives
\[
 \int_0^\infty s^2|E(r_n)-E(r)|\dd s
 \le(\sqrt{J(r_n)}+\sqrt{J(r)})D(r_n,r)\longrightarrow0 .
\]

\emph{The norming measures.}
Weak convergence suffices here. By \eqref{diaggreen} and Lemma~\ref{l:weak},
\[
 G_{p_n}(0,0;z)=-\frac1{m[p_n](z)+\ii\sqrt z}
       \longrightarrow G_p(0,0;z)
\]
locally uniformly on $\C_+$. In the notation of Sect.~\ref{sec:weyl} the
representing measures $\nu_n$ converge vaguely to $\nu$ by
\cite[Thm.~2.1(a)--(b)]{RemlingJacobi}. Indeed, the finite measures
there restrict to $(1+\lambda^2)^{-1}\dd\nu_n$ on $\R$, so test
with $(1+\lambda^2)\varphi$ for $\varphi\in C_c(\R)$.
On negative energies $\nu_n,\nu$ are the images of
$\mu_n,\mu$ under $\kappa\mapsto-\kappa^2$ by \eqref{poleweight}.
This proves both assertions for continuous tests vanishing near zero.

For $f=\widehat g$ as in \eqref{hardyeval}, a real normalized bound
state satisfies $\phi_j(y)=\phi_j(0)e^{\kappa_j y}$ on $y<0$. Hence
\[
 \langle g(-\cdot)\mathbf1_{(-\infty,0)},\phi_j\rangle
 =\phi_j(0) f(\ii\kappa_j).
\]
Bessel's inequality gives the second bound in
\begin{equation}
 \int_{(0,\delta]}\kappa^{-1/2}\dd\mu\le4\sqrt\delta,\qquad
 \int |f(\ii\kappa)|^2\dd\mu\le\frac1{2\pi}\|f\|_{H^2_+}^2 .
 \label{poles}
\end{equation}
Taking $g(u)=e^{-au}$, $a>0$, gives
$\int(a+\kappa)^{-2}\dd\mu\le1/(2a)$ and hence $\mu([0,a])\le2a$.
For the first bound integrate
$\kappa^{-1/2}=\delta^{-1/2}+\tfrac12\int_\kappa^\delta u^{-3/2}\dd u$
over $(0,\delta]$. Both bounds hold uniformly for $\mu_n$.
Removing the cutoff at zero now proves the two measure limits.
\end{proof}

The following consequence of Theorem~\ref{prop:weakdata}
sharpens \cite[Lemma~6.5]{AR}.

\begin{corollary}[Truncation and local recovery]\label{cor:truncation}
Let $p\in L^2(0,\infty)$ be real. Put $p_a=p\mathbf1_{(0,a)}$
and $p_{>a}=p-p_a$. Write $L,L_a,L_{>a}$ for left reflection from
$p,p_a,p_{>a}$ extended by zero. For every $a\ge0$,
\[
 \int_a^\infty |p(x)|^2\dd x
 =\frac8\pi D(L,L_a)^2
   +\frac{16}3\sum_j\kappa_j(p_{>a})^3 ,
\]
where $-\kappa_j(p_{>a})^2$ are the negative eigenvalues of the zero-extended
tail. For a.e.\ $a>0$,
\[
 |p(a)|^2=\frac8\pi\lim_{\epsilon\downarrow0}
              \frac{D(L_{a+\epsilon},L_a)^2}{\epsilon}.
\]
\end{corollary}

\begin{proof}
For smooth compactly supported pieces, the left version of
\eqref{fragG} in a common coordinate gives
$L=L_a+T_a^2L_{>a}/(1-R_aL_{>a})$ (see also \cite[(6.1)]{AR}).
Since $R_a\overline{T_a}=-\overline{L_a}T_a$ and
$1-|L_a|^2=|T_a|^2$, we have
\[
 \frac{L-L_a}{1-\overline{L_a}L}
       =\frac{T_a}{\overline{T_a}}L_{>a}.
\]
For general $p$ approximate each piece in $L^2$ on its own interval.
By \eqref{rconv} all three left coefficients converge a.e.\ along a common
subsequence. Since $|L_a|<1$ a.e., the equality of moduli passes to the
limit. Thus $D(L,L_a)^2=J(L_{>a})$. Apply \eqref{ks} to the tail, also
for $a=0$ with $L_0=0$.

Now cut $p_{a+\epsilon}$ at $a$. For $v=p\mathbf1_{(a,a+\epsilon)}$,
Hundertmark--Lieb--Thomas \cite[Thm.~1]{HLT} gives
\[
 \sum_j\kappa_j(v)^3\le\left(\sum_j\kappa_j(v)\right)^3
 \le\tfrac18\|v\|_1^3\le\tfrac18\epsilon^{3/2}\|p\|_2^3 .
\]
Divide by $\epsilon$ and apply the Lebesgue differentiation theorem.
\end{proof}

\subsection{Agreement with the classical formulas}\label{sec:agreement}
Let $q_+\in C_c^\infty(0,\infty)$ be real, $y\in\R$ and $t\ge0$.
In the notation of Sect.~\ref{sec:transmitted} put
$g=M_y^{\rm cl}-1$ and $V=Z_y^{\rm cl}-1-\Pi_y$.
By \eqref{polecond}, \eqref{lefttime} and \eqref{transmitted},
\[
 \operatorname*{Res}_{k=\ii\kappa_j}Z_y^{\rm cl}(k)
 =\ii c_{{\rm L},j}^2 e^{2\kappa_j y-8\kappa_j^3t}
                  M_y^{\rm cl}(\ii\kappa_j).
\]
A zero residue gives a removable singularity. Thus $V$ is analytic
in $\C_+$ and the finite sum $\Pi_y$ belongs to $H^2_-$ on $\R$.

Since $T_+$ is independent of $t$ by \eqref{righttime}, compact
support at $t=0$ ensures regularity at $k=0$ (Sect.~\ref{sec:scatter}).
At $t=0$ compare the coefficients of $e^{\ii kx}$ on $x<0$ in
\eqref{jostvol} and \eqref{basic}. By continuation from the real axis,
\[
 \frac1{T_+(k)}=1-\frac1{2\ii k}\int_0^\infty
 q_+(x)e^{-\ii kx}\psi_+(x,k)\dd x=1+O(1/k).
\]
Indeed, for $\Im k\ge0$, $k\ne0$, iteration of \eqref{jostvol} gives
$|e^{-\ii kx}\psi_+(x,k)|\le\exp(\|q_+\|_1/|k|)$.
The Jost estimates of \cite[Thm.~6.1]{GRH} for the Schwartz
potential $u_+=S_tq_+$ now give
\[
 |g(k)|+|V(k)|\le\frac{C_{y,t,q_+}}{1+|k|},\quad \Im k\ge0,
 \qquad g,V\in H^2_+\cap H^\infty_+ .
\]
In particular, at $y=t=0$ we have $V=L_+-\Pi_0\in H^\infty_+$.

Since $M_y^{\rm cl}$ is bounded and $L_+\in L^2(\R)$,
\eqref{leftscattering} reads $V+\Pi_y=\mathbb Jg+b_y$ in $L^2(\R)$.
This justifies both projections in Sect.~\ref{sec:transmitted}.
For the discrete term $B_y$ of \eqref{leftop} we have
$\mathbb J\Pi_y=-B_y1-B_yg$ since
$\mathbb J[\ii/(s-\ii\kappa)]=-h_\kappa(s)$. Reflecting the negative projection
therefore gives \eqref{hardy} for $g$.

At fixed $t$ the right scattering data of $u_+(-\,\cdot\,,t)$ are
the left data of $u_+$. Hence by \eqref{hankelunitary}--\eqref{rankpole}
and \eqref{lefttime}, $\mathbb H_y^{\rm L}$ is unitarily equivalent
to $H_{-y}$ of Lemma~\ref{lem:triangular} for the reflected potential.
Thus \eqref{marchfactor} gives uniqueness and $M_y=M_y^{\rm cl}$.

Cauchy evaluation of $V=\mathbb P_+b_y$ (Sect.~\ref{sec:hankel}) gives
\[
 Z_y^{\rm cl}(k)=1+\frac1{2\pi\ii}\int_\R
          \frac{b_y(s)}{s-k}\dd s+\Pi_y(k).
\]
By \eqref{poleweight} and \eqref{Z}, $Z_y^{\rm cl}=Z_y$
meromorphically in $\C_+$ and in particular on $\Gamma$.

\subsection{The indented contour and stability}\label{sec:freecancel}
We first record a consequence of \eqref{poles} that will also be used
for the transmitted wave.
\begin{lemma}[A cutoff at zero]\label{lem:polecutoff}
Suppose $\mu_n\Rightarrow\mu$ on $[0,b]$ and the measures satisfy
\eqref{poles} uniformly. If $X$ is a Banach space and
$A:(0,b]\to X$ is norm continuous with $\|A(\kappa)\|_X\le C\kappa^{-1/2}$,
then $\int A\dd\mu_n\to\int A\dd\mu$ in $X$.
\end{lemma}
\begin{proof}
A continuous cutoff below $\delta$ changes each integral by at most
$4C\sqrt\delta$. Away from zero, approximate $A$ uniformly by
piecewise linear interpolants and use weak convergence of the measures.
\end{proof}

\begin{proposition}[The left Marchenko equation]\label{prop:freecancel}
Let $q_+\in L^2(0,\infty)$ be real and extended by zero to the left.
Put $H_y(t)=\mathbb H_y^{\rm L}(t)$ and $g_y=M_y-1$.
For every $y\in\R$ and $t\ge0$, $H_y(t)$ is self-adjoint and
Hilbert--Schmidt, $H_y(t)1\in H^2_+$ by substitution in \eqref{leftop},
and $I+H_y(t)$ is strictly positive and boundedly invertible.
The kernel satisfies $F_+(x,0)=0$ for $x\le0$ and
$F_+\in C([0,T];H^1(-\infty,d))$ for each $d\in\R$, $T<\infty$.

If $p_{+,n}\to q_+$ in real $L^2(0,\infty)$, then
$F_{+,n}\to F_+$ in this space and, uniformly for $y\le d$, $0\le t\le T$,
\[
 \begin{aligned}
 H_{y,n}&\to H_y\quad\text{in }\Stwo,&
 (I+H_{y,n})^{-1}-(I+H_y)^{-1}&\to0\quad\text{in }\Stwo,\\
 H_{y,n}1&\to H_y1\quad\text{in }H^2_+,&g_{y,n}&\to g_y\quad\text{in }H^2_+.
 \end{aligned}
\]
The inverse norms are bounded uniformly on this region for the
sequence and its limit; the bound may depend on that sequence.
\end{proposition}

\begin{proof}
Choose a common norm bound and let $b$ bound all bound-state parameters.
Write $r=L_+$ and choose $a>b$ sufficiently large. Let $C_a$ be the
upper semicircle of radius $a$, traversed from $-a$ to $a$, and put
$\Sigma_a=(-\infty,-a]\cup C_a\cup[a,\infty)$, oriented to the right.
For smooth compactly supported data the residue theorem, with
$\operatorname{Res}_{\ii\kappa}r=\ii c_{\rm L}^2$, gives
\begin{equation}\label{fragreal}
 \begin{aligned}
 F_+(x,t)&=\int_{\Sigma_a}e^{-\ii(2kx+8k^3t)}r(k)\frac{\dd k}{2\pi}\\
 &=\int_\R e^{-\ii(2kx+8k^3t)}r(k)\frac{\dd k}{2\pi}
       +\int_{(0,b]}e^{2\kappa x-8\kappa^3t}\dd\mu(\kappa).
 \end{aligned}
\end{equation}
The indentation is bounded: a shift of the entire real line upwards
would introduce growth $e^{24t(\Im k)(\Re k)^2}$.

\paragraph{Convergence on a left half-line.}
Put $I_D=(-\infty,D)$. By Plancherel and \eqref{rconv}, the
contributions of the real rays in \eqref{fragreal} converge in
$C([0,T];H^1(\R))$.
For $k=u+\ii v\in C_a$, $v>0$, direct integration gives
\[
 \|e^{-\ii(2k\,\cdot+8k^3t)}\|_{H^1(I_D)}
 =\frac{\sqrt{1+4a^2}}{2\sqrt v}
       e^{2Dv+24u^2vt-8v^3t}.
\]
On the bounded arc the exponential is uniformly bounded for $0\le t\le T$.
Near its endpoints the Herglotz formula gives
$|r_n(k)|\le1+2|k|/|\Re k|$; on the remaining arc use local uniform
convergence away from the poles, including across the imaginary axis
above $\ii b$ (Sect.~\ref{sec:contour}). Since
$\int_{C_a}|\dd k|/\sqrt{\Im k}<\infty$, Minkowski's inequality gives
\begin{equation}\label{contourHone}
 \sup_{0\le t\le T}\|F_{+,n}-F_+\|_{H^1(I_D)}
 \le C_{a,D,T}\left(
 \|(1+k^2)^{1/2}(r_n-r)\|_{L^2(|k|\ge a)}
 +\int_{C_a}\frac{|r_n-r|}{\sqrt{\Im k}}|\dd k|\right)\to0.
\end{equation}
The same domination gives time continuity. To identify the second line
of \eqref{fragreal} for general data, use \eqref{rconv} for its Fourier
term and Lemma~\ref{lem:polecutoff} for its discrete term, since
\[
 \|e^{2\kappa\,\cdot-8\kappa^3t}\|_{H^1(I_D)}
 =\frac{\sqrt{1+4\kappa^2}}{2\sqrt\kappa}
       e^{2\kappa D-8\kappa^3t}\le C_{D,b}\kappa^{-1/2}.
\]
Thus smooth approximation proves \eqref{fragreal}, independently of
any operator convergence. The classical free-side identity
$F_+(x,0)=0$ for $x<0$ passes to the limit by \eqref{contourHone};
continuity includes $x=0$.

\paragraph{The weighted kernel estimate.}
For classical data, $F_t+F_{xxx}=0$. This also holds for a difference
$f$ of two such kernels, and $f(x,0)=0$ for $x<0$.
Let $\theta$ be the convolution of $s_+$ with a nonnegative even
smooth mollifier supported in $[-1,1]$. Then $\theta\ge s_+$,
$0\le\theta'\le1$, $\theta=0$ on $(-\infty,-1]$ and $\theta(s)=s$
on $[1,\infty)$. Set $\rho_d(x)=\theta(d-x)$. Integration by parts gives
\[
 \frac{\dd}{\dd t}\int\rho_d|f|^2
 =-3\int\rho_d'|f_x|^2+\int\rho_d'''|f|^2
 \le C\|f\|_{H^1(I_{d+1})}^2.
\]
At zero the integral is at most $(d+1)_+\|f(\cdot,0)\|_2^2$,
where the norm may be restricted to $I_{d+1}$. Hence
\begin{equation}\label{airyweighted}
 \sup_{0\le t\le T}\int_{-\infty}^d(d-x)|f(x,t)|^2\dd x
 \le\big((d+1)_++CT\big)
       \sup_{0\le t\le T}\|f(\cdot,t)\|_{H^1(I_{d+1})}^2.
\end{equation}
For the classical kernels the boundary terms at $-\infty$ vanish.
Applying this estimate first to differences of smooth approximants
and then using \eqref{contourHone} proves convergence in the weighted
space, without assuming weighted integrability of the limit.
The change of variables $x=(s+z)/2$ gives exactly
\begin{equation}\label{weightedHS}
 \|H_{d,n}-H_d\|_{\Stwo}^2
 =4\int_{-\infty}^d(d-x)|F_{+,n}-F_+|^2\dd x\to0
\end{equation}
uniformly in time. Comparison with the zero datum gives $H_d\in\Stwo$.
This integral kernel agrees with \eqref{leftop} by
\eqref{hankelunitary}, \eqref{rankpole} and \eqref{fragreal}.
In particular $H_0(0)=0$.

\paragraph{Positivity and the inverse.}
The discrete term in \eqref{leftop} is the positive bounded operator
$B_w=2\pi E^*M_{w_0}E$, where
$Ef(\kappa)=f(\ii\kappa)$ and $w_0=e^{2\kappa y-8\kappa^3t}$;
boundedness follows from \eqref{poles}. The real-axis representation gives
\[
 \langle(I+H_d(t))f,f\rangle
 \ge\int_\R(1-|r(s)|)|f(s)|^2\dd s>0\qquad(f\ne0),
\]
since $|r|<1$ a.e. Compactness of $H_d(t)$ now implies bounded
invertibility. Continuity in $\Stwo$ and compactness of $[0,T]$
give $I+H_d(t)\ge cI$ with $c>0$ depending on $q_+,d,T$.
By \eqref{weightedHS} the same holds, with $c/2$, for all sufficiently
large $n$; finitely many remaining indices are harmless.
Compression gives a common bound for every $y\le d$.
The resolvent identity proves the asserted inverse convergence.

\paragraph{The right-hand side and uniformity in the endpoint.}
Under the unitary identification with $L^2(-\infty,y)$, $H_y1$
corresponds to $\sqrt{2\pi}F_+((y+\cdot)/2,t)$. Its squared norm
is $4\pi\int_{-\infty}^y|F_+(x,t)|^2\dd x$.
Thus \eqref{contourHone} proves convergence of the right-hand sides,
uniformly for $y\le d$. Since $g_y=-(I+H_y)^{-1}H_y1$, the
remaining assertions follow.

For later use let $\mathcal S_a f(k)=e^{\ii ak}f(k)$ on $H^2_+$.
The kernel formulas give, for $a\ge0$,
\[
 H_{d-a}=\mathcal S_a^*H_d\mathcal S_a
        =\mathcal S_{2a}^*H_d,\qquad
 H_{d-a}1=\mathcal S_{2a}^*(H_d1).
\]
Under the Fourier transform $\mathcal S_a^*$ is left translation
on $L^2(0,\infty)$. It is strongly continuous and tends strongly to
zero as $a\to\infty$, uniformly on compact sets of vectors and,
by finite-rank approximation, on compact sets in $\Stwo$.
Consequently $g_y(t)$ is jointly continuous and tends to zero as
$y\to-\infty$ uniformly for $0\le t\le T$. Its range on this region
is relatively compact in $H^2_+$.
\end{proof}

\begin{proof}[Proof of Proposition~\ref{prop:twowaves}]
Write $F=F_+(\cdot,t)$. By \eqref{hankelunitary}--\eqref{rankpole}
the operator in \eqref{leftop} has kernel $F((z+s)/2)$ in the
integral realization on $L^2(-\infty,y)$.
With $f_y(z)=F((y+z)/2)$ on this interval we have
$r_y=(I+\mathbb H^{\rm L}_y)^{-1}f_y$. The vector
$F((\cdot+z)/2)$ has norm $\sqrt2\|F\|_{L^2(-\infty,(y+z)/2)}$
on the same interval. It depends continuously on $z$ by translation,
truncating $F$ above a common endpoint locally in $z$. Thus the
extended row is continuous and agrees with the original solution a.e.

Put $\rho(s)=r_y(y-s)$ for $s>0$. Under the unitary map of
Sect.~\ref{sec:direct}, the vectors $r_y,f_y$ correspond to
$\widehat\rho/\sqrt{2\pi}$ and $\mathbb H^{\rm L}_y1/\sqrt{2\pi}$,
respectively. Indeed the continuous part of $F(y-s/2)$ is the
inverse Fourier transform of $wL_+$ at $-s$, where
$w=\xi_{y,t}^{-1}$. Restriction to $s>0$ followed by Fourier
transformation gives $\mathbb J\mathbb P_-(wL_+)$.
The discrete term follows from
$\widehat{e^{-\kappa\,\cdot}}=h_\kappa$ on the half-line and
\eqref{poles}. Hence
$(I+\mathbb H^{\rm L}_y)\widehat\rho=\mathbb H^{\rm L}_y1$
and \eqref{hardy} gives $M_y=1-\widehat\rho$.
The integral for $\widehat\rho(k)$ converges absolutely by
Cauchy--Schwarz for $\Im k>0$.

Put $b_y=wL_+M_y$ on $\R$ and
$d_y(\kappa)=w(\ii\kappa)M_y(\ii\kappa)$.
Then $b_y\in L^1\cap L^2$ by \eqref{ks} and Cauchy--Schwarz,
and $d_y\in L^1(\mu)\cap L^2(\mu)$ by \eqref{poles}.
For all real $v$ the row equation gives
\[
 \begin{aligned}
 r_y(y+v)
 &= F(y+v/2)-\int_0^\infty F(y+(v-s)/2)\rho(s)\dd s\\
 &= \int_\R e^{-\ii\ell v}b_y(\ell)\,\frac{\dd\ell}{2\pi}
             +\int e^{\kappa v}d_y(\kappa)\dd\mu(\kappa).
 \end{aligned}
\]
For the continuous part $F_c$, first truncate $\rho$ to
$\rho_N=\rho\mathbf1_{(0,N)}$ and apply Fubini. On the spatial
side the error is bounded by $\sqrt2\|F_c\|_2\|\rho-\rho_N\|_2$.
On the Fourier side it is bounded by
$(2\pi)^{-1/2}\|L_+\|_2\|\rho-\rho_N\|_2$ by Plancherel.
For the discrete part use
$\int_0^\infty e^{-\kappa s}|\rho(s)|\dd s
 \le(2\kappa)^{-1/2}\|\rho\|_2$ and \eqref{poles}.

For $v>0$ multiply the row identity by $e^{\ii kv}$.
If $\eta=\Im k>b$, the two absolute double integrals are bounded
by $\|b_y\|_1/(2\pi\eta)$ and $\|d_y\|_{L^1(\mu)}/(\eta-b)$.
Therefore
\[
 1+\int_0^\infty e^{\ii kv}r_y(y+v)\dd v
 =1+\frac1{2\pi\ii}\int_\R\frac{b_y(\ell)}{\ell-k}\dd\ell
   +\int\frac{\ii d_y(\kappa)}{k-\ii\kappa}\dd\mu(\kappa).
\]
This is \eqref{Z}. Its poles in $\C_+$ are isolated since $\mu$
is discrete with possible accumulation only at zero.
\end{proof}

\begin{corollary}[Strong convergence of the transmitted waves on the real axis]
\label{cor:realwaves}
Let $q_+$ and $p_{+,n}$ be as in Proposition~\ref{prop:freecancel}.
For $y\in\R$, $t\ge0$, the right side of \eqref{Z} extends
meromorphically to $\C_+$ and has nontangential boundary values
$Z_y(s+\ii0)$ with $Z_y(\cdot+\ii0)-1\in L^2(\R)$. For a.e.\ $s\in\R$,
\[
 Z_y(s+\ii0)=M_y(-s)+\xi_{y,t}^{-1}(s)L_+(s)M_y(s).
\]
For every $d\in\R$ and $T\ge0$,
\[
 \sup_{y\le d,\,0\le t\le T}
 \|Z_{y,n}(\cdot+\ii0)-Z_y(\cdot+\ii0)\|_{L^2(\R)}
       \longrightarrow0 .
\]
For smooth compact approximants these are the classical
transmitted waves by Sect.~\ref{sec:agreement}.
\end{corollary}
\begin{proof}
Put $w=\xi_{y,t}^{-1}$, $r=L_+$, $g=M_y-1$ and $b_y=wrM_y$.
Here $b_y\in L^2(\R)$ since $r\in L^2\cap L^\infty$ and $g\in H^2_+$.
With $Ef(\kappa)=f(\ii\kappa)$ as in the proof of Proposition~\ref{prop:freecancel},
boundedness of $w$ on $\ii[0,b]$ and finiteness of $\mu$ give
\[
 \rho_y(\kappa)=w(\ii\kappa)(1+(Eg)(\kappa))
      \in L^2(\mu)\cap L^1(\mu).
\]
The pole term
\[
 \Pi_y(k)=\ii\int_{(0,b]}\frac{\rho_y(\kappa)}{k-\ii\kappa}
                    \dd\mu(\kappa)
\]
is meromorphic in $\C_+$ and analytic across $\R\setminus\{0\}$,
by local uniform convergence away from the points $\ii\kappa_j$ and zero.

Let $\Pi_y^\delta$ denote the sum over $\kappa>\delta$.
Its restriction to $\R$ belongs to $H^2_-$, and
$\langle f,h_\kappa\rangle=2\pi f(\ii\kappa)$ gives
\[
 \mathbb J\Pi_y^\delta
   =-2\pi E^*(\mathbf1_{(\delta,b]}\rho_y)
   \longrightarrow -2\pi E^*\rho_y
   \quad\text{in }H^2_+ .
\]
The pointwise limit for real $s\ne0$ identifies the $L^2$ limit
of $\Pi_y^\delta$ with the boundary values of $\Pi_y$. Hence
$\Pi_y\in H^2_-$ on the boundary, even when $\kappa_j\downarrow0$.

Since $\mathbb J\Pi_y=-2\pi E^*\rho_y$, \eqref{leftop} and
\eqref{hardy} give
\[
 g+\mathbb J\mathbb P_-b_y+2\pi E^*\rho_y=0,
 \qquad \Pi_y=\mathbb Jg+\mathbb P_-b_y \quad\text{on }\R .
\]
By Sect.~\ref{sec:hankel}, the Cauchy integral in \eqref{Z} has
nontangential boundary values $\mathbb P_+b_y$ a.e. Consequently
\[
 Z_y(\cdot+\ii0)-1=\mathbb P_+b_y+\Pi_y=\mathbb Jg+b_y .
\]
This proves the asserted boundary identity.
Write $r_n=L_{+,n}$ and $g_n=M_{y,n}-1$. We have
\[
 r_nM_{y,n}-rM_y=(r_n-r)+r_n(g_n-g)+(r_n-r)g.
\]
By Proposition~\ref{prop:freecancel} and \eqref{rconv} the first
two terms tend to zero in $L^2$ uniformly on the stated region.
The multipliers $M_{r_n-r}$ tend strongly to zero on $L^2$ by
density of bounded $L^2$ functions and $|r_n-r|\le2$.
This convergence is uniform on the relatively compact family
of vectors $g$ in the proof of Proposition~\ref{prop:freecancel}. Thus $r_nM_{y,n}\to rM_y$ uniformly in
the same sense. Apply the boundary identity to both potentials
and use $|w|=1$ on $\R$.
\end{proof}

\begin{remark}[Infinitely many bound states of the right fragment]
The indentation in \eqref{fragreal} includes all poles, even when they
accumulate at zero. For the pole integral in \eqref{Z}, \eqref{hardyeval}
and \eqref{poles} bound the contribution of $(0,\delta]$ by
$C\sqrt\delta/(1+|k|)$ for $y\le d$, $0\le t\le T$, $\Im k\ge h>b$.
The constant is uniform along a strongly convergent sequence of right
fragments. No positive lower bound on the bound-state parameters is needed.
\end{remark}

\paragraph{Convergence of the transmitted waves on the contour.}
Fix $d\in\R$, $T\ge0$ and $h>b$ for a common support bound $b$.
In the notation of Proposition~\ref{prop:freecancel},
\begin{equation}\label{point}
 \begin{aligned}
 \sup_{\substack{y\le d,\ 0\le t\le T\\ \Im k\ge h}}
 (1+|k|)|Z_{y,n}(k)-Z_y(k)|&\longrightarrow0,\\
 \sup_{\substack{n,\ y\le d,\ 0\le t\le T\\ \Im k\ge h}}
 (1+|k|)|Z_{y,n}(k)-1|&<\infty .
 \end{aligned}
\end{equation}
We use \eqref{Z} directly. Write $g_y=M_y-1$ and $r=L_+$.
On the region in \eqref{point} we have
\[
 \frac{1+|k|}{(1+|s|)|s-k|}
 \le\frac1{1+|s|}+\frac1{|s-k|},\qquad s\in\R .
\]
The right side is bounded in both $L^2_s$ and $L^\infty_s$
uniformly in $k$. Hence
\[
 (1+|k|)\int_\R\frac{|u(s)|(1+|v(s)|)}{|s-k|}\dd s
 \le C_h\|(1+|s|)u\|_2(1+\|v\|_2).
\]
For the term containing $|v|$ alone the last factor is $\|v\|_2$.
Apply these bounds to $r(1+g_y)$ and to the difference
$(r_n-r)(1+g_y)+r_n(g_{y,n}-g_y)$. By \eqref{rconv} and
Proposition~\ref{prop:freecancel} this proves both assertions for
the Cauchy term.

For the discrete term, $(1+|k|)/|k-\ii\kappa|\le 1+(1+b)/(h-b)$.
Replacing $g_{y,n}$ by $g_y$ in the integral against $\mu_n$
therefore costs at most
\[
 C_{d,b,h}\|g_{y,n}-g_y\|_2\int_{(0,b]}\kappa^{-1/2}\dd\mu_n(\kappa)
\]
after multiplication by $1+|k|$, by \eqref{hardyeval}.
This tends uniformly to zero by \eqref{poles}. For the remaining
difference use Lemma~\ref{lem:polecutoff} with the
supremum norm over the region in \eqref{point}. Indeed,
\[
 \kappa\longmapsto
 \frac{(1+|k|)e^{2\kappa y-8\kappa^3t}
                 (1+g_y(\ii\kappa))}{k-\ii\kappa}
\]
has norm at most $C\kappa^{-1/2}$ and is norm continuous away from
zero. For the latter use norm continuity of $E_\kappa$, the uniform
bound on $\|g_y\|_2$, the gap $h-b>0$ and uniform decay of the
exponential as $y\to-\infty$ on each $[\delta,b]$.
This proves \eqref{point}.

\begin{proposition}[Nonvanishing for right incidence]\label{prop:rightnonvanishing}
Let $0\ne q_+\in L^2(0,\infty)$ be real. For any real
$p_{+,n}\in C_c^\infty(0,\infty)$ converging weakly to $q_+$ in $L^2$,
let $\mathbb H_{+,n}(0,0)$ denote the right Marchenko operator
at the origin for $p_{+,n}$ extended by zero to the left. Then, in operator norm,
\[
 \liminf_{n\to\infty}\|\mathbb H_{+,n}(0,0)\|>0 .
\]
\end{proposition}

\begin{proof}
Suppose otherwise. Passing to a subsequence, we have
$\|\mathbb H_{+,n}(0,0)\|\to0$. We work at $t=0$ in the integral
realization of Sect.~\ref{sec:hankel}. For $x\ge0$ the right
Marchenko operator $H_{x,n}$ on $L^2(x,\infty)$ is the compression
of $\mathbb H_{+,n}(0,0)$ to this interval. Thus
\[
 \sup_{x\ge0}\|H_{x,n}\|\le\|\mathbb H_{+,n}(0,0)\|\longrightarrow0 .
\]
Fix $\kappa>0$ and put $e_\kappa(s)=e^{-\kappa s}$ and
$\psi_n(s)=\psi_{+,n}(s,\ii\kappa)$, where $\psi_{+,n}$ is the
right Jost solution for $p_{+,n}$. By \eqref{glmjost} we have
$\mathcal T_{x,n}e_\kappa=\psi_n$ on $(x,\infty)$.
Lemma~\ref{lem:triangular} gives
$(1+H_{x,n})^{-1}=\mathcal T_{x,n}^*\mathcal T_{x,n}$.
Since these inverses converge to the identity in operator norm,
for every $x\ge0$ we obtain
\[
 \int_x^\infty|\psi_n(s)|^2\dd s
 =\langle(1+H_{x,n})^{-1}e_\kappa,e_\kappa\rangle_{L^2(x,\infty)}
 \longrightarrow \frac{e^{-2\kappa x}}{2\kappa}.
\]

In particular, the $\psi_n$ are bounded in $L^2(0,\infty)$.
On each bounded interval $I\subset(0,\infty)$ the equation
$\psi_n''=(p_{+,n}+\kappa^2)\psi_n$ gives
\[
 \|\psi_n''\|_{L^1(I)}
 \le \bigl(\|p_{+,n}\|_{L^2(I)}+\kappa^2|I|^{1/2}\bigr)
                   \|\psi_n\|_{L^2(I)} .
\]
The right side is uniformly bounded since a weakly convergent
sequence is bounded. For $a\in I$, the integral remainder in
$\psi_n(x)=\psi_n(a)+(x-a)\psi_n'(a)+\int_a^x(x-s)\psi_n''(s)\dd s$
is uniformly Lipschitz and bounded on $I$. Thus the affine parts
are bounded in $L^2(I)$, hence in $C^1(\bar I)$ by finite
dimensionality. By Arzel\`a--Ascoli and a diagonal argument, a
subsequence converges locally uniformly on $(0,\infty)$ to $\psi$.
For $\varphi\in C_c^\infty(0,\infty)$,
$\psi_n\varphi\to\psi\varphi$ in $L^2$. Pairing with
$p_{+,n}\rightharpoonup q_+$ thus gives
$\psi''=(q_++\kappa^2)\psi$ in distributions.

Subtracting the two tail integrals at $0<a<b$ and passing to
the limit on $[a,b]$ yields
\[
 \int_a^b|\psi(s)|^2\dd s=\int_a^b e^{-2\kappa s}\dd s .
\]
The functions $\psi_n$ are real at $\ii\kappa$. By continuity,
$\psi(s)=\pm e^{-\kappa s}$ with a single sign on $(0,\infty)$.
Substitution in the limiting equation gives $q_+=0$ a.e.,
a contradiction.
\end{proof}

For the same approximants $\mathbb H^{\rm L}_n(0,0)=0$ by
Proposition~\ref{prop:freecancel}.
Unitary equivalence preserves the operator norm. The cancellation
therefore depends on the direction of incidence.

\begin{proposition}[Divergence of the right Marchenko inverses]\label{prop:rightdivergence}
There are nonnegative $p_{+,n}\in C_c^\infty(0,\infty)$ tending to
zero in $L^2$ such that for every $d\in\R$ and $0<T<\infty$,
\[
 \inf_{x\le d,\,0\le t\le T}
 \|(I+\mathbb H_{+,n}(x,t))^{-1}\|\longrightarrow\infty ,
 \qquad
 \sup_{x\le d,\,0\le t\le T}
 \|(I+\mathbb H^{\rm L}_{x,n}(t))^{-1}-I\|
       \longrightarrow0 .
\]
Here both Marchenko operators correspond to the same initial
fragment, for incidence from the right and left, respectively.
\end{proposition}

\begin{proof}
Take $0\le\varphi\in C_c^\infty(1,2)$, $\varphi\ne0$, and set
$p_{+,n}(s)=n^{-3/4}\varphi(s/n)$. Then
$\|p_{+,n}\|_2=n^{-1/4}\|\varphi\|_2$ and
$\|p_{+,n}\|_1=n^{1/4}\|\varphi\|_1$.
The assertion for left incidence follows from
Proposition~\ref{prop:freecancel} with $q_+=0$.

Fix a common admissible $h>0$. At time zero the Volterra kernel
in \eqref{jostvol} at $k=\ii h$ is nonnegative. Iteration yields
$e^{hs}\psi_{+,n}(s,\ii h)\ge1$. By the transmission formula
in Sect.~\ref{sec:agreement},
\[
 \frac1{T_{+,n}(\ii h)}
 =1+\frac1{2h}\int_0^\infty p_{+,n}(s)e^{hs}
                    \psi_{+,n}(s,\ii h)\dd s
 \ge 1+\frac{\|p_{+,n}\|_1}{2h}.
\]
Transmission is independent of time. By \eqref{point} for the
zero limit, $Z_{y,n}(\ii h)\to1$ uniformly for $y\le d+1$ and
$0\le t\le T$. By \eqref{transmitted},
\[
 \psi_{+,n}^t(y,\ii h)
 =e^{-hy} Z_{y,n}(\ii h)/T_{+,n}(\ii h).
\]
Apply \eqref{marchfactor} to $e_h(y)=e^{-hy}$ on $(x,\infty)$.
Since $\mathcal T_{x,n}e_h=\psi_{+,n}^t(\cdot,\ii h)$ by
\eqref{glmjost}, for $x\le d$, $0\le t\le T$ and all large $n$,
\[
 \|(I+\mathbb H_{+,n}(x,t))^{-1}\|
 \ge\frac{\int_x^{x+1}|\psi_{+,n}^t(y,\ii h)|^2\dd y}
          {\int_x^\infty e^{-2hy}\dd y}
 \ge \frac{1-e^{-2h}}{4|T_{+,n}(\ii h)|^2}.
\]
The last expression tends to infinity.
\end{proof}

\subsection{An exponential tail bound and trace-norm convergence}\label{sec:tracelimit}
Fix $d\in\R$, $M>0$, $0<T<\infty$ and $\Gamma=\R+\ii h$ with $h>0$,
$h^{3/2}\ge8M$. For $\|q\|_2\le M$, $k=\ell+\ii h$, put
\[
 w(y,k,t)=\xi_{y/2,t/2}(k)Z_y(k).
\]
The right fragment alone determines $w$. We work with a fixed
right fragment and, when needed, a sequence converging to it strongly
in $L^2$. Constants in this subsection may depend on that family,
as well as $M,d,T,h$, and are uniform along the family. The left
fragments need only have norm at most $M$.

\paragraph{The right tail.}
For $q_+\in C_c^\infty(0,\infty)$ we have
$w=\xi_{0,t/2}T_+\psi_+^t$ by Sect.~\ref{sec:agreement}.
Set $v(s)=w(d+s,k,t)$, $U(s)=(S_tq_+)(d+s)$ for $s\ge0$.
Then $-v''+Uv=k^2v$ and $\|U\|_2\le M$ by Sect.~\ref{sec:classical}.
The function $v(s)-v(0)e^{\ii ks}$ is in $L^2(0,\infty)$ and
vanishes at zero. By odd reflection of the free kernel in
Sect.~\ref{sec:contour} we obtain
\begin{equation}\label{dir}
 \begin{aligned}
 v(s)&=v(0)e^{\ii ks}-\int_0^\infty R_D^0(s,r;k^2)U(r)v(r)\dd r,\\
 R_D^0(s,r;k^2)&=\frac{\ii}{2k}
          \left(e^{\ii k|s-r|}-e^{\ii k(s+r)}\right).
 \end{aligned}
\end{equation}
Take $\sigma=h/2$. The Jost asymptotic gives
$\|v\|_\sigma=\sup_{s\ge0}e^{\sigma s}|v(s)|<\infty$.
Since $e^{\sigma(s-r)}|R_D^0|\le |k|^{-1}e^{-(h-\sigma)|s-r|}$,
Cauchy--Schwarz gives
\[
 \|v\|_\sigma\le |v(0)|+
   \frac{M}{|k|\sqrt{h-\sigma}}\|v\|_\sigma,\qquad
 \frac{M}{|k|\sqrt{h-\sigma}}\le\frac{\sqrt2}{8}<\frac12 .
\]
Thus $|w(y,k,t)|\le2|w(d,k,t)|e^{-h(y-d)/2}$ for $y\ge d$.
By \eqref{point} at $d$ and at each fixed $y$ this inequality
passes to general $q_+$ by strong smooth approximation.

We have $\|L_+\|_2\le C_M$ by \eqref{ks} and $|L_+|\le1$.
Thus \eqref{leftop} and \eqref{poles} bound $\|\mathbb H^{\rm L}_d1\|_2$,
and Proposition~\ref{prop:freecancel} bounds $\|M_d-1\|_2$ uniformly for
$0\le t\le T$. In \eqref{Z} apply Cauchy--Schwarz to both integrals,
using $|L_+|\le1$ on $\R$, \eqref{poles} and
$|k-\ii\kappa|\ge h-(M/2)^{2/3}>0$ on $\Gamma$.
This bounds $Z_d$ uniformly on $\Gamma$. Since
$|\xi_{d/2,t/2}|=e^{-hd+4h^3t-12ht\ell^2}$, we obtain
\begin{equation}\label{major}
 |w(y,k,t)|\le C e^{-h(y-d)/2}e^{-12ht\ell^2},
 \qquad y\ge d,\quad 0\le t\le T .
\end{equation}

\paragraph{Passage to the limit.}
Suppose $\|p_{+,n}+p_{-,n}\|_2\le M$ and, in the respective $L^2$ spaces,
\[
 p_{+,n}\longrightarrow q_+\quad\text{strongly},\qquad
 p_{-,n}\rightharpoonup q_-\quad\text{weakly}.
\]
By Proposition~\ref{prop:weakcontour} and \eqref{coeff},
$a_n\to a$ in $L^1(\Gamma)$. By \eqref{point} on $[d,A]$ and
\eqref{major} on $(A,\infty)$,
\[
 \varepsilon_n:=\sup_{k\in\Gamma,\,0\le t\le T}
 \|w_n(\cdot,k,t)-w(\cdot,k,t)\|_{L^2(d,\infty)}\longrightarrow0 .
\]
By Proposition~\ref{prop:freecancel} and its proof, $M_y-1$ is continuous
in $y,t$ in $H^2_+$. Thus the numerators in \eqref{Z} are
continuous in $L^2(\R)$ and $L^2(\mu)$ by dominated convergence
for the phases and \eqref{poles}. This gives joint continuity of
$w$ in $y,k,t$ and, by \eqref{major}, continuity in $k,t$ with values in
$L^2(d,\infty)$. Write $B$ for a common bound on the norms of
these vectors and their approximants.

By \eqref{K} and \eqref{trbound} we have in trace norm
\[
 K_d(t)=\int_\Gamma a(k)\,
 \big(w(\cdot,k,t)\otimes_b w(\cdot,k,t)\big)\frac{\dd k}{2\pi}.
\]
Expanding the difference of the two rank-one operators and
compressing to $(x,\infty)$ gives
\[
 2\pi\sup_{x\ge d,\,0\le t\le T}\|K_{x,n}(t)-K_x(t)\|_{\Sone}
 \le B^2\|a_n-a\|_{L^1(\Gamma)}
       +2B\|a\|_{L^1(\Gamma)}\varepsilon_n\longrightarrow0 .
\]
Dominated convergence gives trace-norm continuity of $K_d(t)$
and joint continuity of the absolutely convergent kernel in $y,z,t$.
Since $a(-\bar k)=\overline{a(k)}$ by \eqref{coeff} and
$Z_y(-\bar k)=\overline{Z_y(k)}$ by Sect.~\ref{sec:agreement} and
\eqref{point}, reflection in \eqref{K} gives a real symmetric kernel.
By \eqref{major} and Sect.~\ref{sec:contour},
\[
 \|K_x(t)\|_{\Sone}\le
 A_x(t):=\int_\Gamma |a(k)|\,\|w(\cdot,k,t)\|_{L^2(x,\infty)}^2
 \frac{|\dd k|}{2\pi}\le C e^{-h(x-d)},\qquad x\ge d .
\]
If $q_-=0$ then $K_x=0$. If $q_+=0$ then $Z_y=1$ and \eqref{K}
is the free-side Marchenko kernel for $q_-$.

\paragraph{The height of the contour and the kernel at time zero.}
For fixed $y,z$ the factors $Z_y,Z_z$ are analytic and bounded on
$\Im k\ge h$ by \eqref{Z} and \eqref{point}. There $a$ is analytic
and $a(k)=O(|k|^{-1})$ by Sect.~\ref{sec:contour}. For $h\le\eta\le H$
and $t\ge0$,
\[
 |\xi_{(y+z)/2,t}(\ell+\ii\eta)|
 =e^{-\eta(y+z)+8t\eta^3-24t\eta\ell^2}.
\]
Thus the vertical integrals vanish as $|\ell|\to\infty$ for fixed $H$.
Moving $\Gamma$ to height $H$ proves independence of the admissible height.
At $t=0$ the integral on the new line is bounded by
$C_{y,z}e^{-H(y+z)}M/\sqrt H$ by Sect.~\ref{sec:contour}.
Letting $H\to\infty$ gives $K_x(y,z)=0$ when $y+z\ge0$.
Hence $K_x(0)=0$ for $x\ge0$, and for $x<0$ we may restrict both
variables to $(x,-x)$.

\begin{remark}[Infinitely many bound states of the full potential]
A negative eigenvalue corresponds to $m_++m_-=0$ if its eigenfunction
is nonzero at the cut and to a common Dirichlet pole otherwise.
For smooth split approximants and $t>0$, subtract \eqref{raisedF}
for $p_{+,n}$ from that for $p_n$. By \eqref{Fmarch} the contour
integral for $G_n=R_{p_n}-R_{p_{+,n}}$ already includes the difference
of the two discrete sums. Each shift crosses finitely many poles.
We pass to the limit on the common line above them all, in trace
norm for $K_{x,n}$ down to $t=0$. This covers both cases even
when the limiting eigenvalues accumulate at zero.
\end{remark}

\begin{proposition}[Scalar evaluation of the relative determinant]\label{prop:series}
For $x\in\R$ and $t\ge0$ we have the absolutely convergent expansion
\begin{equation}\label{fredseries}
 \mathcal J(x,t)=1+\sum_{j=1}^\infty\frac1{j!}
   \int_{(x,\infty)^j}\det\!\big[K_x(y_a,y_b)\big]_{a,b=1}^j
       \dd y_1\cdots\dd y_j .
\end{equation}
The integral of the absolute value, including $1/j!$, is at most
$A_x(t)^j/j!$. The error after $N$ terms is at most
$e^{A_x(t)}A_x(t)^{N+1}/(N+1)!$.
\end{proposition}
\begin{proof}
Put $f_y=w(y,\cdot,t)$ in $L^2(\Gamma,|a(k)|\,|\dd k|/(2\pi))$
and $\omega=a/|a|$ where $a\ne0$, with $\omega=1$ elsewhere.
Since $K_x(y,z)=\langle f_y,\overline{\omega f_z}\rangle$,
Gram's inequality gives
\[
 |\det[K_x(y_a,y_b)]_{a,b=1}^j|\le\prod_{a=1}^j\|f_{y_a}\|^2,
 \qquad \int_x^\infty\|f_y\|^2\dd y=A_x(t).
\]
Integration gives the first bound, and summing the exponential
tail gives the second. For the projection $P_R$ onto $L^2(x,R)$,
\eqref{trbound} and Cauchy--Schwarz on $\Gamma$ give
\[
 \|K_x-P_RK_xP_R\|_{\Sone}\le 2\sqrt{A_x(t)A_R(t)}\longrightarrow0 .
\]
Apply the Fredholm series \cite[Eq.~(3.7)]{Bornemann} to the trace
class compression with continuous kernel on $[x,R]^2$. Let $R\to\infty$
using trace-norm continuity of the determinant and the bounds above.
\end{proof}

\subsection{The regularized determinant for the right fragment}\label{sec:background}
Let $q_+\in L^2(0,\infty)$ be real, $0\le t\le T$ and
$I_x=(-\infty,x)$. Put $F=F_+(\cdot,t)$. By \eqref{fragdiag} and
the proof of Proposition~\ref{prop:twowaves}, on $L^2(I_x)$ we have
\begin{equation}\label{leftkernel}
 H_x(y,z):=\mathbb H^{\rm L}_x(y,z)=F\bigl((y+z)/2\bigr),\qquad y,z<x .
\end{equation}
Only the interval depends on $x$. If $H_x,H_0$ are trace class,
compression to the intervening interval gives
\[
 \operatorname{tr}H_x-\operatorname{tr}H_0=\int_0^x F(s)\dd s
\]
by the linear term of the Fredholm series \cite[Eq.~(3.7)]{Bornemann}.
Thus the exponential in \eqref{fragdiag} restores the trace up to
an $x$-independent factor. In general $H_x$ is Hilbert--Schmidt
and we shall take the trace only of a product.

\paragraph{The row and the triangular factorization.}
Write $f_x(y)=F((x+y)/2)$ and let $r_x$ be the extended row of
Theorem~\ref{thm:direct}. Thus
\[
 r_x(y)=f_x(y)-\int_{I_x}r_x(z)f_y(z)\dd z,\quad y\in\R,\qquad
 Q(x,t)=\langle f_x,r_x\rangle_{I_x}\ge0 .
\]
Indeed $r_x=(I+H_x)^{-1}f_x$ on $I_x$ by Proposition~\ref{prop:freecancel}.

The extended row is jointly continuous in $x,y,t$. Fix $d\in\R$ and
put $P_x=\mathbf1_{I_x}$ on $L^2(I_d)$. For $x\le d$ the zero extension of
$r_x|_{I_x}$ is $(I+P_xH_dP_x)^{-1}P_xf_x$. This vector is continuous
in $x,t$ by strong continuity of $P_x$, continuity of $H_d$ in $\Stwo$
and continuity of $F$ in $H^1(I_d)$ from Sect.~\ref{sec:freecancel}.
For the compression use finite-rank approximation. The row equation
now gives the assertion, taking $d$ larger than both $x$ and $y$.

By symmetry of the kernel and the uniform inverse bound for $x\le d$,
\[
 \int_{I_d}\|r_x\|_{L^2(I_x)}^2\dd x
 \le C\int_{I_d}\|f_x\|_{L^2(I_x)}^2\dd x
 =\tfrac{C}{2}\|H_d\|_{\Stwo}^2 .
\]

On $L^2(I_x)$ let $V_x$ have kernel $-r_y(z)\mathbf1_{z<y}$.
Then $V_x$ is lower triangular and Hilbert--Schmidt, while
$(I+V_x)(I+H_x)-I$ is upper triangular and Hilbert--Schmidt
since its kernel vanishes for $z<y$ by the row equation.
Sect.~\ref{sec:hankel} and \eqref{det2product} give
\[
 1=\detreg\bigl((I+V_x)(I+H_x)\bigr)
   =\detreg(I+H_x)\exp\{-\operatorname{tr}(V_xH_x)\}.
\]
The trace formula in Sect.~\ref{sec:hankel} gives
\[
 \log\detreg(I+H_x)=\operatorname{tr}(V_xH_x)
   =-\int_{-\infty}^x Q(s,t)\dd s .
\]
The trace integral converges absolutely by Cauchy--Schwarz. Hence
\[
 \partial_x\log\tau_+(x,t)=F(x)-Q(x,t)=r_x(x).
\]
When $q_+=p_+\in C_c^\infty(0,\infty)$, put $v=S_tp_+$.
Reflect \eqref{glmjost} and \eqref{glmrow} at fixed time and use
\eqref{lefttime}. Uniqueness gives $r_x=-A_-(x,\cdot\,;t)$ on $I_x$,
hence by continuity
\begin{equation}\label{leftlogder}
 \partial_x\log\detreg(I+H_x)+F(x)
 =-A_-(x,x;t)=-\tfrac12\int_{-\infty}^x v(s)\dd s .
\end{equation}
This proves \eqref{fragrec} for smooth approximants and fixes the
sign of the correction.

\paragraph{Differentiation at the moving endpoint.}
For $a<b$ the two extended row equations and symmetry give
\[
 Q(b,t)-Q(a,t)=
 \langle f_b-f_a,r_b\rangle_{I_b}
 +\langle f_b-f_a,r_a\rangle_{I_a}
 +\int_a^b r_a(z)r_b(z)\dd z .
\]
Indeed, subtracting the two scalar products leaves
$\langle f_a,r_b\rangle_{I_b}-\langle f_b,r_a\rangle_{I_a}$.
Substitute the row equations for $f_a,f_b$. The double integrals
cancel by Fubini since the kernel is square integrable on $I_b^2$.
For $x<d$ translation of $F\in H^1(I_d)$ gives
$(f_b-f_a)/(b-a)\to\dot f_x$ in $L^2(I_d)$ as $a,b\to x$.
By continuity of the extended row, the average of $r_a r_b$
on $(a,b)$ tends to $r_x(x)^2$. Thus
\[
 \partial_x Q(x,t)=r_x(x)^2+2\langle\dot f_x,r_x\rangle_{I_x},
 \qquad \dot f_x(y)=\tfrac12F'((x+y)/2).
\]
Here $F'$ is the weak derivative. Translation of $F'$ in $L^2$
gives continuity of $\partial_x Q$ in $x,t$. Thus
$\log\detreg(I+H_x)$ is twice continuously differentiable in $x$.

\paragraph{Passage to the limit.}
Let $p_{+,n}\to q_+$ in $L^2(0,\infty)$ with smooth compactly
supported approximants. For $x\le d$,
\[
 \|f_x\|_{L^2(I_x)}^2=2\|F\|_{L^2(I_x)}^2,\qquad
 \|\dot f_x\|_{L^2(I_x)}^2=\tfrac12\|F'\|_{L^2(I_x)}^2 .
\]
These identities and the triangle integral above hold for differences.
By Sect.~\ref{sec:freecancel}, the row norms of
$f_{x,n}-f_x$ and $\dot f_{x,n}-\dot f_x$ tend to zero uniformly
in $x\le d$, $0\le t\le T$. For $f_{x,n}-f_x$ they also tend to
zero in $L^2(I_d,\dd x)$ uniformly in time.
Both bounds for $f_{x,n}-f_x$ carry over to $r_{x,n}-r_x$
by the uniform inverse bounds and convergence in Proposition~\ref{prop:freecancel}.

For any two families of rows we have
\[
 \|\langle g_x,h_x\rangle_{I_x}\|_{L^2_x(I_d)}
 \le\sup_{x\le d}\|g_x\|_{L^2(I_x)}
       \left(\int_{I_d}\|h_x\|_{L^2(I_x)}^2\dd x\right)^{1/2}.
\]
Thus $Q_n$ and $\langle\dot f_{x,n},r_{x,n}\rangle_{I_x}$ converge
both uniformly and in $L^2(I_d)$ uniformly in time. The same holds
for $(F_{+,n}-Q_n)^2$. The bounds apply also to differences at
two times. Hence $Q_n\to Q$ in $C([0,T];H^1(I_d))$, and
\[
 \begin{aligned}
 \partial_x\log\tau_{+,n}&\longrightarrow F_+-Q
                   &&\text{in }C([0,T];H^1(I_d)),\\
 S_t p_{+,n}&\longrightarrow u_+=2\partial_x(Q-F_+)
                   &&\text{in }C([0,T];L^2(I_d)).
 \end{aligned}
\]
This gives the first identity in \eqref{pairing10}.
The logarithms converge in $C([0,T];H^2_{\rm loc}(\R))$ since
their values at zero converge by \eqref{fragdiag} and continuity
of $\detreg$. As $F_+-Q$ vanishes at $-\infty$ by $H^1(I_d)$ regularity,
\[
 \lim_{a\to-\infty}\int_a^x u_+(s,t)\dd s
 =-2\partial_x\log\tau_+(x,t)=-2r_x(x)
\]
as an improper integral.

\paragraph{The two waves at high energy.}
By Proposition~\ref{prop:twowaves},
\[
 \partial_y\log\tau_+(y,t)=r_y(y)
 =\lim_{\lambda\to\infty}\lambda(Z_y(\ii\lambda)-1)
 =\lim_{\lambda\to\infty}\lambda(1-M_y(\ii\lambda)).
\]
Indeed these are the averages of $r_y(y\pm s)$ against
$\lambda e^{-\lambda s}\dd s$ on $s>0$. Use continuity at zero.
Fix $\lambda_0$ above the support of $\mu$. The integrals with weight
$e^{-\lambda_0s}$ converge absolutely, so the tails $s\ge\delta>0$ are
$O(\lambda e^{-(\lambda-\lambda_0)\delta})$.
Thus $u_+=-2\,\dd r_y(y)/\dd y$ in distributions, where the derivative
is the total derivative of the diagonal map $y\mapsto r_y(y)$.

\paragraph{The remaining right tail.}
For $v=S_t p_{+,n}$ let $\|v\|_2\le M$. Take real
$\rho\in C_c^\infty(1,2)$ with $\int\rho^2=1$ and set
$\chi_R(x)=\int_{-\infty}^{x/R}\rho(s)^2\dd s$, $R\ge1$.
By \eqref{kdv},
\[
 \frac{\dd}{\dd t}\int_\R\chi_R v^2
 =-3\int_\R\chi_R' v_x^2+\int_\R\chi_R'''v^2-4\int_\R\chi_R'v^3 .
\]
For $w=R^{-1/2}\rho(\cdot/R)v$, interpolation and Young's
inequality give
\[
 \begin{aligned}
 4\left|\int\chi_R'v^3\right|
 &\le 4M\|w\|_4^2\le CM\|w\|_2^{3/2}\|w'\|_2^{1/2}\\
 &\le\|w'\|_2^2+CM^{4/3}\|w\|_2^2
 \le 2\int\chi_R'v_x^2+C(M^2/R^3+M^{10/3}/R).
 \end{aligned}
\]
Absorb the derivative term and integrate to get
\[
 \sup_{0\le t\le T}\int_{2R}^\infty |v(x,t)|^2\dd x
 \le\int_R^\infty |p_{+,n}(x)|^2\dd x
       +CT(M^2/R^3+M^{10/3}/R).
\]
The initial tails vanish uniformly by strong convergence.
Together with convergence on $I_{2R}$ this makes the solutions
Cauchy in $C([0,T];L^2(\R))$ with limit $u_+$. Thus
$u_+(\cdot,0)=q_+$, $\|u_+(\cdot,t)\|_2=\|q_+\|_2$, and the
equation passes to the limit in distributions since the squares
converge in $C([0,T];L^1(\R))$.

\subsection{Strict positivity of the relative determinant}\label{sec:twopos}
Fix $M>0$, $T>0$ and take $h^{3/2}\ge8M$. Let
$p_n=p_{+,n}+p_{-,n}$ be smooth split data with $\|p_n\|_2\le M$
and $p_{+,n}\to q_+$ strongly in $L^2$. Constants below may depend
on this convergent right-fragment family as well as $M,T,h$; they
are uniform in $n$ and time.
We use $K_{x,n}$ as given by \eqref{K}, including at $t=0$.
For every $d\in\R$, Sect.~\ref{sec:tracelimit} gives
\[
 \|K_{x,n}(t)\|_{\Sone}\le A_d e^{-h(x-d)},\qquad
                        x\ge d,\quad 0\le t\le T,
\]
where $A_d$ is uniform in $n$ and may also depend on $d$.

The determinants $\mathcal J_n$ are continuous on the closed strip
by Sects.~\ref{sec:hankel} and \ref{sec:tracelimit}. For continuity
in $x$ compress by $\mathbf1_{(x,\infty)}$ and use finite-rank
approximation. Taking $d=0$ and using the Lipschitz bound of
Sect.~\ref{sec:hankel} gives $|\mathcal J_n-1|\le C e^{-hx}$ for $x\ge0$.
Fix $a\ge0$ so that $C e^{-ha}\le1/2$.

\paragraph{A uniform lower bound.}
Put $u_n=S_tp_n$ and $u_{+,n}=S_tp_{+,n}$. For $0<t\le T$,
Sect.~\ref{sec:agreement} and Proposition~\ref{prop:transmitted} give
\[
 I+K_{x,n}>0,\qquad \mathcal J_n>0,\qquad
 -2L_n''=u_n-u_{+,n},\qquad L_n=\log\mathcal J_n .
\]
By classical conservation $\|L_n''\|_2\le M$.
On $[a,\infty)$ we have $|L_n|\le B=\log2$ and
$|L_n|\le 2C e^{-hx}$. At some $\zeta\in(a,a+1)$,
$|L_n'(\zeta)|\le2B$ by the mean value theorem.
Taylor's formula and Cauchy--Schwarz give, for $x\le a$,
\[
 |L_n(x,t)|\le B+2B(\zeta-x)+\frac{M}{\sqrt3}(\zeta-x)^{3/2}.
\]
Exponentiating before letting $t\downarrow0$ gives
$\mathcal J_n(x,0)>0$ and extends both bounds to zero. In particular
\begin{equation}\label{loglower}
 |L_n(x,t)|\le C(1+x_-^{3/2}),\qquad
 x_-=\max\{-x,0\},\quad 0\le t\le T .
\end{equation}
For $x\ge d$ denote the resulting bound by $B_d$.
At positive time, for any eigenvalue $\lambda$ of $K_{x,n}$,
the product of the remaining factors in the determinant is at
most $\exp\|K_{x,n}\|_{\Sone}\le e^{A_d}$. Thus
$1+\lambda\ge c_d:=e^{-B_d-A_d}$. By the spectral theorem and
continuity down to zero,
\[
 I+K_{x,n}(t)\ge c_d I,\qquad x\ge d,\quad 0\le t\le T .
\]

Henceforth suppose $p_n\to q$ strongly in $L^2(\R)$.
By Sects.~\ref{sec:tracelimit} and \ref{sec:hankel}, both
$K_{x,n}\to K_x$ in trace norm and $\mathcal J_n\to\mathcal J$
hold uniformly on this strip. Hence $I+K_x\ge c_d I$, $\mathcal J\ge e^{-B_d}$ and
$L_n\to L=\log\mathcal J$ uniformly, with the same bounds on $L$.
The resolvent identity gives
\[
 \|(I+K_{x,n})^{-1}-(I+K_x)^{-1}\|_{\Sone}
 \le c_d^{-2}\|K_{x,n}-K_x\|_{\Sone}\longrightarrow0
\]
uniformly there. By \eqref{cyclic}, for $t>0$,
\[
 \det\{I+(I+\mathbb H_R[p_{+,n}])^{-1}\mathbb H(\Phi_n)\}
 =\mathcal J_n(x,t)\longrightarrow\mathcal J(x,t)>0.
\]
Here we use equality of determinants at each $n$. The right
Marchenko inverses can be unbounded along a sequence
by Proposition~\ref{prop:rightdivergence}.

\paragraph{The weak limit.}
For real $\eta\in C_c^\infty(\R)$,
\[
 \langle u_n-u_{+,n},\eta\rangle
 =-2\int_\R L_n(x,t)\eta''(x)\dd x
 \longrightarrow -2\int_\R L(x,t)\eta''(x)\dd x .
\]
The equality extends to $t=0$ by continuity and convergence is
uniform on $[0,T]$. By Sect.~\ref{sec:background},
$u_{+,n}\to u_+$ in $C([0,T];L^2)$. Since $\|u_n(t)\|_2\le M$,
the distribution $u(t)=u_+(t)-2\partial_x^2 L(\cdot,t)$ acts on
these tests with bound $M\|\eta\|_2$. Thus $u(t)\in L^2$ and by density
\[
 \sup_{0\le t\le T}|\langle u_n(t)-u(t),g\rangle|\to0
                                      \qquad(g\in L^2(\R)).
\]
In particular $u$ is weakly continuous and $u(0)=q$.

\paragraph{Normalization at time zero.}
We have $-2\partial_x^2\log\tau_+(\cdot,0)=q_+$ and
$-2\partial_x^2 L(\cdot,0)=q_-$ in distributions.
By Proposition~\ref{prop:freecancel} and its proof,
$\mathbb H^{\rm L}_0=0$ at $t=0$. Thus $F_+(s,0)=0$ for $s\le0$
by continuity in \eqref{leftkernel}, and $\tau_+(x,0)=1$ for
$x\le0$ by compression and \eqref{fragdiag}. For $x\ge0$,
$K_x(0)=0$ by Sect.~\ref{sec:tracelimit}, so $\mathcal J(x,0)=1$.
Both logarithms are in $H^2_{\rm loc}$ and therefore vanish
together with their first derivatives at the cut. Hence
\[
 \begin{aligned}
 \log\tau_+(x,0)&=-\tfrac12\int_0^x(x-s)q_+(s)\dd s,\\
 \log\mathcal J(x,0)&=-\tfrac12\int_0^x(x-s)q_-(s)\dd s,\\
 \log\{\tau_+(x,0)\mathcal J(x,0)\}
             &=-\tfrac12\int_0^x(x-s)q(s)\dd s .
 \end{aligned}
\]

\begin{lemma}[Preservation of the norm in a weak limit]\label{lem:weaknorm}
Let $v_n$ be real Schwartz solutions of \eqref{kdv} on $[0,T]$
with $\sup_n\|v_n(0)\|_2\le M$ for some $M>0$.
Suppose for some $t\in[0,T]$ that
\[
 v_n(0)\rightharpoonup p,\qquad v_n(t)\rightharpoonup v
                               \quad\text{in }L^2(\R).
\]
Then $\|v\|_2=\|p\|_2$. More precisely, for every $\kappa>0$ with
$\kappa^{3/2}\ge4M$,
\[
 \|r_\kappa(v)\|_2=\|r_\kappa(p)\|_2,
\]
where, for real $f$ with $\|f\|_2\le M$, $r=r_\kappa(f)$ is the
unique real $H^1(\R)$ solution of
\[
 D_\kappa r+r^2=f,\qquad D_\kappa=\partial_x+2\kappa,\qquad
 \|D_\kappa r\|_2\le2M .
\]
\end{lemma}

\begin{proof}
For the modified Miura map see Klaus, Koch and Liu
\cite[(4.5)--(4.7) and Proposition~4.8(2)]{KKL}.
We need estimates uniform over the given ball.
Write $X_\kappa=H^1(\R)$ with norm
\[
 \|r\|_{X_\kappa}^2=\|D_\kappa r\|_2^2
        =\|r_x\|_2^2+4\kappa^2\|r\|_2^2,\qquad
 D_\kappa^{-1}g(x)=\int_{-\infty}^x e^{-2\kappa(x-y)}g(y)\dd y .
\]
On the ball of radius $2M$,
\[
 \|r\|_2\le M/\kappa,\qquad
 \|r\|_\infty\le\|D_\kappa r\|_2/(2\sqrt\kappa)
                  \le M/\sqrt\kappa\le\kappa/4 .
\]
Thus $\|r^2\|_2\le M^2\kappa^{-3/2}\le M/4$ and
$\|r^2-w^2\|_2\le(M/\kappa^{3/2})\|r-w\|_{X_\kappa}$ on this ball.
Hence $r\mapsto D_\kappa^{-1}(f-r^2)$ maps it into itself and
contracts by at most $1/4$. Its fixed point is $4/3$-Lipschitz
in $f$ from $L^2$ to $X_\kappa$.

If $f_j\rightharpoonup f$ in $L^2$ with $\|f_j\|_2\le M$, then
$r_\kappa(f_j)\to r_\kappa(f)$ strongly in $L^2_{\rm loc}$.
Indeed every subsequence has a further subsequence converging
weakly in $H^1$ and, by Rellich's theorem, strongly in $L^2$
on compact intervals. The squares converge in $L^1_{\rm loc}$.
The limit therefore solves the equation for $f$ and remains
in the ball by weak lower semicontinuity. Uniqueness identifies it.
For each fixed $f$, since $2\kappa D_\kappa^{-1}$ is an approximate
identity of norm at most one,
\[
 \|2\kappa r_\kappa(f)-f\|_2
 \le\|(2\kappa D_\kappa^{-1}-I)f\|_2+M^2\kappa^{-3/2}
 \longrightarrow0\qquad(\kappa\to\infty).
\]

\emph{A localized conservation law.}
Fix $n$ and put $u(s)=v_n(s)$, $r(s)=r_\kappa(u(s))$.
Classical conservation gives $\|u(s)\|_2\le M$, whence also
$\|v\|_2,\|p\|_2\le M$ by weak lower semicontinuity.
The smooth map $r\mapsto D_\kappa r+r^2$ from $X_\kappa$ to $L^2$
has invertible derivative
\[
 D_\kappa+2r=(I+2rD_\kappa^{-1})D_\kappa,\qquad
 \|2rD_\kappa^{-1}\|_{2\to2}\le M/\kappa^{3/2}\le1/4 .
\]
By continuity of the chosen branch and the inverse function theorem,
$r\in C^1([0,T];H^1)$ and $u_s=(D_\kappa+2r)r_s$.
Iterating $r_x=u-2\kappa r-r^2$ gives $r\in C([0,T];H^m)$
for every integer $m\ge1$ at this fixed $n$.
With $b=r^2+2\kappa r$, substitution of $u=r_x+b$ gives
\[
 0=u_s+u_{xxx}-6uu_x=(D_\kappa+2r)(r_s+r_{xxx}-6b r_x).
\]
Since $r_s+r_{xxx}-6b r_x\in H^1$, injectivity gives the Gardner
equation $r_s+r_{xxx}-6b r_x=0$. Multiplying by $2r$ yields
\[
 \partial_s(r^2)=\partial_x(-2rr_{xx}+r_x^2+8\kappa r^3+3r^4).
\]
Choose $0\le\chi\le1$ smooth of compact support, equal to one
near zero, and set $\chi_R(x)=\chi(x/R)$, $R\ge1$.
Integration by parts gives
\[
 \frac{\mathrm d}{\mathrm ds}\int_\R\chi_R r^2\dd x
 =\int_\R\chi_R'''r^2\dd x
     -\int_\R\chi_R'(3r_x^2+8\kappa r^3+3r^4)\dd x .
\]
Since $|r|\le\kappa/4$, we have
$8\kappa|r|^3+3r^4\le12\kappa^2r^2$.
Consequently
\[
 \int_\R |3r_x^2+8\kappa r^3+3r^4|\dd x
 \le3\|D_\kappa r\|_2^2\le12M^2 .
\]
Writing
$r_n(s)=r_\kappa(v_n(s))$ we obtain
\[
 \left|\int_\R\chi_R(r_n(t)^2-r_n(0)^2)\dd x\right|
 \le M^2 T\left(\frac{\|\chi'''\|_\infty}{\kappa^2R^3}
                  +\frac{12\|\chi'\|_\infty}{R}\right).
\]
For fixed $\kappa,R$ let $n\to\infty$ using local strong convergence
at the two times. We have already estimated the flux, so no limit
of $(\partial_x r_n)^2$ is needed. Letting $R\to\infty$ by dominated
convergence gives $\|r_\kappa(v)\|_2=\|r_\kappa(p)\|_2$.
Multiply by $2\kappa$ and let $\kappa\to\infty$ for the two fixed
profiles $v,p$ to obtain $\|v\|_2=\|p\|_2$.
\end{proof}

\paragraph{Strong convergence.}
By Lemma~\ref{lem:weaknorm}, $\|u(t)\|_2=\|q\|_2$ at every time.
Weak continuity and constancy of the norm give strong continuity.
A finite net in the compact set $u([0,T])$ and the common norm bound
allow us to take $g=u(t)$ in the uniform weak convergence above.
Consequently
\[
 \|u_n(t)-u(t)\|_2^2=\|p_n\|_2^2-\|q\|_2^2
    -2\Re\langle u_n(t)-u(t),u(t)\rangle\longrightarrow0
\]
uniformly on $[0,T]$. Thus $u_n^2\to u^2$ in $C([0,T];L^1)$,
and the equation passes to the limit in distributions with initial value $q$.

Fix $d\in\R$. By uniform convergence on the strip and the common
exponential bound at $+\infty$, $L_n\to L$ in $C([0,T];L^2(d,\infty))$.
Also $-2L_n''=u_n-u_{+,n}\to u-u_+$ in $C([0,T];L^2(\R))$.
Apply the unit interval estimate
$\|f\|_{H^2(I)}\le C(\|f\|_{L^2(I)}+\|f''\|_{L^2(I)})$
to differences on successive unit intervals starting at $d$.
Summing the squares gives
\[
 \log\mathcal J_n\longrightarrow\log\mathcal J
                      \quad\text{in }C([0,T];H^2(d,\infty)).
\]

\subsection{Completion of the proof and identification of the flow}\label{sec:wp8}
For $t\ge0$ denote the right side of \eqref{tworec} by $U_tq$.
Since $K_x=0$ for a vanishing left fragment, \eqref{fragrec}
gives $U_tq_+$. By Sects.~\ref{sec:background} and \ref{sec:twopos}
both fields are distributional solutions, continuous in $L^2$
with the prescribed initial values and conserved norms.
For real smooth split data $p_n\to q$ in $L^2$ we have
$S_\cdot p_n\to U_\cdot q$ in $C([0,T];L^2)$ for every $T>0$.
The construction is independent of the admissible height by
Sect.~\ref{sec:tracelimit}.

\paragraph{Continuity in the initial profile.}
Suppose $q_n\to q$ in real $L^2(\R)$. Fix $d\in\R$, $T>0$
and a common admissible line. Proposition~\ref{prop:freecancel}
and Sect.~\ref{sec:tracelimit} give the two operator limits of
Corollary~\ref{cor:detstability} directly.
By \eqref{fragdiag}, convergence of $F_{+,n}$ in Sect.~\ref{sec:freecancel}
and continuity of $\detreg$, we have
$\log\tau_{+,n}\to\log\tau_+$ uniformly on compact rectangles in
$\R\times[0,T]$, since the limiting determinant is positive there.
By Sect.~\ref{sec:twopos}, in particular \eqref{loglower},
$L_n=\log\mathcal J_n$ converges to
$L=\log\mathcal J$ uniformly on $[d,\infty)\times[0,T]$ and, by
the common exponential bound, in $C([0,T];L^2(d,\infty))$.

For $(f_n,f)=(q_n,q)$ or $(q_{+,n},q_+)$, \eqref{pairing10}
and density now give
\[
 \sup_{0\le t\le T}|\langle U_tf_n-U_tf,g\rangle|\to0
                                      \qquad(g\in L^2(\R)).
\]
Since $\{U_tf:0\le t\le T\}$ is compact, the finite net argument
of Sect.~\ref{sec:twopos} permits $g=U_tf$.
Expanding the squares and using conservation gives
\[
 \sup_{0\le t\le T}
 \left|\|U_tf_n-U_tf\|_2^2-\|f_n-f\|_2^2\right|\to0 .
\]
This proves strong convergence of both fields. By \eqref{fragrec}
and \eqref{tworec} the second derivatives of both logarithms
therefore converge in $C([0,T];L^2(\R))$. The unit interval estimate of
Sect.~\ref{sec:twopos} gives both $H^2$ limits.

\paragraph{Agreement on Schwartz data.}
Let $v$ be the classical solution with real Schwartz initial
profile $v_0$. Take smooth split $p_n\to v_0$ in $L^2$.
For $z=S_t p_n-v$ we have $z_t+z_{xxx}=6(vz)_x+3(z^2)_x$, whence
\[
 \frac{\mathrm d}{\mathrm dt}\|z(t)\|_2^2
   =6\int_\R v_xz^2\dd x\le6\|v_x(t)\|_\infty\|z(t)\|_2^2 .
\]
Since $\int_0^T\|v_x(t)\|_\infty\dd t$ is finite and independent
of $n$, Gronwall's inequality gives $U_t v_0=v(t)$ even when
$v_0$ does not vanish near the cut.

\paragraph{Negative times and the group law.}
Write $f^\vee(x)=f(-x)$ and set $U_tq=(U_{-t}(q^\vee))^\vee$
for $t<0$. The outward Weyl pairs for $q^\vee$ and $(q_+)^\vee$
are $(m_-,m_+)$ and $(m_0,m_+)$, respectively.
Reflection preserves \eqref{kdv} when time is reversed.
The common strong trace cancels the boundary terms at zero.
The isometry of reflection gives convergence in $C([-T,T];L^2)$,
and symmetry gives classical agreement for either sign of time.

Since the classical flow preserves the Schwartz class
(see the discussion following \cite[Theorem~1.1]{KV}),
$U_tU_s=U_{t+s}$ there. Continuity and density extend the
identity to real $L^2$ and give uniqueness of the continuous
extension. This proves Theorem~\ref{thm:direct} and
Corollary~\ref{cor:detstability}.

\paragraph{Identification with the usual KdV flow.}
By Killip and Vi\c{s}an \cite[Theorem~1.1]{KV} the classical
flow extends continuously in $H^{-1}$. Since $L^2\hookrightarrow H^{-1}$,
the same Schwartz approximants give $U_tq=S_tq$.

\paragraph{Weak convergence of the left fragment.}
Suppose now that $q_n=q_{+,n}+q_{-,n}$ with
$q_{+,n}\to q_+$ strongly and
$q_{-,n}\rightharpoonup q_-$ weakly in the respective $L^2$ spaces.
Sect.~\ref{sec:tracelimit} still gives trace norm convergence
on a common line. Thus the uniform weak convergence and the
squared distance formula above hold for $f_n=q_n$, $f=q$. Also $L_n\to L$ in
$C([0,T];L^2(d,\infty))$, while $L_n''$ is bounded in
$C([0,T];L^2(\R))$ by \eqref{tworec} and conservation.
The unit interval estimate and Sobolev interpolation give
\[
 L_n\to L\quad\text{in }C([0,T];H^s(d,\infty)),\qquad 0\le s<2 .
\]
The endpoint can fail at $t=0$. Take $q_{+,n}=0$ and
$q_{-,n}=\sqrt2\sin(n\pi(x+1))\mathbf1_{(-1,0)}(x)$.
These left data tend weakly to zero by orthonormality, whereas
$\|L_n''(\cdot,0)\|_{L^2(-1,\infty)}=1/2$ by \eqref{tworec}.

\section{The Reflection Coefficient of the Weyl Pair}\label{sec:kotrefl}
The factor $1-L_+R_-$ in \eqref{coeff} also occurs in the reflection
probability of the full potential. Let $q\in L^2(\R)$ be real,
$q_\pm=q\mathbf1_{\R_\pm}$ and $m_\pm=\pm\Psi_\pm'(0)/\Psi_\pm(0)$
the two outward Weyl functions, where $\Psi_\pm$ solve
$-\Psi''+q\Psi=z\Psi$ and are square integrable at $\pm\infty$.
For $k>0$ take both boundary values
at $k^2+\ii0$ and put
\[
 \mathcal R_q(k)=\frac{m_++\overline{m_-}}{m_++m_-},\qquad
 l=L_+(k)=\frac{\ii k-m_+}{\ii k+m_+},\qquad
 r=R_-(k)=\frac{\ii k-m_-}{\ii k+m_-}.
\]
Here $l,r$ describe incidence from the free side of the two fragments.
In this convention the conjugation is on $m_-$. For related conventions see
\cite[Sect.~4]{RybkinFlow}, \cite[p.~59]{KotaniRIMS},
\cite[Thm.~3 and (5)]{KotaniUnified} and
\cite[Lemmas~2.1--2.2]{KotaniLi}.
By \eqref{ks}, $|l|,|r|<1$ a.e.
Substitution gives
\begin{equation}
 \mathcal R_q=\frac{1+r}{1+\bar r}\,\frac{\bar r-l}{1-lr},\qquad
 1-|\mathcal R_q|^2=\frac{(1-|l|^2)(1-|r|^2)}{|1-lr|^2}. \label{kotreflect}
\end{equation}

\begin{proposition}[Continuity and the whole-line sum rule]\label{prop:kotrefl}
Let $q_n\to q$ in real $L^2(\R)$. Then
\begin{equation}
 \mathcal R_{q_n}\longrightarrow\mathcal R_q
 \quad\text{in }L^2\big((0,\infty),(1+k^2)\dd k\big). \label{kotreflconv}
\end{equation}
Write $E(z)=-\log(1-|z|^2)$ for $|z|<1$ and
$J(f)=\int_0^\infty k^2 E(f(k))\dd k$. In addition,
$k^2 E(\mathcal R_{q_n})\to k^2 E(\mathcal R_q)$ in $L^1(0,\infty)$.
Let $-\kappa_j(v)^2$ be the negative eigenvalues of the full-line
Schr\"odinger operator with potential $v$, and put
$\mathcal S(v)=\sum_j\kappa_j(v)^3$. Then
\begin{equation}
 \|q\|_2^2=\frac{16}{3}\mathcal S(q)+\frac8\pi J(\mathcal R_q). \label{kotfullsum}
\end{equation}
In the notation of Sect.~\ref{sec:realdata} the continuous term has the representation
\[
 J(\mathcal R_q)=D(l,\bar r)^2
   =\sum_{j\ge1}\frac1j\int_0^\infty
          k^2|l(k)^j-\overline{r(k)}^{\,j}|^2\dd k .
\]
In addition,
$D(\mathcal R_{q_n},\mathcal R_q)\to0$. In particular, $q$ is reflectionless on the positive spectrum precisely when
$l=\bar r$ a.e. on $(0,\infty)$.
\end{proposition}
\begin{proof}
\emph{The distance identity.}
Let $X=L^2((0,\infty),k^2\dd k)$, $\mathcal H=\ell^2(X)$ and
$\Phi(f)=(f^j/\sqrt j)_{j\ge1}$, denoted by $F(f)$ in Sect.~\ref{sec:realdata}.
Thus $D(f,g)=\|\Phi(f)-\Phi(g)\|_{\mathcal H}$. Pointwise, \eqref{kotreflect} gives
\[
 E(\mathcal R_q)=E(l)+E(r)+2\log|1-lr|
     =\sum_{j\ge1}\frac{|l^j-\bar r^{\,j}|^2}{j}.
\]
Indeed $2\log|1-lr|=-2\Re\sum_{j\ge1}(lr)^j/j$, which gives exactly
the cross terms. This explains the conjugation of $r$ in the distance.
Integrate the nonnegative series. Its integral with weight $k^2$
is bounded by $2J(l)+2J(r)<\infty$ by \eqref{ks}.

\textit{Strong convergence.}
Theorem~\ref{prop:weakdata} applied separately to the two fragments implies
$V_n=\Phi(l_n)-\Phi(\bar r_n)\to V=\Phi(l)-\Phi(\bar r)$ in $\mathcal H$.
The pointwise series above and Cauchy--Schwarz give
\[
 \int_0^\infty k^2|E(\mathcal R_{q_n})-E(\mathcal R_q)|\dd k
 \le (\|V_n\|_{\mathcal H}+\|V\|_{\mathcal H})\|V_n-V\|_{\mathcal H}\longrightarrow0.
\]
To recover the complex coefficient, every subsequence admits a
further subsequence along which $l_n\to l$ and $r_n\to r$ a.e.
Then \eqref{kotreflect} yields $\mathcal R_{q_n}\to\mathcal R_q$ a.e. This uses only $|l|,|r|<1$ a.e. On every compact interval in $(0,\infty)$ each
power of $\mathcal R_{q_n}$ converges in $L^2$ along this subsequence
by $|\mathcal R_{q_n}|\le1$. Testing against finite sequences of compactly
supported functions and using the uniform norm bound gives
$\Phi(\mathcal R_{q_n})\rightharpoonup\Phi(\mathcal R_q)$ in $\mathcal H$. Moreover,
\[
 \|\Phi(\mathcal R_{q_n})\|_{\mathcal H}^2
 =\|V_n\|_{\mathcal H}^2\longrightarrow\|V\|_{\mathcal H}^2
 =\|\Phi(\mathcal R_q)\|_{\mathcal H}^2.
\]
This proves strong convergence in $\mathcal H$ for the subsequence,
hence for the original sequence by the subsequence criterion.
The first coordinate gives convergence in $X$. For the unweighted
norm use $\int_0^\eta|\mathcal R_{q_n}-\mathcal R_q|^2\dd k\le4\eta$ and
$k^2\ge\eta^2$ on $[\eta,\infty)$. This proves \eqref{kotreflconv}.

\emph{The classical identity and the phase.}
For a Schwartz potential let $L$ be the left reflection coefficient
of the full potential, and let $f=\psi_-(\cdot,k)$, $g=\psi_+(\cdot,k)$.
The Wronskian $W(f,g)=fg'-f'g$ and \eqref{basic} give
\[
 \mathcal R_q=\frac{f(0)}{\overline{f(0)}}\,
       \frac{W(\bar f,g)}{W(f,g)}
      =-L(k)\frac{\psi_-(0,k)}{\overline{\psi_-(0,k)}} .
\]
Indeed $Tg=\bar f+Lf$, and $W(f,\bar f)=2\ii k$.
Thus $|\mathcal R_q|=|L|=|R|$.
The phase factor matters. For instance, if $q_+=0$, \eqref{kotreflect} gives
$\mathcal R_q=\bar r(1+r)/(1+\bar r)$ while $R=r$. Equality of the moduli alone does not give the classical phase law
for $\mathcal R_q$. The reconstruction in Theorem~\ref{thm:direct}
keeps the free-side data separate.

For smooth compactly supported $q$, translate its support into the positive half-line. Translation
preserves the eigenvalues and the scattering modulus. Formula
\eqref{ks} for this zero extension proves \eqref{kotfullsum} in this case.

\emph{The discrete term.}
For real $v\in L^2(\R)$ the spectral theorem gives
\[
 \mathcal S(v)=\sup_{\{f_j\}}\sum_j
 \left(-\|f_j'\|_2^2-\int_\R v|f_j|^2\dd x\right)_+^{3/2}
\]
over finite orthonormal systems in $L^2$ with $f_j\in H^1$.
Jensen's inequality for $s\mapsto(-s)_+^{3/2}$ and Bessel's
inequality give the upper bound. Finite families of eigenfunctions
give equality in the supremum. Thus $\mathcal S$ is convex and lower
semicontinuous. By the smooth case and density,
$0\le\mathcal S(v)\le3\|v\|_2^2/16$ for all $v$.
On the ball of radius $M>0$ put $d=\|w-v\|_2$.
For $0<d\le M$, take $\theta=d/M$ and write
$w=(1-\theta)v+\theta(v+(w-v)/\theta)$. Convexity gives
$\mathcal S(w)-\mathcal S(v)\le(3/4)Md$. Interchange $v,w$.
For $d>M$ the quadratic bound suffices. This proves continuity
and completes the passage to \eqref{kotfullsum}. See \cite[p.~770, end of Sect.~7]{KS} for the
indication of a whole-line extension.
\end{proof}

\begin{corollary}[Sum rule for the interaction]\label{cor:interactionsum}
For every real $q\in L^2(\R)$,
\[
 \int_0^\infty k^2\log|1-L_+(k)R_-(k)|\dd k
  =\frac\pi3\big\{\mathcal S(q_+)+\mathcal S(q_-)-\mathcal S(q)\big\}.
\]
The integral converges absolutely. The sums for $q_\pm$ refer to
the zero extensions of the two fragments to the whole line.
\end{corollary}
\begin{proof}
By \eqref{kotreflect}, twice the logarithm equals
$E(\mathcal R_q)-E(l)-E(r)$, whose three terms are integrable with
weight $k^2$. Subtract the two instances of \eqref{ks} from \eqref{kotfullsum}
and use $\|q\|_2^2=\|q_+\|_2^2+\|q_-\|_2^2$.
\end{proof}
Thus the denominator in \eqref{coeff} determines the change in the
cubic eigenvalue sum when the two fragments are joined.

\begin{corollary}[Invariance under the KdV flow]\label{cor:weylflow}
For every real $q\in L^2(\R)$ and every fixed $t\in\R$,
\[
 |\mathcal R_{S_tq}(k)|=|\mathcal R_q(k)|\quad\text{for a.e. }k>0 .
\]
In particular, if $l_t,r_t$ are the free-side coefficients of
$(S_tq)\mathbf1_{\R_+}$ and $(S_tq)\mathbf1_{\R_-}$, then
\[
 D(l_t,\overline{r_t})=D(l,\bar r).
\]
Thus the split is made after evolving the full initial profile.
\end{corollary}

\begin{proof}
For smooth compactly supported $q_n$ the evolved potential is Schwartz.
The Wronskian formula in the proof of Proposition~\ref{prop:kotrefl}
and \eqref{righttime}--\eqref{lefttime} give the assertion for such data. For negative
time the same conclusion follows by reflection and interchange of
the two directions of incidence. Put $Y=L^2((0,\infty),(1+k^2)\dd k)$. Take
$q_n\to q$ in $L^2$. Theorem~\ref{thm:direct}(iii) gives $S_tq_n\to S_tq$ in $L^2$.
Thus by \eqref{kotreflconv},
\[
 \big\|\,|\mathcal R_{S_tq}|-|\mathcal R_q|\,\big\|_Y
 \le\|\mathcal R_{S_tq}-\mathcal R_{S_tq_n}\|_Y+\|\mathcal R_{q_n}-\mathcal R_q\|_Y
 \longrightarrow0 .
\]
The distance identity proves the second assertion.
\end{proof}
The exceptional null set in $k$ may depend on $t$. The only input
from Theorem~\ref{thm:direct}(iii) is strong convergence at the chosen time.
For the usual KdV flow this follows independently from
$L^2$ well-posedness \cite{Bourgain}.

\section{Relation to Kotani's Approach}\label{sec:kotani}

The relation between Weyl functions and the Sato--Segal--Wilson
solutions of KdV goes back to Johnson \cite{Johnson}. Kotani
outlined his construction on Marchenko's class in \cite{KotaniKyoto}
and developed it for generalized reflectionless potentials in
\cite{KotaniEarly}. For the determinant expressed directly in terms
of the two Weyl functions see \cite{KotaniAnnouncement} and
\cite[Thms.~1.2--1.3]{Kotani}. For nonvanishing of the $\tau$-function in that setting we
refer to the latter paper, where Kotani also points out a difficulty
in his earlier proofs \cite[p.~304]{Kotani}.

In \cite[p.~8]{KotaniUnified} Kotani compares his approach with the
Hankel determinant of \cite{Hirota} for step-like profiles decaying on
the right. The issue he raises is how to dispense with decay on the
right. For $L^2$ profiles we can retain the Hankel approach by
separating off the evolution of the right fragment. This leads to
a precise question about Kotani's construction. How does his
$\tau$-function change when $m_+$ is fixed and the free left Weyl
function $m_0$ is replaced by $m_-$?

We first identify the coefficient of our relative determinant in
the Weyl symbol. We then compare the high-energy hypotheses and
explain what remains to be determined at the level of the
$\tau$-functions.

\subsection{The two halves of the symbol}

We use the notation of \cite[Secs.~1--2]{KotaniUnified}, writing
$\zeta$ for Kotani's variable and $s$ for his time. His energy is
$-\zeta^2$ and his equation is $v_s=\tfrac14v_{xxx}-\tfrac32vv_x$.
Thus $s=-4t$, and
\begin{equation}
 \mathfrak m(\zeta)=
 \begin{cases}
   -m_+(-\zeta^2),&\Re\zeta>0,\\
    m_-(-\zeta^2),&\Re\zeta<0,
 \end{cases}
 \qquad g(\zeta)=e^{x\zeta-4t\zeta^3},\qquad
 g(-\ii k)=\xi_{x/2,t/2}^{-1}(k).
 \label{kotpair}
\end{equation}
The Weyl symbol $\mathbf a=(1,\mathfrak m(\zeta)/\zeta)$ acts by
$\mathbf a f=f_e+(\mathfrak m/\zeta)f_o$, where $f_e,f_o$ are the
even and odd parts. At $\zeta=-\ii k$, $\Im k>0$, write
$m_\pm=m_\pm(k^2)$. Substitution of \eqref{dr} gives
\begin{equation}
 \binom{(\mathbf a f)(\zeta)}{(\mathbf a f)(-\zeta)}
 =
 \frac1{2\ii k}
 \begin{pmatrix}\ii k+m_+&0\\0&\ii k+m_-\end{pmatrix}
 \underbrace{\begin{pmatrix}1&L_+\\ R_-&1\end{pmatrix}}_{C(k)}
 \binom{f(\zeta)}{f(-\zeta)} .
 \label{kotmatrix}
\end{equation}
In particular, on $\Gamma$ the coefficient of our kernel is
\begin{equation}
 a(k)=-[C(k)^{-1}]_{21}=\frac{R_-(k)}{1-L_+(k)R_-(k)} .
 \label{kotschur}
\end{equation}
This is a pointwise identity before Cauchy projection. It gives
one scalar coefficient of \eqref{K}. Inverting the projected
Toeplitz operator requires a separate argument, as does the
construction of the transmitted waves $Z_y$.

\subsection{The high-energy condition}
In \cite{Kotani} the Schr\"odinger operator is bounded below and
reflectionless above a finite energy. In \cite{KotaniUnified} Kotani
dispenses with the latter hypothesis. His construction covers
smooth oscillating data, including classes of almost periodic
potentials outside $L^2$. The high-energy behavior of the Weyl
functions still enters the direct criterion. For the cubic flow it
uses $L\ge4$ and, at $L=4$, requires
\begin{equation}
 \mathfrak m(\zeta)=\zeta+b_1\zeta^{-1}+b_2\zeta^{-2}
                     +O(|\zeta|^{-3})
 \label{kotM}
\end{equation}
with the same coefficients in both exterior components of his contour
$\Re\zeta=\pm\omega(\Im\zeta)$, $\omega(y)=O(|y|^{-2})$.
This choice keeps both $g$ and $g^{-1}$ bounded in the interior.
Our contour $\Im k=h$ stays fixed. For $t>0$ the Gaussian bound
\eqref{major} controls the two transmitted waves there. The inverse
phase enters the left Marchenko equation \eqref{hardy}, to which
Proposition~\ref{prop:freecancel} applies.

\paragraph{A Wigner--von Neumann example.}
For a discussion of Wigner--von Neumann potentials in Kotani's
setting see \cite[Sect.~5.1.2]{KotaniBook}. Here we examine the
role of the point of separation in \eqref{kotM}.
For the potential in \cite[(3.6)--(3.8)]{Resonance}, supported on the
left after removal of the bound state, put $A=\kappa^3+\kappa$.
Here $m_+=m_0$ and
\[
 R_-(k)=\frac{k-\ii\kappa}{k+\ii\kappa}
                \frac{\ii A}{k^3-k+\ii A}.
\]
For $\Re\zeta<0$ take $k=-\ii\zeta$. Cancelling $\zeta+\kappa$ gives
$R_-(-\ii\zeta)=A/[(\zeta-\kappa)(\zeta^2-\kappa\zeta+\kappa^2+1)]$.
Consequently \eqref{dr} yields
\begin{equation}
 \mathfrak m(\zeta)=
 \begin{cases}
 \zeta,&\Re\zeta>0,\\[2pt]
 \displaystyle\zeta-\frac{2A}{(\zeta-\kappa)^2+\kappa^2+1},
                  &\Re\zeta<0 .
 \end{cases}\label{kotwvn}
\end{equation}
The coefficients of $\zeta^{-2}$ are $0$ and $-2A$. Thus even along
the two real rays \eqref{kotM} fails. The obstruction here is the
mismatch at the cut. The example makes no general assertion about
resonances at finite energy. In our formula $L_+=0$, $Z_y=1$ and
$\tau_+=1$, so the single determinant in \eqref{K} suffices.

\subsection{What the reconstruction determines}

Let $p$ be real, smooth and compactly supported, and suppose that
$p$ vanishes near the origin. For $p$ and $p_+$ consider Kotani's
ordinary determinant \cite[(55)]{KotaniUnified},
\[
 \tau^{\rm K}_p=\det\!\left(g^{-1}T(g\mathbf a_p)T(\mathbf a_p)^{-1}\right),
\]
where $T$ denotes the Toeplitz operator and $\mathbf a_p$ is the
Weyl symbol of $p$. Passing from $p$ to $p_+$ replaces $m_-$ by
$\ii k$. The first row of the full matrix in \eqref{kotmatrix}
is unchanged and the second becomes $(0,1)$. We can now state
the question in terms of determinants. Do we have
\[
 \frac{\tau^{\rm K}_p(x,t)}{\tau^{\rm K}_{p_+}(x,t)}
       =\mathcal J_p(x,t)\,?
\]
Here $\mathcal J_p=D_R[p]/D_R[p_+]$ by \eqref{cyclic}.

To see the normalization issue, fix $t>0$. Suppose the two
nonvanishing Toeplitz determinants reconstruct $S_tp$ and $S_tp_+$
by taking $-2\partial_x^2$ of their logarithms. Subtracting the
two formulas and using \eqref{cyclic} gives
\[
 \partial_x^2\log\frac{\tau^{\rm K}_p}
                         {\tau^{\rm K}_{p_+}\mathcal J_p}=0.
\]
Thus equality of the reconstructed potentials leaves a factor
$\exp\{A(t)x+B(t)\}$ in the quotient. To settle the identity one
must also match the values and first logarithmic derivatives of
the two sides at one point. We take up this normalization problem,
its dependence on the point of separation and the passage to
$L^2$ data in a separate paper.

\section{Admissibility of the Weyl Pair and Recovery at Time Zero}\label{sec:main}
Theorem~\ref{thm:direct} starts with the Weyl pair of an $L^2$ potential.
For a given pair of Herglotz functions, the following criterion tests this
hypothesis and recovers the initial potential from nonreal samples.

Fix $z_j=\ii+1/j$, $j\ge1$, and a countable $L^2(\R;\R)$-dense
family $\Pcal$ of smooth split potentials of compact support. One may take finite
rational linear combinations of a countable dense system of test
functions supported in the two open half-lines. For
$\M=(m_+,m_-)$ put
\begin{align}
 \Pcal_n(\M)&=\left\{p\in\Pcal:\;
 \max_{\substack{1\leq j\leq n\\\sigma\in\{+,-\}}}
 |m_\sigma[p](z_j)-m_\sigma(z_j)|<1/n\right\},\label{fits}\\
 e_n(\M)&=\inf_{p\in\Pcal_n(\M)}\|p\|_2^2,\qquad
 \Ecal(\M)=\lim_{n\to\infty}e_n(\M). \label{energy}
\end{align}
Here $m_\sigma[p]$ is computed from \eqref{weyl} for the test potential. The sets
decrease, and $\inf\varnothing=+\infty$. Whenever $\Ecal(\M)<\infty$, choose
\begin{equation}
 p_n\in\Pcal_n(\M),\qquad \|p_n\|_2^2\leq e_n(\M)+1/n.
 \label{select}
\end{equation}
For a test potential $p$, its Weyl values are obtained by integrating the
Schr\"odinger equation inward from the free exponential beyond its support.

\begin{theorem}[Admissibility and recovery at time zero]\label{main}
A pair $\M$ of Herglotz functions on $\C_+$ equals $\W(q)$ for a real
$q\in L^2(\R)$ if and only if $\Ecal(\M)<\infty$. The potential is
unique, $\Ecal(\M)=\|q\|_2^2$, and every sequence selected by
\eqref{select} converges strongly to $q$ in $L^2$.
\end{theorem}

\begin{proof}
If $\M=\W(q)$, approximate $q$ strongly by elements of $\Pcal$. Lemma~\ref{l:weak}
applies on both outward half-lines, also for strongly convergent sequences. For
fixed $n$, all sufficiently accurate approximants therefore belong to $\Pcal_n(\M)$.
Taking their norms to the limit gives $e_n(\M)\leq\|q\|_2^2$.

Conversely, if $\Ecal(\M)<\infty$, the $p_n$ in \eqref{select} are bounded in $L^2$.
Extract a weakly convergent subsequence with limit $q$. For each fixed $j$, both
approximating Weyl values tend to the prescribed values at $z_j$ by \eqref{fits}.
Lemma~\ref{l:weak} identifies the subsequential limits as $m_\pm[q](z_j)$. The
identity theorem, using the interior accumulation point $\ii$, gives $\W(q)=\M$.
By the half-line Borg--Marchenko theorem \cite[Thm.~1.1]{Simon},
$q$ is the only possible weak cluster point. Thus the full
sequence converges weakly to $q$. Finally,
\[
 \|q\|_2^2\leq\liminf_n\|p_n\|_2^2
 \leq\limsup_n\|p_n\|_2^2\leq\Ecal(\M)\leq\|q\|_2^2.
\]
Weak convergence and convergence of norms give strong convergence. In particular
$\Ecal$ on the range is independent of the test family.
\end{proof}

\paragraph{The topology of the inverse.}
For admissible pairs $\M_j=\W(q_j)$, $\M=\W(q)$, the proof gives the precise equivalence
\begin{equation}
 q_j\to q\ \text{in }L^2\quad\Longleftrightarrow\quad
 \begin{cases}
 m_{\pm,j}\to m_\pm\ \text{locally uniformly on }\C_+,\\
 \Ecal(\M_j)\to\Ecal(\M).
 \end{cases}\label{top}
\end{equation}
For the reverse implication the energy bound gives weak compactness, the Weyl limit
identifies every weak cluster point, and convergence of energies gives strong
convergence. The forward implication follows from Lemma~\ref{l:weak} and
Theorem~\ref{main}. To see why an energy condition matters, translate a fixed
nonzero compact bump to $+\infty$. The potentials converge weakly to zero and both
Weyl functions converge to the free ones, while the $L^2$ norms stay fixed. The
variational choice \eqref{select} rules out this loss of norm in the inverse.
For an admissible pair the energy in \eqref{top} can be read directly
as $N(m_+)+N(m_-)$ by \eqref{specenergy}.

On any bounded set of potentials, Proposition~\ref{prop:weakcontour}
allows us to replace local uniform convergence of the two Weyl
functions in \eqref{top} by convergence of $L_+$ and $R_-$ in
either $L^\infty(\Gamma)$ or $L^1(\Gamma)$ on one common admissible
line. The energy condition is retained. In either norm one may
replace $R_-$ by $a$ since $R_-=a/(1+L_+a)$ and
$1+L_+a=(1-L_+R_-)^{-1}$, with the uniform bounds of
Sect.~\ref{sec:contour}.

There is also a criterion entirely in terms of the two sets of
scattering data. For each fragment form $F(r)$ as in
Sect.~\ref{sec:realdata} and the ordered sequence $(\kappa_j^3)$
of its zero extension. Strong $L^2$ convergence of the potentials
is equivalent to convergence of these two quantities in
$\ell^2(X)$ and $\ell^1$, respectively, for both fragments.
Necessity follows from Theorem~\ref{prop:weakdata}. Conversely,
\eqref{ks} gives convergence of the norms. Every weak cluster
point has the prescribed reflection coefficients by the weak
convergence of the first components. These determine the potential
by Sect.~\ref{sec:scatter}. Thus we have weak convergence and
convergence of norms, as required.

\paragraph{The two reflection coefficients of a split soliton.}
Consider the one-soliton solution
\[
 u(x,t)=-2\kappa^2\operatorname{sech}^2\!\bigl(\kappa(x-a)\bigr),
 \qquad a=4\kappa^2t,\qquad \kappa>0 .
\]
Both whole-line reflection coefficients vanish. Write
$L_+[u(t)],R_-[u(t)]$ for the coefficients obtained by cutting
this solution at zero. Put $A=\kappa^2\operatorname{sech}^2(\kappa a)$
and $B=\kappa\tanh(\kappa a)$. In the outward coordinate $s>0$
the Weyl solutions are proportional to
\[
 e^{\ii ks}\bigl(k+\ii\kappa\tanh(\kappa(s\mp a))\bigr)
\]
for the right and left fragments, respectively, as is seen by
substitution. Their logarithmic derivatives at zero are
$\ii k+\ii A/(k\mp\ii B)$. Hence
\[
 L_+[u(t)](k)=\frac{-A}{2k(k-\ii B)+A},\qquad
 R_-[u(t)](k)=\frac{-A}{2k(k+\ii B)+A}.
\]
At $t=0$ both equal $-\kappa^2/(2k^2+\kappa^2)$. For every $k>0$
they tend to zero as $t\to\infty$. Thus even their moduli change.
Moreover, each modulus is bounded by $\min(1,\kappa^2/(2k^2))$.
Both coefficients therefore tend to zero in $L^2(\R,(1+k^2)\dd k)$,
whereas $\|u(\cdot,t)\|_2$ is constant and nonzero. Thus the
inverse from the pair of reflection coefficients in this weighted
$L^2$ norm is discontinuous at the free pair. This explains the
energy condition in \eqref{top}.

The right fragment shows where the energy goes. Its unique
pole in $\C_+$ is $\ii\gamma$, with
\[
 \gamma=\frac{B+\sqrt{B^2+2A}}2,\qquad
 \mu_+=\frac{A}{2\sqrt{B^2+2A}}\,\delta_\gamma
\]
by \eqref{poleweight}. As $a\to+\infty$, $\gamma\to\kappa$
but $\mu_+\Rightarrow0$. Since the squared norm of the right
fragment tends to $16\kappa^3/3$, \eqref{ks} gives
$J(L_+[u(t)])\to0$. The discrete term accounts for the entire
limiting energy even though the norming measure tends to zero.

\clearpage
\begingroup
\setlength{\abovedisplayskip}{6pt plus 1pt minus 2pt}
\setlength{\belowdisplayskip}{6pt plus 1pt minus 2pt}
\setlength{\abovedisplayshortskip}{2pt plus 1pt}
\setlength{\belowdisplayshortskip}{4pt plus 1pt minus 1pt}
\section{A Coulomb Tail and Logarithmic Soliton Displacement}\label{sec:solitons}
Coulomb tails decay like $c/x$ and belong to $L^2$ but not $L^1$.
The example below is bounded at the origin; its long-range character
comes from $\int_0^x q=-\log(1+x)$. Slowly decaying reflectionless
KdV data were studied by Novokshenov~\cite{Nov92}. Martin
Klaus~\cite{MK18} treats related $1/|x|$ tails for Zakharov--Shabat
systems, a different spectral problem. Martel--Merle~\cite{MM05}
already showed that a KdV soliton need not have a finite asymptotic
phase; their small-soliton construction has a $\sqrt{\log t}$ drift
\cite[Introduction]{MM08}. Here Theorem~\ref{thm:direct} gives an
explicit logarithmic displacement for a one-sided Coulomb tail.
A general treatment of slowly decaying tails will be given elsewhere.

\begin{theorem}\label{thm:coulomb}
Let $u$ solve \eqref{kdv} with
\[
 q(x)=\begin{cases}0,&x<0,\\-(1+x)^{-1},&x\ge0.\end{cases}
\]
Then, as $t\to+\infty$,
\begin{equation}\label{coul:limit}
 \boxed{\quad
 u(x,t)=-\frac12\operatorname{sech}^2\!\left(
       \frac{x-t-2\log(1+t)+\log6}{2}\right)+o(1)
 \quad}
\end{equation}
uniformly on $|x-t-2\log(1+t)+\log6|\le M$, for every fixed $M>0$.
\end{theorem}
Thus the leading pulse travels with asymptotic speed one, but its
displacement from uniform motion grows like $2\log t$. A constant
phase shift does not describe its position.

Martel--Merle's finite-phase theorem \cite[Theorem~1]{MM08}
assumes $H^1$-closeness to a soliton and
$\int_0^\infty x^2|u(x,0)|^2\dd x<\infty$. Its proof uses
modulation, localized virial estimates and monotonicity, rather than
IST, and applies also to nonintegrable gKdV equations.
Our example permits slower decay than that theorem assumes:
$q\notin H^1$ and $\int_0^\infty x^2q^2=\infty$.
Spatial fragmentation is classical~\cite{AKM}, as is moving
localization~\cite[Sect.~2.2]{MMT02}. In \cite[(B.20)]{MM08},
a moving weight measures the error in the same solution and produces
an initial-tail threshold proportional to the observation time.
Here $d=\alpha t$ selects initial data for a separate tail solution;
the cut is frozen during its evolution. For this example,
Theorem~\ref{thm:direct} reduces the asymptotic analysis to one pole
and two endpoint derivative estimates.

The operator $\mathbb L_q$ is self-adjoint on $H^2(\R)$, with
essential spectrum $[0,\infty)$, purely absolutely continuous
spectrum of multiplicity two on $(0,\infty)$, and infinitely many
simple negative eigenvalues accumulating only at zero. Its lowest
eigenvalue is $-1/4$, with the eigenfunction displayed below.
There is no zero eigenvalue or nonzero bounded zero-energy solution:
on the right the latter solutions are linear combinations of
$\sqrt{1+x}J_1(2\sqrt{1+x})$ and
$\sqrt{1+x}Y_1(2\sqrt{1+x})$, whose oscillatory envelopes grow
like $x^{1/4}$. For $k>0$ a right outgoing solution is proportional to
$W_{\ii/(2k),1/2}(-2\ii k(1+x))$. Its asymptotics have phase
$kx+(2k)^{-1}\log(1+x)$ and nonzero conserved current
\cite[(13.14.1), (13.19.3)]{Airy}. Hence the right Weyl function
has continuous boundary values with positive imaginary part on
$(0,\infty)$. Matching to the free left solution gives the stated
absolutely continuous spectrum by the Weyl spectral representation
\cite[Ch.~9]{Teschl}.

\begin{proof}
The positive normalized eigenfunction
\[
 \phi(x)=\frac1{\sqrt6}
 \begin{cases}e^{x/2},&x<0,\\(1+x)e^{-x/2},&x\ge0\end{cases}
\]
has matching value and derivative at zero and satisfies
$\mathbb L_q\phi=-\phi/4$. Positivity identifies the simple ground
state. Since $q$ is bounded and tends to zero, the negative spectrum
is discrete and can accumulate only at zero. There are infinitely
many negative eigenvalues: normalized Dirichlet sine functions on
disjoint intervals $[R,2R]$ have Rayleigh quotient at most
$\pi^2/R^2-(1+2R)^{-1}<0$ for large $R$.
Choose $0<\eta<1/2$
above all other bound-state parameters, and then choose $\alpha>0$
and $v_0<1$ with $\alpha+4\eta^2<v_0$. These parameters remain
fixed. Constants below may depend on them, but not on the observation
time or the location of the cut.

Fix a large observation time $t$, put $d=\alpha t$ and
$r=q\mathbf1_{(d,\infty)}$, and write $U(\cdot,s)=S_s r$.
To apply Theorem~\ref{thm:direct}, which is stated for a split at zero,
use the translated initial profile $q^{[d]}(z)=q(d+z)$. Translation
invariance of KdV and uniqueness in that theorem give
\[
 S_s q^{[d]}(z)=u(d+z,s),\qquad
 S_s\bigl((q^{[d]})_+\bigr)(z)=U(d+z,s).
\]
Translating the reconstruction back therefore gives the relative
kernel at the cut $d$, with phases based at $d$ as in
\eqref{coul:kernel}. At the original cut zero, $q=q_+$ and this
relative kernel vanishes. At $d>0$, however, the left fragment
$q\mathbf1_{[0,d]}$ is nonzero: $U$ evolves only the remaining tail,
not the original $q_+$. The cut depends on the observation time but
is held fixed throughout $0\le s\le t$ and all spatial derivatives;
we do not evolve the data in a moving coordinate system.
Theorem~\ref{thm:direct} gives
\begin{equation}\label{coul:small}
 \|U(s)\|_2=\|r\|_2=\varepsilon=(1+d)^{-1/2}.
\end{equation}

\emph{The wave and its normalization.}
For all sufficiently large $t$ and $\Im k\ge\eta$, contraction
in $L^2\cap L^\infty$ solves
\[
 p_s(y,k)=-\int_0^\infty e^{2\ii kz}
       \{U(y+z,s)-p_s(y+z,k)^2\}\dd z,
 \qquad \|p_s\|_2+\|p_s\|_\infty\le C\varepsilon.
\]
The linear convolution has norms at most $(2\eta)^{-1}$ and
$(4\eta)^{-1/2}$ from $L^2$ to $L^2$ and $L^\infty$, respectively.
The solution has a continuous representative vanishing at both spatial infinities,
is holomorphic in $k$ above the line, and satisfies
$p_s'+2\ii kp_s+p_s^2=U(s)$.
Set
\[
 J_s=\int_0^s(3U(\tau)^2-U_{yy}(\tau))\dd\tau,
 \qquad F_d(y)=\int_d^y r(z)\dd z.
\]
The equation gives $J_s'=U(s)-r$. Moreover $J_s\in H^{-2}$,
so this derivative identity implies $J_s\in H^1$ by splitting
Fourier frequencies at one. For a fixed nonnegative smooth compactly supported mollifier
$\rho$ with $\int\rho=1$, set $\rho_R=R^{-1}\rho(\cdot/R)$. Then
\[
 \|J_s-\rho_R*J_s\|_\infty\le C\sqrt R\,\varepsilon,
 \qquad
 \|\rho_R*J_s\|_\infty
       \le Ct(R^{-1}\varepsilon^2+R^{-5/2}\varepsilon).
\]
The first bound uses $\|J_s'\|_2\le2\varepsilon$; the second puts
the two derivatives on $\rho_R$. Taking $R=\sqrt t$ proves
\begin{equation}\label{coul:flux}
 \sup_{0\le s\le t}\|J_s\|_\infty=O(t^{-1/4})=o(1).
\end{equation}
The transmitted wave in Theorem~\ref{thm:direct}, with origin at $d$,
therefore continues to this strip as
\begin{equation}\label{coul:wave}
 Z_s(y,k)=\exp\left\{
 \frac{F_d(y)+J_s(y)-p_s(y,k)-\int_{-\infty}^y p_s(z,k)^2\dd z}
      {2\ii k}\right\}.
\end{equation}
Indeed $(\log Z_s)'=p_s$ and $Z_s\to1$ at $-\infty$.
Since $F_d(y)=O(\sqrt{y-d})$ as $y\to+\infty$,
$e^{\ii k(y-d)}Z_s$ decays on the right and has incoming
coefficient one on the left. This identifies it for smooth compactly supported
approximants to $r$ supported in $(d,\infty)$. With the observation time $t$ and hence $d$ fixed,
Theorem~\ref{thm:direct}(iii) gives convergence of their fields in
$C([0,t];L^2)$, hence of $J_s$ in $H^1$ and of $p_s$ in
$L^2\cap L^\infty$. Formula~\eqref{point} identifies the limit on
the original contour, proving \eqref{coul:wave} there and its
continuation. This identification precedes $t\to\infty$; no
approximation rate uniform in $t$ is needed, since the explicit
estimates above supply the long-time bounds. At time zero,
matching on the free left gives
\begin{equation}\label{coul:match}
 Z_0(d,k)=1+L_d(k)=\frac{2\ii k}{2\ii k+p_0(d,k)},
\end{equation}
where $L_d$ is the left reflection coefficient of $r$.

\emph{The determinant and its two derivatives.}
Apply Theorem~\ref{thm:direct} at $d$ to any initial profile $f$
agreeing with $r$ on $(d,\infty)$. By \eqref{eq:greenkernel},
\begin{equation}\label{coul:kernel}
 \begin{split}
 S_t f-U(t)&=-2\partial_x^2\log\det(I+K_{f,x}),\\
 K_{f,x}(y,z)&=\int_{\R+\ii h}a_f(k)W(y,k)W(z,k)\frac{\dd k}{2\pi},\\
 a_f(k)&=\frac{-2\ii k\{G_f(d,d;k^2)-G_r(d,d;k^2)\}}
                    {(1+L_d(k))^2},\\
 W(y,k)&=e^{\ii k(y-d)+4\ii k^3t}Z_t(y,k).
 \end{split}
\end{equation}
We use this formula for $f=q$ and, below, for a smooth profile
with $\|f\|_2=O(\varepsilon)$. Choose one fixed height
$h^{3/2}\ge8(1+B)$ as required by Theorem~\ref{thm:direct}, where
$B\ge1$ bounds the $L^2$ norms of these profiles, $r$, and their
approximants, independently of $t$. Translation preserves these
norms; the contour is lowered only after the wave identification.
The coefficients $a_f$ are uniformly bounded on $\R+\ii\eta$.
To see this, the free resolvent $R_0(k^2)$ satisfies
\[
 \|fR_0\|_{\Stwo}=\frac{\|f\|_2}{2|k|\sqrt{\Im k}},\qquad
 \left|G_f(d,d;k^2)-\frac{\ii}{2k}\right|
 \le\frac{\|f\|_2\|(I+fR_0)^{-1}\|}{4|k|^2\sqrt{\Im k}}.
\]
For the fixed potential $q$, the lower line contains no spectral
pole; continuity bounds the inverse on compact segments, and a
Neumann series bounds it for large $|k|$. The displayed resolvent
estimate is independent of the evaluation point $d$. For $r$ and the small profile the Neumann series
applies throughout $\Im k\ge\eta$, excluding poles in that region.
Use also \eqref{coul:match}.

Since $|F_d(y)|\le\varepsilon\sqrt{y-d}$ for $y\ge d$,
\eqref{coul:wave} and $\alpha+4\eta^2<v_0$ give, on $k=l+\ii\eta$,
\begin{equation}\label{coul:gauss}
 \begin{gathered}
 |W(y,k)|\le C e^{-\delta(t+y-v_0t)}e^{-12\eta t l^2}
       \quad(y\ge v_0t),\\
 W'=(\ii k+p_t)W.
 \end{gathered}
\end{equation}
for some $\delta>0$. Here $C\varepsilon\sqrt{y-d}$ is absorbed
into a fixed fraction of $\eta(y-d-4\eta^2t)$; the strict gap
$v_0-\alpha-4\eta^2>0$ makes the constants uniform.
The same Gaussian decay on the vertical sides
at $|\Re k|\to\infty$ justifies lowering the contour in trace norm:
the rank-one integrand has trace norm
$|a_f(k)|\|W(\cdot,k)\|_{L^2(x,\infty)}^2$.
For $f=q$ the sole crossed pole is $k=\ii/2$. Its Green-function
residue is $-\phi(d)^2/\ii$, and the upper integral equals the
lower integral minus $\ii$ times the residue. Thus
\begin{equation}\label{coul:rankone}
 \begin{gathered}
 K_{q,x}=E_x+b\otimes_b b,\qquad
 b(y)=e^{t/2}\phi(y)\frac{Z_t(y,\ii/2)}{Z_0(y,\ii/2)},\\
 \frac{b'}b=-\frac12+p_t(y,\ii/2),
 \end{gathered}
\end{equation}
where $E_x$ is the lower-contour integral. The function $b$ is real and positive. Subtracting the exponents
in \eqref{coul:wave} at times $t$ and zero cancels $F_d$ and gives
\[
 \sup_{y\in\R,\,\Im k\ge\eta}
 \left|\log\frac{Z_t(y,k)}{Z_0(y,k)}\right|
 \le C\bigl(\|J_t\|_\infty+\varepsilon+\varepsilon^2\bigr)
 =O(t^{-1/4}),
\]
where the logarithm is the difference of those exponents.
Write $x_t=t+2\log(1+t)-\log6$. Thus, uniformly for $y\ge d$,
\begin{equation}\label{coul:b}
 b(y)^2=\frac{(1+y)^2}{6}e^{t-y}(1+o(1)).
\end{equation}
In particular, for each fixed $M$, $b,b'$ and
$\|b\|_{L^2(x,\infty)}$ are bounded uniformly when $|x-x_t|\le M$.

We verify the endpoint derivatives without differentiating the
error in \eqref{coul:b}. Put $\psi_y(l)=W(y,l+\ii\eta)$ and
$h_y=(\psi_y,b(y))$ in $\mathcal H=L^2(\R,\dd l/(2\pi))\oplus\C$.
Let $D=\operatorname{diag}(M_{a_q},1)$. Sylvester's identity gives
\[
 \det(I+K_{q,x})=\det\mathcal A(x),\qquad
 \mathcal A(x)=I+\left(\int_x^\infty h_y\otimes_b h_y\dd y\right)D.
\]
Let $H(x)=\int_x^\infty b(y)^2\dd y$ and
$\mathcal A_0(x)=\operatorname{diag}(I,1+H(x))$.
Equation~\eqref{coul:gauss} bounds both $\|\psi_y\|_2$ and
$\|\psi_y'\|_2$ by $Ce^{-\delta(t+y-v_0t)}$.
Differentiating the integral by its endpoint therefore yields,
uniformly on $|x-x_t|\le M$,
\[
 \|\partial_x^j(\mathcal A-\mathcal A_0)\|_{\Sone}
       =O(e^{-\delta t})\quad(0\le j\le2).
\]
Here $\mathcal A'=-(h_x\otimes_b h_x)D$ and
$\mathcal A''=-(h_x'\otimes_b h_x+h_x\otimes_b h_x')D$; only $p_t$, not $p_t'$,
is needed. Since $H\ge0$, $\|\mathcal A_0^{-1}\|\le1$, and
$\mathcal A_0',\mathcal A_0''$ are bounded. A Neumann series bounds $\mathcal A^{-1}$ uniformly. The identity
\[
 (\log\det\mathcal A)''=\operatorname{tr}\!\left(
 \mathcal A^{-1}\mathcal A''-
 \mathcal A^{-1}\mathcal A'\mathcal A^{-1}\mathcal A'\right)
\]
and the preceding trace-norm bounds, applied also to $\mathcal A_0$,
therefore give
\begin{equation}\label{coul:reduce}
 u(x,t)-U(x,t)=-2\partial_x^2\log(1+H(x))+O(e^{-\delta t}).
\end{equation}

\emph{The background and the limit.}
Choose smooth $\chi$, zero on $(-\infty,\alpha/2]$ and one on
$[\alpha,\infty)$, and put $f_t(y)=\chi(y/t)q(y)$,
$V(s)=S_s f_t$. Then $f_t=r$ to the right of $d$ and
$\|f_t\|_2=O(t^{-1/2})$. For this profile no pole is crossed in
\eqref{coul:kernel}. The preceding determinant argument, with the
scalar block omitted, proves $V(t)-U(t)=O(e^{-\delta t})$ on
$x\ge v_0t$, using the same trace-norm estimates for the first two endpoint
derivatives.
Furthermore $w(z,\sigma)=tV(tz,t\sigma)$ satisfies
\[
 w_\sigma=6t^{-1}ww_z-t^{-2}w_{zzz},\qquad
 w(z,0)=-\frac{\chi(z)}{z+1/t}\quad(z>\alpha/2),
\]
with zero extension. Its initial $H^2$ norm is uniformly bounded.
Integration by parts gives
$\frac{\dd}{\dd\sigma}\|w\|_{H^2}^2
 \le Ct^{-1}\|w\|_{H^2}^3$.
Hence $\sup_{0\le\sigma\le1}\|w(\sigma)\|_{H^2}\le C$ for large
$t$, and $\|V(t)\|_\infty=O(t^{-1})$. In particular $U(x,t)=o(1)$
on the required window. These identities also give a continuous
representative there for the initially distributional reconstruction.

Finally the exact logarithmic derivative in \eqref{coul:rankone} gives
\[
 H'=-b^2,\qquad H''=(1-2p_t(x,\ii/2))b^2,
 \qquad H=b(x)^2(1+O(\varepsilon)).
\]
For the last relation integrate
$b(x+z)^2/b(x)^2=\exp\{-z+2\int_x^{x+z}p_t(a,\ii/2)\dd a\}$
over $z\ge0$ and use $\|p_t\|_\infty\le C\varepsilon$.
By \eqref{coul:b}, uniformly for bounded $y$,
\[
 (H,H',H'')(x_t+y)\longrightarrow(e^{-y},-e^{-y},e^{-y}).
\]
Substitution into \eqref{coul:reduce} yields
$-2e^{-y}/(1+e^{-y})^2=-\tfrac12\operatorname{sech}^2(y/2)$,
as claimed.
\end{proof}
\endgroup

\paragraph{Acknowledgment.}
The author was supported in part by the National Science Foundation under
grant DMS-2307774.
\clearpage
\phantomsection
\pdfbookmark[1]{References}{biblio}

\end{document}